\documentclass[11pt,a4paper,reqno]{amsart}
\usepackage[a4paper,margin=1.1in]{geometry}
\usepackage[T1]{fontenc}
\usepackage{lmodern,microtype}
\usepackage{indentfirst}
\usepackage{amsmath,amssymb,amsthm,mathtools,mathrsfs}
\usepackage{booktabs,array,longtable,enumitem,bm}
\usepackage[dvipsnames]{xcolor}
\usepackage[colorlinks=true,linkcolor={red!50!black},citecolor={blue!50!black},urlcolor={blue!75!black}]{hyperref}
\hypersetup{pdftitle={A Theta Basis for Three-Point Conformal Blocks in Type A},pdfauthor={Jiarui Fei},pdfsubject={Three-point fusion multiplicities and threshold levels}}
\AtBeginDocument{\begingroup\bibliofont\fontencoding{OT1}\selectfont\endgroup}
\allowdisplaybreaks[0]
\numberwithin{equation}{section}
\newtheorem{theorem}{Theorem}[section]
\newtheorem{proposition}[theorem]{Proposition}
\newtheorem{lemma}[theorem]{Lemma}
\newtheorem{corollary}[theorem]{Corollary}
\newcommand{\C}{\mathbb C}
\newcommand{\Z}{\mathbb Z}
\newcommand{\R}{\mathbb R}
\newcommand{\NN}{\mathbb Z_{\ge0}}
\newcommand{\OO}{\mathcal O}
\newcommand{\Spec}{\operatorname{Spec}}
\newcommand{\Frac}{\operatorname{Frac}}
\newcommand{\Newt}{\operatorname{Newt}}
\newcommand{\Supp}{\operatorname{Supp}}
\newcommand{\conv}{\operatorname{conv}}
\newcommand{\ord}{\operatorname{ord}}
\newcommand{\trop}{\operatorname{trop}}
\newcommand{\gr}{\operatorname{gr}}
\newcommand{\diag}{\operatorname{diag}}
\newcommand{\prim}{\operatorname{prim}}
\newcommand{\SL}{\operatorname{SL}}
\newcommand{\Gm}{\mathbb G_m}
\newcommand{\Mir}{\mathcal M}
\newcommand{\CB}{\mathbb V}
\newcommand{\sourceopen}{\mathscr U_N}
\newcommand{\mirroropen}{\mathscr Y_N}

\newcommand{\ttt}{\boldsymbol t}
\newcommand{\Pf}{\operatorname{Pf}}

\title[A theta basis for three-point conformal blocks]{Three-Point Conformal Blocks in Type $A$ \\ via Theta Bases and Laurent Phenomenon Algebras.}
\author{Jiarui Fei}
\address{School of Mathematical Sciences, Shanghai Jiao Tong University}
\email{jiarui@sjtu.edu.cn}
\thanks{The author was supported in part by the National Natural Science Foundation of China (No.~12571038).}
\begin{document}

\begin{abstract}
	For each ordered triple of dominant integral weights of $\mathrm{SL}_N$, we construct a theta basis of the tensor-invariant space adapted to the three-point conformal-block filtration at every level. We realize the	conformal-block algebra as an upper Laurent phenomenon algebra and use its mutation charts in the construction. For $N\ge3$, these charts identify the locus where all frozen sections are nonzero and the product of a torus with an open subset of the affine half-spin cone as intrinsic mirrors of one another. This comparison gives the theta functions on the conformal-block open set and computes their orders of vanishing along the frozen divisors by tropicalizing Pfaffians multiplied by monomials.
	
	For $N\ge4$, the threshold level, the least level at which a basis vector occurs, is $x-\min\{0,y,u\}$ in three integral affine coordinates on the lattice indexing the basis. For each such $N$ we exhibit weights and a level at which dropping any one of the three resulting inequalities increases the lattice-point count. Gluing the three-point cones along a trivalent graph gives a toric degeneration of Manon's factorization algebra and a lattice-point formula for the dimensions of conformal blocks on stable pointed curves of arbitrary genus.
\end{abstract}
\maketitle
\tableofcontents

\section*{Introduction}\label{sec:overview}

For $G=\SL_N$ with $N\ge2$, the three-point conformal blocks at fixed
weights filter the space of tensor invariants by level. We construct a
\emph{theta basis} adapted to this filtration and compute the first level
at which each basis tensor occurs.

Fix three distinct points on the complex projective line. Let
$\omega_1,\ldots,\omega_{N-1}$ be the fundamental weights, with
$\omega_0=\omega_N=0$, and let $\rho=\sum_{i=1}^{N-1}\omega_i$ be the half-sum
of the positive roots. For $\ell\in\NN$, let $P_\ell$ consist of the dominant
integral weights $\sum_i a_i\omega_i$ with $\sum_i a_i\le\ell$. We write
$\CB(\lambda,\mu,\nu;\ell)$ for the conformal blocks realized as sections,
with all three weights incoming, and take it to be zero if any weight
lies outside $P_\ell$. The \emph{conformal-block algebra} is
\[ R_N=\mathcal V_{0,3}(\SL_N)=\bigoplus_{\ell\ge0}\ \bigoplus_{\lambda,\mu,\nu\in P_\ell}\CB(\lambda,\mu,\nu;\ell). \]
Multiplication adds the \emph{multidegrees} $\gamma=(\lambda,\mu,\nu;\ell)$.
For $\eta=\sum_i a_i\omega_i$, the dual highest weight is
$\eta^*=\sum_i a_i\omega_{N-i}$ and the fusion coefficient is
$N_{\lambda\mu}^{\eta}(\ell)=\dim\CB(\lambda,\mu,\eta^*;\ell)$.

Let $U_+$ be the upper unitriangular subgroup of $G$, so that $G/U_+$
parametrizes \emph{decorated flags}. The \emph{tensor-invariant algebra}
$\mathfrak T_N=\C[(G/U_+)^3]^G$ consists of regular functions invariant
under simultaneous left translation. For $\boldsymbol\lambda=(\lambda,\mu,\nu)$, its
weight space is $(V_\lambda^*\otimes V_\mu^*\otimes V_\nu^*)^G$, where
$V_\lambda$ is the irreducible representation of highest weight $\lambda$.
The triple flag quiver model realizes $\mathfrak T_N$ as the upper cluster
algebra of the hive quiver. Its generic cluster character gives a basis
indexed by the lattice points of a cone unimodularly equivalent to the
Knutson--Tao hive cone \cite{FeiTripleFlags}.

The \emph{vacuum section} $z$ has level one, weight zero and tensor part
$1$. The genus-zero correlation map writes level-$\ell$ sections as
$z^\ell b$ for tensors $b$ in the $\ell$th filtration space
\cite{Manon,ManonPieri}. The \emph{threshold level} of $b\ne0$ is the least
$d$ for which $z^db$ is a section. Lemma~\ref{lem:level-Rees} gives
\[ \operatorname{ord}_{z=0}(z^\ell b)=\ell-d. \]
In particular, the level-zero rational function $b$ has order $-d$.

For three adjoint weights of $\SL_3$, the tensors
$P(A,B,C)=\operatorname{tr}(ACB)$ and $Q(A,B,C)=\operatorname{tr}(ABC)$,
with $A,B,C\in\mathfrak{sl}_3$, span the tensor space. Each first occurs
at level three, and $P+Q$ spans the level-two space
\cite[\S3.1]{RWElementary}. Since both traces belong to the usual triple-flag
cluster theta basis \cite{Magee}, that basis fails to be adapted to the
conformal-block filtration.

Permuting the marked points transports the level filtration to that for
the permuted weights. Our basis contains $P+Q$ up to scalar, and the
other basis line is $\C P$ in one flag order and $\C Q$ in the reverse
order. The same dependence holds for three adjoint weights in every
$\SL_N$ with $N\ge3$ (Section~\ref{sec:uniform-threshold-levels}).

\subsection{A basis for all levels}
We realize $R_N$ as an \emph{upper Laurent phenomenon algebra}
(Theorem~\ref{thm:algebraic-summary}). Its mutation charts identify the
theta functions and let us compute their orders along the vacuum divisor.

Let $\sourceopen\subseteq\Spec R_N$ be the common nonvanishing locus of the
\emph{frozen sections} $f_0=z,f_1,\ldots,f_{2N-1}$ of~\eqref{eq:source-frozen}.
The theta functions $\Theta_n$, indexed by \emph{theta labels} $n$ in a
lattice $\Lambda_N$, form a basis of the ring of regular functions
$\OO(\sourceopen)$ (Theorem~\ref{thm:main-summary}). Let $\mathscr D_Nn$ be
the multidegree of $\Theta_n$ and $h_t(n)$ its order along $f_t=0$
for $0\le t<2N$. Each $h_t$ extends to an integral piecewise-linear
function on $\Lambda_N\otimes_\Z\R$.
The \emph{tensor polytope} $\mathcal T_N(\boldsymbol\lambda)$ is the region
$h_t(n)\ge0$ for $1\le t<2N$ in the real affine slice
$\mathscr D_Nn=(\boldsymbol\lambda;0)$. This slice meets $\Lambda_N$ exactly
when $\lambda+\mu+\nu$ lies in the root lattice, and then its lattice points
form an affine lattice of rank $q_N=\binom{N-1}{2}$
(Proposition~\ref{prop:coefficient-fiber}).

\begin{theorem}\label{thm:threshold-summary}
The tensors $b_n=\Theta_n|_{z=1}$ indexed by the lattice points of
$\mathcal T_N(\boldsymbol\lambda)$ form a basis of
$(\mathfrak T_N)_{\boldsymbol\lambda}$. The threshold of $b_n$ is $-h_0(n)$.
At each integer level $\ell\ge0$, the sections $z^\ell b_n$ with
$-h_0(n)\le\ell$ form a basis of $\CB(\lambda,\mu,\nu;\ell)$.

For $N\ge4$, three integral affine coordinates $x,y,u$ on the fixed-weight
lattice give the threshold $\max\{x,x-y,x-u\}$. For each such $N$, there
are weights and a level at which all three bounds are necessary.
\end{theorem}

Theorem~\ref{thm:uniform-threshold} constructs the basis. At weights
$(4\rho,4\rho,4\rho)$ and level $4N-3$, each omitted bound increases the
lattice-point count (Corollary~\ref{cor:threshold-sharp}). For a nonzero
tensor space, its first nonzero level is the minimum of $-h_0$ on the
real tensor polytope, rounded up (Corollary~\ref{cor:fusion-real-feasibility}).

Rasmussen and Walton studied thresholds in Berenstein--Zelevinsky
coordinates \cite[\S\S2--3]{RW}, and Korff and Stroppel gave a combinatorial
realization of the type $A$ fusion ring \cite{KS}. In the theta coordinates,
we prove that the thresholds in each nonzero $\SL_4$ tensor space are
consecutive (Theorem~\ref{thm:sl4-threshold-interval}) and recover
B\'egin's formula for the stabilization level \cite[(E.48)]{BeginThesis}
(Corollary~\ref{cor:sl4-last-threshold}).

\subsection{The upper LP algebra and its mirror}
Let $S_N=\C[f_0,\ldots,f_{2N-1}]$ be the ring of frozen coefficients.
A seed of a Laurent phenomenon algebra (LP algebra) consists of a
transcendence basis over the fraction field of the coefficient ring and an
exchange polynomial for each variable \cite{LP}. The variables changed by
mutation are \emph{mutable}. The upper LP algebra is the intersection,
in their common fraction field, of the Laurent rings over $S_N$ of all
seeds obtained by mutation.

\begin{theorem}\label{thm:algebraic-summary}
The determinant sections of Section~\ref{sec:source-seed} define a
homogeneous LP seed $\Sigma_N$ over $S_N$ with
$r_N=(N+1)(N-2)/2$ mutable variables. Its upper LP algebra is $R_N$.
The exponent differences of its exchange binomials generate all integral
relations among the degrees of the seed variables, including the frozen
variables.
\end{theorem}

The dimension of $R_N$ is $d_N=r_N+2N=(N^2+3N-2)/2$. The grading has
rank $c_N=3N-2$, so $d_N=q_N+c_N$.

For $N\ge3$, let $\widehat{\mathbb S}_{N+1}$ be the affine cone over the
half-spin variety of type $D_{N+1}$ in its half-spin embedding. Its spinor
coordinates are indexed by even subsets of $\{1,\ldots,N+1\}$. We use
subsets of $\{1,\ldots,N\}$ as indices, adjoining $N+1$ to each odd subset.
Let $\mirroropen$ be the product of $(\Gm)^{N-2}$ with the locus where the
coordinates of the empty set, the prefixes and the suffixes are nonzero.
Here $\Gm=\Spec\C[t^{\pm1}]$. For $N=2$, let $\mirroropen$ be the torus dual
to $\sourceopen$.

Both opens are \emph{log Calabi--Yau varieties}. The product of logarithmic
differentials on each seed torus extends to a nowhere-vanishing top form.
Let $\Mir(X)$ be Keel and Yu's \emph{intrinsic mirror algebra} with
curve-class parameters set to $1$, equipped with its theta basis~\cite{KY}.

\begin{theorem}\label{thm:main-summary}
There are isomorphisms $\Psi_N:\Mir(\mirroropen)\simeq\OO(\sourceopen)$
and $\Phi_N:\Mir(\sourceopen)\simeq\OO(\mirroropen)$, with torus
coordinates as in Section~\ref{sec:newton-characters}. For $N\ge3$,
$\Phi_N$ sends the theta function of $f_t=0$ to the product $W_t$ of a
spinor coordinate and the coefficient monomial in~\eqref{eq:beta}.
For $N=2$, the four functions $W_t$ are the dual characters.

The lattice $\Lambda_N$ is the cocharacter lattice of the initial torus
of $\mirroropen$, and $\Theta_n$ is the image of the theta function
indexed by $n$ under $\Psi_N$. The order function $h_t$ is the
\emph{tropicalization} of $W_t$, the minimum of the linear forms given by
its Laurent exponents. For every nonzero finite sum with $a_n\in\C$,
\[ \ord_{f_t=0}\Big(\sum_n a_n\Theta_n\Big)=\min_{a_n\ne0}h_t(n). \]
The functions with all $h_t(n)\ge0$ form a basis of $R_N$ with
nonnegative integral structure constants. Those with all $h_t(n)=0$
form an $S_N$-basis.
\end{theorem}

The map $\Psi_N$ and the order formula give Theorem~\ref{thm:threshold-summary}.
The identification via $\Phi_N$ uses the Laurent charts and recovery
criterion of \cite[Theorems~9.4 and~9.7]{Foundations}.

The inequalities $h_t(n)\ge0$ for all $t$ define a cone $\mathcal K_N$.
Its multidegree slice $\mathscr D_Nn=\gamma$ is the \emph{fusion polytope}.
For $N\ge3$, the cone has at least $2^{N-2}$ facets
(Proposition~\ref{prop:marked-path-support} and Theorem~\ref{thm:complete-marked-facets}).
By introducing auxiliary variables, we express the cone as a projection
of a cone with $O(N^2)$ defining inequalities
(Corollary~\ref{cor:quadratic-fusion-inequalities}). For dominant integral
weights whose sum lies in the root lattice, real feasibility at level
$\ell\in\NN$ decides three-point nonvanishing
(Corollary~\ref{cor:fusion-real-feasibility}). For $\SL_4$, a fusion
polytope with a half-integral apex gives an indispensable degree-two
generator in the toric limit of its section algebra
(Corollary~\ref{cor:sl4-pyramid-toric-section-algebra}).

The algebra $R_N$ admits a \emph{toric degeneration} to the semigroup
algebra of $\mathcal K_N\cap\Lambda_N$, preserving weights and level
(Proposition~\ref{prop:theta-toric-degeneration}). At fixed weights, the
dimension of the level-$\ell$ piece of $R_N/(z)$ is the jump in fusion
multiplicity at $\ell>0$. For $N\ge3$, the vacuum divisor has a reduced
toric limit with exactly three normal irreducible components
(Corollary~\ref{cor:frozen-divisor-degeneration}). For $N\ge4$, these
correspond to the three threshold forms in Theorem~\ref{thm:threshold-summary}.

For a stable pointed curve of genus $g$, take a trivalent graph with first
Betti number $g$ and one leaf per marked point. Place a copy of $\mathcal K_N$
at each trivalent vertex, matching dual weights across internal edges
and using a common level. At fixed leaf weights and level, the lattice
points in the resulting polytope count the \emph{higher-genus fusion
multiplicity}, the dimension of the corresponding conformal-block space.
The curve's conformal-block algebra degenerates first to Manon's
factorization algebra and then to the normal Gorenstein semigroup algebra
of the glued cone. Both flat degenerations preserve the marked weights
and level (Corollary~\ref{cor:graph-factorization}).

Flynn, Rasmussen, Tahi\'c and Walton developed polyhedral gluing using
Berenstein--Zelevinsky triangles and their thresholds \cite[\S4]{FRTW}.
Manon constructed graph degenerations for $\SL_2$ and $\SL_3$
\cite[Theorem~1.3]{Manon}\cite[Theorem~1]{Manon3}, and observed that
a basis adapted to all levels with triangular multiplication gives a
toric refinement of factorization \cite[Remark~4.4]{Manon}.
\section{Determinant sections and the level filtration}\label{sec:source-geometry}

\subsection{The vacuum divisor}\label{sec:level-Rees}
A matrix representing a decorated flag in $G/U_+$ determines a volume element
on each $i$-dimensional subspace by wedging its first $i$ columns.
Over a trivial bundle the three decorations are flags in the same vector
space. When the first and third flags are opposite, their $N-1$
nonzero complementary pairings determine their joint orbit, and their
common stabilizer is trivial. Thus
$\dim\mathfrak T_N=3\dim(G/U_+)-\dim G=(N^2+3N-4)/2$.

Let $\mathcal B$ be the stack of vector bundles of rank $N$ on
$\mathbb P^1$ with a determinant trivialization and a full flag at each
marked point. The positive determinant line $\mathcal L$ records the level,
and the fundamental line bundles at the three flags record the weights. Their section algebra
is $R_N$ \cite{LaszloSorger,Manon}. Moon and Yoo proved that it is finitely
generated \cite[Theorem~1.1]{MY1}. Under the genus-zero correlation map,
the \emph{threshold valuation} in Manon's maximum convention
\cite[Theorem~4.4, (24) and the paragraph following it]{ManonPieri} gives the presentation
\begin{equation}\label{eq:level-Rees} R_N=\bigoplus_{\ell\ge0}\{a\in\mathfrak T_N:\delta(a)\le\ell\}\,z^\ell \ \subset\ \mathfrak T_N[z].\end{equation}
Here $\delta(0)=-\infty$, and $\delta(a)$ for $a\ne0$ is its least
level. In particular $\delta(ab)=\delta(a)+\delta(b)$ and
$\delta(a+b)\le\max(\delta(a),\delta(b))$.
Inverting $z$ gives $R_N[z^{-1}]=\mathfrak T_N[z^{\pm1}]$, so
$\dim R_N=d_N$.

\begin{lemma}\label{lem:level-Rees}
The algebra $R_N$ is factorial and the vacuum $z$ is prime.
The order of vanishing of a nonzero element of $R_N$ is
\begin{equation}\label{eq:vacuum-order} \ord_z\!\left(\sum_{\ell}a_\ell z^\ell\right) =\min_{a_\ell\ne0}\bigl(\ell-\delta(a_\ell)\bigr).\end{equation}
If $p$ is prime in $\mathfrak T_N$, its \emph{minimal lift}
$p z^{\delta(p)}$ is prime in $R_N$.
\end{lemma}
\begin{proof}
Since $G=\SL_N$ is simply connected and semisimple, the coordinate ring
$\mathfrak T_N$ of the configuration space of three decorated flags is factorial
\cite[Lemma~4.1]{LawtonManon}. Since $\delta$ is additive on products,
$R_N/(z)=\gr_\delta\mathfrak T_N$ is a domain. Nagata's criterion
applied to $R_N[z^{-1}]$ now gives factoriality
\cite[Tag~0AFU]{Stacks}. By \eqref{eq:level-Rees}, divisibility by
$z^k$ means $\ell-\delta(a_\ell)\ge k$ for each nonzero coefficient.
This gives \eqref{eq:vacuum-order}. The minimal lift of $p$ has order zero along $z$
and becomes prime after inverting $z$. Since $R_N$ is factorial, it is prime in $R_N$.
\end{proof}

\subsection{The level-one boundary}
The level-one space of weights $(\omega_a,\omega_b,\omega_c)$, for
$0\le a,b,c<N$, is one-dimensional precisely when $a+b+c\equiv0\bmod N$
\cite[Propositions~3.3 and~3.4]{KubjasManon}. To choose a generator $q_{abc}$,
represent the three flags by matrices $A,B,C$. Write $[j]=\{1,\ldots,j\}$
with $[0]=\varnothing$, and let $M_{[j]}$ denote the first $j$ columns of a matrix $M$.
For $a+b+c=N$ use $\det(A_{[a]},C_{[c]},B_{[b]})$. For $a+b+c=2N$ the volume
form on $\C^N$ identifies these exterior powers with complementary
exterior powers in the dual space, where we take the analogous determinant.
In both cases we lift the invariant to level one. We set $q_{000}=z$
and abbreviate $Q_{ab}=q_{a,b,(-a-b)\bmod N}$. The signs of these
generators will be fixed with those of the other determinant sections.

Our frozen sections are
\begin{equation}\label{eq:source-frozen} f_{2a}=Q_{aa},\qquad f_{2a+1}=Q_{a,(a+1)\bmod N},\qquad 0\le a<N.\end{equation}
Their degrees are distinct. Each has level one and is therefore irreducible, since the
level grading is positive and $(R_N)_0=\C$. Factoriality in Lemma~\ref{lem:level-Rees}
then gives primality. At each marked point every index $0,\ldots,N-1$ occurs twice
among the fundamental weights of the frozen sections. With $\rho=\sum_{i=1}^{N-1}\omega_i$ we obtain
\begin{equation}\label{eq:frozen-degree} \boldsymbol\kappa_N:=\sum_{j=0}^{2N-1}\deg f_j =(2\rho,2\rho,2\rho;2N).\end{equation}

\subsection{Two-column determinants}\label{sec:exact-pole-order}
For $I\subseteq[a]$ let $A_I$ denote the columns of $A$ indexed by $I$, in increasing order.
Choose $1\le a,b<N$ and $\max(0,a+b-N)\le t\le\min(a,b)$.
Set $c=N-a-b+t$ and $d=N-t$. With $\epsilon(I)$ the sign of the
shuffle $(I,I^c)$, define the invariant by the exterior coproduct
\begin{equation}\label{eq:coproduct-determinant}
 e_{a,b;t}=\sum_{\substack{I\subseteq\{1,\ldots,a\}\\|I|=t}}
 \epsilon(I)\det(A_I,C_{[d]})\det(A_{I^c},C_{[c]},B_{[b]}).
\end{equation}
Its weights are $(\omega_a,\omega_b,\omega_c+\omega_d)$. Placing the $B$ columns last fixes the sign of the minor on the chart
where $A$ and $C$ are opposite.
Indeed, take $C$ to be the standard frame and write the $j$th column of $A$ as
$(-1)^{N-j}d_j e_{N+1-j}$, where $e_i$ are the standard basis vectors and
$\prod_jd_j=1$. Only $I=[t]$ contributes. Expanding along the $A$ and $C$ columns leaves
$e_{a,b;t}$ equal to $d_1\cdots d_a$ times the increasing-row minor
of the first $b$ columns of $B$ with row set
\[ I(a,b,t)=[N-a-b+t,N-a)\ \cup\ [N-t,N). \]
Here rows are numbered from zero and $[i,j)$ denotes the integers from $i$ through $j-1$.
In particular the invariant is nonzero. Let $E_{a,b;t}$ denote its
minimal lift. At $t=\max(0,a+b-N)$ it agrees up to sign with $Q_{ab}$.
At $t=\min(a,b)$ it is a product of two complementary pairings,
one from each of the first two flags with the third.

\begin{proposition}\label{prop:exact-level-two}
For $\max(0,a+b-N)<t<\min(a,b)$, the minimal level of $e_{a,b;t}$ is two.
\end{proposition}
\begin{proof}
Since $1\le c,d<N$, the third weight $\omega_c+\omega_d$ requires level at least two.
Under the highest-root $\SL_2$, the standard representation is a doublet plus trivial
summands, so every exterior power has highest weights at most one. The first two factors
are exterior powers, and the third embeds in a tensor product of two exterior powers.
The highest weights of the three restricted factors are bounded by one, one and two,
respectively, so the sum is at most four. The
three-point correlation criterion \cite[Proposition~3.1]{KubjasManon} gives the upper bound.
\end{proof}

\begin{lemma}\label{lem:determinant-primes}
Each $e_{a,b;t}$ in Proposition~\ref{prop:exact-level-two} is prime in
$\mathfrak T_N$. Their minimal lifts and the distinct $q_{abc}$
are pairwise nonassociate primes in $R_N$.
\end{lemma}
\begin{proof}
The factors of a homogeneous invariant are homogeneous for the action
of the three flag tori. Its first two weights $\omega_a,\omega_b$
are fundamental. No nonconstant invariant depends on one flag alone.
Hence in a proper factorization one factor pairs the first flag with
the third and the other pairs the second with the third. For two flags
the possible degrees are $(\lambda,\lambda^*)$, by duality of
irreducible representations. The third weight would have to be
$\omega_{N-a}+\omega_{N-b}$. Equality with $\omega_c+\omega_d$
forces $t=a$ or $t=b$, both excluded. Factoriality now gives
primality, and Lemma~\ref{lem:level-Rees} applies to the lift. For
fixed $a,b$, the larger index $d=N-t$ distinguishes the interior
values of $t$. The degrees and levels distinguish all remaining pairs.
\end{proof}
\section{The determinant seed}\label{sec:source-seed}

\subsection{Variables and exchange polynomials}
We use the conventions of Lam and Pylyavskyy \cite{LP}. An \emph{LP seed}
over a unique factorization domain $S$ consists of algebraically
independent mutable variables $x_1,\ldots,x_r$ and irreducible exchange
polynomials $F_i\in S[x_1,\ldots,x_r]$. Each $F_i$ is independent of
$x_i$ and has no variable as a factor. The \emph{exchange Laurent polynomial}
$\widehat F_i$ is obtained by multiplying $F_i$ by a Laurent monomial
in the other mutable variables with all exponents nonpositive. For each $j\ne i$, substituting $F_j/x'_j$
for $x_j$ in $\widehat F_i$ must give a Laurent polynomial indivisible
by $F_j$. We call the monomial $F_i/\widehat F_i$ its \emph{normalizing monomial}. Mutation replaces $x_i$ by $x'_i=\widehat F_i/x_i$.
By the LP starfish theorem \cite[Theorem~1.3]{Fei}, the upper LP algebra
$\mathcal U_{\mathrm{LP},S}(\Sigma)$ is the intersection of the initial Laurent ring
and the Laurent rings of its $r$ immediate neighbors.

We index the determinant sections on two diagonals $b=a,a+1$. Write
\begin{align*}
 U_i&=Q_{0,i+1} &&(0\le i\le N-2),&
 V_i&=Q_{i0} &&(1\le i\le N-1),\\
 X_{a,t}&=E_{a,a;t} &&(1\le a<N),&
 Y_{a,t}&=E_{a,a+1;t} &&(1\le a<N-1).
\end{align*}
For $X$ and $Y$, $t$ ranges from $\max(0,a+b-N)$ through $a-1$.
For $t=a$ we use the conventions
\begin{equation}\label{eq:product-endpoints} X_{a,a}=V_a U_{a-1},\qquad Y_{a,a}=V_a U_a.\end{equation}
The frozen coordinates are $z,U_0,V_{N-1}$ and the determinant with
smallest $t$ for each $a,b$. These are the sections in
\eqref{eq:source-frozen}. The remaining $U_i,V_i$ give $2(N-2)$
mutable coordinates of level one. By Proposition~\ref{prop:exact-level-two}
the remaining $X,Y$ give $\binom{N-2}{2}$ of level two.

For the exchange-polynomial calculation we treat the mutable variables
and frozen sections as indeterminates. Let $\ell(A)$ denote the level of a monomial $A$. For two monomials
$A,B$ of the same three weights, let $L=\max(\ell(A),\ell(B))$ and define
\begin{equation}\label{eq:homogenize} \mathsf H(A,B)= \frac{z^{L-\ell(A)}A+z^{L-\ell(B)}B}{\gcd(A,B)}.\end{equation}
In taking the monomial greatest common divisor we first substitute
\eqref{eq:product-endpoints}. With $D_i=X_{i,i-1}$ and
$B_i^{\mathrm{src}}=Y_{i,i-1}$, the exchange polynomials are
\begin{align}
 F_{U_i}=F_{V_i}
 &=\mathsf H(D_iD_{i+1},B_i^{\mathrm{src}}U_{i-1}V_{i+1}),
      &&1\le i\le N-2,\label{eq:source-pair}\\
 F_{X_{a,t}}
 &=\mathsf H(X_{a,t+1}Y_{a-1,t-1}Y_{a,t},
              X_{a,t-1}Y_{a-1,t}Y_{a,t+1}),\notag
\\
 F_{Y_{a,t}}
 &=\mathsf H(Y_{a,t+1}X_{a,t-1}X_{a+1,t},
              Y_{a,t-1}X_{a,t}X_{a+1,t+1}).\label{eq:source-Y}
\end{align}
The last two formulas apply to the mutable $X,Y$ coordinates.
To fix the signs in these exchanges, first choose $U_{b-1}$ to lift
$\det(C_{[N-b]},B_{[b]})$, the increasing-row tail minor in
the opposite-flags chart. Choose $V_i$ to lift $\det(A_{[i]},C_{[N-i]})$,
which has value $d_1\cdots d_i$ there. With the signs of~\eqref{eq:coproduct-determinant},
the two terms of each minor relation occur with opposite signs. To obtain the
sums above, multiply $E_{a,b;t}$ by $(-1)^{h(a,t)}$ with
$h(a,t)=at+\binom t2$, and multiply $V_i$ by $(-1)^{\binom{i+1}{2}}$.
We use these signed coordinates from now on, including their signs for the
frozen sections in~\eqref{eq:source-frozen}.
Since $h(a,a)\equiv\binom{a+1}{2}\pmod2$, the product conventions
\eqref{eq:product-endpoints} hold. The identity $h(a,t+1)-h(a,t)=a+t$
gives sign-exponent differences $1,-1$ for the $X,Y$ exchanges and
$i(i-1)-1$ for the paired exchange, all odd.

\begin{proposition}\label{prop:source-hats}
The polynomials \eqref{eq:source-pair}--\eqref{eq:source-Y} are
irreducible. Only the pairs $U_i,V_i$ have equal exchange polynomials.
Their exchange Laurent polynomials are
\begin{equation}\label{eq:source-hats} \widehat F_{U_i}=F_{U_i}/V_i,\qquad \widehat F_{V_i}=F_{V_i}/U_i, \qquad \widehat F_X=F_X,\qquad \widehat F_Y=F_Y .\end{equation}
\end{proposition}
\begin{proof}
The two monomials in each binomial are coprime. Their exponent
difference has an entry $1$ or $-1$, as one sees in the minor
of Proposition~\ref{prop:saturated} below. The difference is primitive,
so the binomial is irreducible in the Laurent ring and hence in the
polynomial ring. That same minor shows that different unpaired
exponent differences are linearly independent. In particular their
binomials cannot be associates. For the substitution at $j\ne i$,
if $F_i$ involves $x_j$ one term is independent of $x_j$
and stays a monomial modulo $F_j$. If $F_i$ omits $x_j$, its
$F_j$-adic order is one for an equal pair and zero otherwise.
This gives \eqref{eq:source-hats}.
\end{proof}

\subsection{Birational coordinates}\label{sec:birational}
We show that these $d_N$ functions generate $\Frac R_N$. After
fixing the first and third flags in opposite position, their pairings
$V_i$ account for the torus of their relative positions. What remains
is to reconstruct the middle flag from the minors $I(a,b,t)$ and the
tail minors $U_{b-1}$ (the last $b$ rows in the first $b$ columns).
We can work with $\mathrm{GL}_N/U_+$ by adjoining the determinant
to the data. On a dense open set, column operations give a representative
\[
B=\begin{pmatrix}\alpha& y& d\\ x&H&0\\ p&0&0\end{pmatrix},\qquad H\in\mathrm{GL}_{N-2}.
\]
To obtain it, clear the last row to the right of $p$, then use the
middle columns to clear the middle entries of the last column. The
freedom in $H$ is right multiplication by an upper unitriangular matrix.

Every interior $X,Y$ minor contains the last row and omits the first.
Expansion along the last row and division by $\pm p$ give the minor of
$H$ indexed by $(a-1,b-1,t-1)$ in size $N-2$. These are all the
selected $X,Y$ minors of $H$, including those with smallest $t$.
In the same way the tail minors of $B$ give $p$, all tail minors of
$H$, and $\det H$. Induction thus recovers a representative of $H$.

Write $M_{a,b;t}$ for the minor with row set $I(a,b,t)$ in size
$N-2$, taken in this representative of $H$. The empty minor equals
one. The remaining $X,Y$ minors of $B$ each have $t=\max(0,a+b-N)$.
We reconstruct $x$ and $y$ by expanding these along their first
column or first row. Index their middle entries by $1,\ldots,N-2$.
\begin{itemize}
\item If $a+b<N$, the row interval is $[c,N-a)$, with $c=N-a-b$.
The coefficient of $x_c$ is $\pm M_{a-1,b-1;0}$, and only $x_j$ with
$j\ge c$ occur. As $c$ runs from $N-2$ down to $1$, we recover $x$.
\item If $a+b>N$, write $r=N-a$, $q=2N-a-b$, and $y=vH$.
The rows are $[0,r)\cup[q,N)$. After expansion along the last row,
a row of $H$ from outside $[r,q)$ gives a repeated row, so only
$v_r,\ldots,v_{q-1}$ occur. The coefficient of $v_{q-1}$ is
$\pm p M_{a-1,b-1;a+b-N}$. As $q-1$ runs from $1$ to $N-2$,
we recover $v$ and thus $y$.
\end{itemize}
These coefficients are generically nonzero minors of $H$, including
$\det H$ when $b=N-1$ in the second case. The unique minor with
$a+b=N$ has nonzero coefficient $\pm M_{a-1,b-1;0}$ on $\alpha$ and determines $\alpha$. Finally $\det B=-pd\det H$ determines $d$.
In size one the determinant suffices. In size two the tail minor gives
$p$, the remaining one-by-one minor gives $\alpha$, and $\det B=-pd$.
Restoring the pairings and the level coordinate $z$ proves
\begin{equation}\label{eq:source-frac} \Frac\C[z,U_i,V_i,X_{a,t},Y_{a,t}]=\Frac R_N .\end{equation}
Since the number of coordinates is $\dim R_N$, they are algebraically
independent. Together with Proposition~\ref{prop:source-hats} this
defines the LP seed $\Sigma_N$ over $S_N=\C[f_0,\ldots,f_{2N-1}]$.
\subsection{The first mutations}\label{sec:first-mutations}
We verify that the variables obtained by one mutation are regular sections. Write
$\Delta_I^a$ for the minor of the first $a$ columns with row set $I$.
In the next two identities a common set of $a-2$ rows is understood in
every subscript. The other row indices are written in increasing order.
The Pl\"ucker relations for the first $a$ and $a+1$ columns give
\begin{align*}
 &\Delta_{DE}^a\Delta_{BC}^a\Delta_{ABE}^{a+1}
 -\Delta_{AB}^a\Delta_{CE}^a\Delta_{BDE}^{a+1}
 =\Delta_{BE}^a\bigl(\Delta_{CE}^a\Delta_{ABD}^{a+1}
                     -\Delta_{CD}^a\Delta_{ABE}^{a+1}\bigr),\\
 &\Delta_{CDE}^{a+1}\Delta_{BC}^a\Delta_{ABE}^{a+1}
 -\Delta_{ABC}^{a+1}\Delta_{CE}^a\Delta_{BDE}^{a+1}
 =\Delta_{BCE}^{a+1}\bigl(\Delta_{AC}^a\Delta_{BDE}^{a+1}
                     -\Delta_{BC}^a\Delta_{ADE}^{a+1}\bigr).
\end{align*}
For the $X_{a,t}$ exchange take $p=N-2a+t,\ r=N-a,\ q=N-t$.
The common rows are $[p+1,r)\cup[q+1,N)$, and
$(A,B,C,D,E)=(p-1,p,r,q-1,q)$. The old variable corresponds to
$\Delta_{BE}^a$. For $Y_{a,t}$, take $p=N-2a-1+t$, with the
same $r,q$. The common rows are $[p+1,r-1)\cup[q+1,N)$, and
$(A,B,C,D,E)=(p-1,p,r-1,q-1,q)$. The old variable corresponds to
$\Delta_{BCE}^{a+1}$. A determinant with two equal row indices is zero.
Thus in either case the old variable divides the exchange numerator
on the opposite-flags chart. The corresponding tensor invariant is prime in
$\mathfrak T_N$ and nonassociate to every pairing inverted on that chart. Divisibility therefore
holds in $\mathfrak T_N$, and survives the common monomial cancellation
in \eqref{eq:homogenize}. For the paired directions the two-by-two
minor identity in increasing-row coordinates, at $z=1$ before the rescalings by $h(a,t)$ and $\binom{i+1}{2}$, reads
\[ D_iD_{i+1}-B_i^{\mathrm{src}}U_{i-1}V_{i+1} = U_i V_i E_{i+1,i;i-1}. \]
The pairings on the two sides restore the same three weights, so the
identity holds on all three flags.

Write the resulting tensor-invariant identity as $Dv=P$, where
$D$ is the old variable times any partner in the denominator of
\eqref{eq:source-hats}, evaluated at $z=1$. If the homogeneous
numerator has level $L$, then $\delta(v)=\delta(P)-\delta(D)
\le L-\delta(D)$. All factors of $D$ have their minimal levels,
so $vz^{L-\delta(D)}$ is the replacement variable.

For $U_i$ the new second weight is $\omega_i$, which cannot
contain the old second weight $\omega_{i+1}$. For $V_i$ the same
argument uses the first flag. For an interior entry with third weight
$\omega_c+\omega_d$, the third weight of the replacement variable before
common monomial cancellation is
$\omega_{c-1}+\omega_{c+1}+\omega_{d-1}+\omega_{d+1}$.
Since $d-c\ge2$, neither $\omega_c$ nor $\omega_d$ occurs.
Canceling a common monomial can only decrease the coefficients of these
weights. Thus each initial mutable variable is coprime to its replacement.

\section{The canonical form and the upper LP algebra}\label{sec:canonical}

\subsection{The canonical degree}\label{sec:canonical-form-proof}
\begin{proposition}\label{prop:canonical-degree}
The reflexive canonical module of $R_N$ has a homogeneous generator
$\Omega_N$ of degree $\boldsymbol\kappa_N=(2\rho,2\rho,2\rho;2N)$.
\end{proposition}
\begin{proof}
On $\mathcal B$ let $\mathcal L_\gamma$ be the line bundle of
weight and level $\gamma$. The canonical line of the unflagged
bundle stack is the inverse determinant line of the adjoint representation
\cite[\S7.11]{LaszloSorger}. Its level is $-2N$, since the trace form in
the adjoint representation of $\mathfrak{sl}_N$ is $2N$ times
that in the standard representation. The canonical bundle of each
flag fibre has weight $-2\rho$. Consequently
$\omega_{\mathcal B}=\mathcal L_{-\boldsymbol\kappa_N}$.

Consider the torus torsor $\mathcal P$ over $\mathcal B$ obtained by
framing the level line and the fundamental flag lines. Its relative
canonical line has the invariant logarithmic trivialization. In degree
$\gamma$ the direct image of $\omega_{\mathcal P}$ is therefore
$\omega_{\mathcal B}\otimes\mathcal L_\gamma$. Taking
$\gamma=\boldsymbol\kappa_N$ gives a nowhere-zero form $\Omega_N$.
Over the trivial-bundle locus the quotient of three decorated flags
with two specified flags opposite is the product of their pairing torus
and $G/U_+$, with an additional torus coordinate for the level.
Its function field is $\Frac R_N$. These three opens cover every
height-one point of $R_N[z^{-1}]$ because failure of all three oppositeness
conditions requires vanishing of pairings from different pairs of flags,
and these are nonassociate primes. On each such open the affine
completion of the third decorated flag adds a set of codimension at
least two. Thus $\Omega_N$ has order zero at all these points.

\smallskip
\noindent\emph{Order along the vacuum.}
For a bundle $E=\bigoplus_i\OO(a_i)$, its splitting stratum in the
bundle stack has codimension
$h^1(\operatorname{End}E)=\sum_{i,j}\max(a_i-a_j-1,0)$.
Indeed the stratum is the classifying stack of $\operatorname{Aut}(E)$,
and the bundle stack is smooth with tangent complex
$R\Gamma(\operatorname{End}_0 E)[1]$, where the subscript denotes
trace-zero endomorphisms. The only nontrivial splitting type of
codimension one is $E_0=\OO(-1)\oplus\OO^{N-2}\oplus\OO(1)$.
There must be a single ordered pair of extreme degrees differing by
two, all other degrees at their midpoint, and their sum must be zero.
The smooth decoration and framing maps preserve these codimensions.
The vacuum is the canonical determinant-of-cohomology section for
$E(-1)$, normalized on the trivial-bundle locus \cite[\S10]{BGM}.
In the family of extensions of $\OO(1)$ by $\OO(-1)$, write
$\varepsilon\in H^1(\OO(-2))\simeq\C$ for the extension class.
After twisting by $\OO(-1)$, the connecting map from $H^0(\OO)$ to
$H^1(\OO(-2))$ is multiplication by $\varepsilon$. Its determinant
is a local equation for the vacuum divisor, so the vacuum vanishes simply.

In the splitting order of $E_0$, its automorphisms are lower block triangular.
Choose the standard decorated flag at two points and reverse the middle summands
at the third. The diagonal blocks must be the identity, and the off-diagonal
entries vanish at three points and have degree at most two. The stabilizer is
therefore trivial. The flag conditions are linear on the difference from the
identity, so a generic triple also has trivial stabilizer.
We may thus work near the generic point of the stratum on a smooth
algebraic space with a prime divisor $D$ given by the splitting $E_0$.

For a nonconstant homogeneous tensor invariant $a$, the minimal lift
$az^{\delta(a)}$ has order zero along $D$. Otherwise division by $z$ would give
a section regular in codimension one, hence everywhere on a smooth atlas,
contradicting minimality. Constants also have order zero. In a sum, leading
coefficients of distinct multidegrees have different framing-torus characters
and cannot cancel. Thus the valuation along $D$ is~\eqref{eq:vacuum-order},
with valuation ring $(R_N)_{(z)}$. The form $\Omega_N$ has order zero there,
and normality extends its trivialization to the reflexive canonical module.
\end{proof}

\subsection{The upper LP algebra}
\begin{theorem}\label{thm:source-upper}
The determinant seed satisfies
\[ R_N=\mathcal U_{\mathrm{LP},S_N}(\Sigma_N),\qquad R_N[(x_1\cdots x_{r_N})^{-1}]=S_N[x_1^{\pm1},\ldots,x_{r_N}^{\pm1}]. \]
Order all mutable variables and frozen sections and denote them by $u$.
Up to scalar normalization of $\Omega_N$, we have
\begin{equation}\label{eq:source-volume} \frac{\Omega_N}{\prod_{j=0}^{2N-1}f_j}=\bigwedge_u d\log u .\end{equation}
\end{theorem}
\begin{proof}
Write $R=R_N$, $S=S_N$, $r=r_N$ and $M=\prod_{i=1}^r x_i$.
Define the Jacobian $J$ by
$\bigwedge_i dx_i\wedge\bigwedge_jdf_j=J\Omega_N$.
It is regular in codimension one and hence belongs to $R$.
Birationality \eqref{eq:source-frac} gives $J\ne0$.
Replacing $x_i$ by its first mutation $x_i'$ gives another
regular coefficient $J_i'$. Differentiating
$x_ix_i'=\widehat F_i$ and wedging with the other coordinate
differentials gives $x_i'J=-x_iJ_i'$. Since $x_i$ and $x_i'$
are coprime, each $x_i$ divides $J$. The mutables are distinct
primes, so $M$ divides $J$. By \eqref{eq:frozen-degree} and
Proposition~\ref{prop:canonical-degree}, $J/M$ has degree zero.
It is a nonzero scalar. This proves \eqref{eq:source-volume} and gives
$J_i'=-(J/M)x_i'\prod_{j\ne i}x_j$.

Set $A=S[x_1^{\pm1},\ldots,x_r^{\pm1}]$ and $B=R[M^{-1}]$.
By factoriality of $R$ and primality of the $x_i$, the inclusion
$A\subset B$ induces equality on units. Thus an irreducible $p\in A$ remains
a nonunit in the factorial ring $B$ and lies in some height-one prime $Q\subset B$. At $Q$
the source is smooth and $J$ is a unit. The birational morphism
$\Spec B\to\Spec A$ is thus \'etale there. Its image has codimension
one and belongs to $V(p)$, so $B_Q$ dominates $A_{(p)}$.
These are discrete valuation rings in the same field and hence agree.
Intersecting over $p$ gives $B=A$.

Fix $i$, and let $C_i=S[x_j^{\pm1}:j\ne i]$.
Then $E=\widehat F_i$ is prime in $C_i$: its Laurent monomial
factor is a unit, and the irreducible polynomial $F_i$ remains a
nonunit after localization. The adjacent Laurent ring
$A_i=C_i[(x_i')^{\pm1}]$ agrees with $A$ after inverting $E$.
At the generic point of $V(x_i)$, the coordinates of $A_i$ are
regular and its mutables are units. Here $J_i'$ is a unit, so the map
to $\Spec A_i$ is \'etale. Its image is the generic point of $V(E)$.
As above, $R_{(x_i)}=(A_i)_{(E)}$. Thus every element of $R$
is regular at every height-one prime of $A_i$, giving $R\subseteq A_i$.

We have shown that $R$ lies in the initial and adjacent Laurent rings. Each first mutant belongs to
$R$, and the mutable coordinates are pairwise nonassociate primes. Since $R$ is normal and no
height-one prime contains two of these coordinates, the divisorial criterion
\cite[Proposition~B.8]{Foundations} gives $R=\mathcal U_{\mathrm{LP},S}(\Sigma_N)$.
\end{proof}

For $N=2$ the determinant seed has four frozen sections and no mutable variables.
By Theorem~\ref{thm:source-upper}, $R_2$ is the polynomial ring in those sections. Inverting them gives a
four-dimensional torus whose mirror has the four dual coordinate characters as its boundary functions.

For $N=3$ Manon's three-point presentation \cite[Theorem~10]{Manon3}
takes the form
\begin{equation}\label{eq:SL3} R_3=\C[a,b,c,d,e,f,x,y,w]/(xyw-abc-def).\end{equation}
Here $a,b,c,d,e,f$ are the six frozen sections of
\eqref{eq:source-frozen}, ordered and signed so that the paired exchange
polynomial is $F=abc+def$. Mutation replaces $x$ or $y$ by
$w=F/(xy)$, so the mutable pairs are $\{x,y\},\{y,w\},\{w,x\}$.
All nine generators have level one and the relation has level three, so the Hilbert series
in the level grading is $(1-t^3)/(1-t)^9$.

\subsection{Smoothness and singularities}
In the affine completion of $(G/U_+)^3$, the product of the
dehomogenized frozen sections has weights $(2\rho,2\rho,2\rho)$.
The fundamental Pl\"ucker coordinates generate the affine flag algebra by
Cartan multiplication. At each flag the product has positive degree in every
fundamental weight, so it vanishes if any fundamental Pl\"ucker vector vanishes.
Thus the principal open of this product lies in the smooth variety
$(G/U_+)^3$. There every stabilizer is contained in a conjugate of
$U_+$, while the stabilizer of a closed orbit in an affine $G$-variety
is reductive. It follows that every closed orbit has trivial stabilizer
and dimension $\dim G$. A nonclosed orbit would have a closed orbit
of smaller dimension in its closure. Hence the action is free with
closed orbits, and Luna's \'etale slice theorem gives a smooth quotient
\cite{Luna}. Its product with the vacuum torus is $\sourceopen$.

\begin{corollary}\label{cor:conformal-canonical}
The pair $(\Spec R_N,\sum_j V(f_j))$ is log canonical and $\Spec R_N$
has canonical singularities. The algebra $R_N$ is Gorenstein with
dualizing module $R_N(-\boldsymbol\kappa_N)$.
\end{corollary}
\begin{proof}
Let $E$ be a prime divisor on a smooth birational model over $\Spec R_N$.
At its generic point write each seed coordinate as $u=s^{m_u}v_u$ with
$s$ a uniformizer and $v_u$ a unit. Since $d\log u=m_u\,ds/s+d\log v_u$,
each nonzero term in the wedge of these differentials contains at most
one factor $ds/s$. By~\eqref{eq:source-volume} the form
$\Omega_N/\prod_j f_j$ has order at least $-1$ along $E$, which gives log canonicity.
If the centre of $E$ is contained in the boundary, then $\ord_E(f_j)>0$ for
some $j$, and $\ord_E(\Omega_N)\ge-1+\sum_j\ord_E(f_j)\ge0$. If the centre meets $\sourceopen$, its generic point lies in that smooth open. Thus $\Spec R_N$ is canonical.
Canonical singularities in characteristic zero are rational and
Cohen--Macaulay \cite[Theorem~5.22]{KollarMori}. Proposition~\ref{prop:canonical-degree}
therefore identifies the dualizing module and proves it is invertible.
\end{proof}

\section{The grading and the frozen coefficients}\label{sec:lattices}

\subsection{The lattice of exponent differences}
Order the two terms in each binomial as in \eqref{eq:source-pair}--\eqref{eq:source-Y}.
The exponent difference is the exponent vector of the quotient of the first
monomial by the second, including the frozen exponents. Let $\mathsf B_N$
be the $q_N$-by-$d_N$ matrix of these differences with only one copy
for each pair $U_a,V_a$. For $a=1,\ldots,N-2$, order the exchanges
by increasing $t$, taking $X_{a,t}$ before $Y_{a,t}$ whenever both
occur, and place the paired exchange last.

\begin{proposition}\label{prop:saturated}
The matrix $\mathsf B_N$ has an upper unitriangular maximal minor.
Its integral row span $L_N$ is a saturated sublattice of $\Z^{d_N}$
of rank $q_N$.
\end{proposition}
\begin{proof}
For the exchanges $X_{a,t}$, $Y_{a,t}$, and $U_a,V_a$, choose
the columns $Y_{a-1,t-1}$, $X_{a,t-1}$, and $X_{a,a-1}$,
respectively. All are distinct seed coordinates. In the first case
the chosen column has entry one in the exponent-difference vector
and can have nonzero entries elsewhere only at
smaller $a$, or at the same $a$ and smaller $t$. In the second,
its other occurrences lie at smaller $a$ or earlier in the ordering
for $a$, including the $X_{a,t}$ exchange. In the third case every
other occurrence precedes the paired exchange. The corresponding
square submatrix has ones on the diagonal and zeros below.
\end{proof}

The columns outside this minor correspond to the coordinates
\begin{equation}\label{eq:character-complement}
\begin{aligned}
 \mathcal G_N={}&\{z,U_0,\ldots,U_{N-2},V_1,\ldots,V_{N-1}\}\\
 &{}\cup\{X_{a,2a-N}:\lceil N/2\rceil\le a\le N-1\}\\
 &{}\cup\{Y_{a,2a+1-N}:\lceil(N-1)/2\rceil\le a\le N-2\}.
\end{aligned}
\end{equation}
The exchange monomial ratios and the $3N-2$ elements of $\mathcal G_N$ form
an integral basis of the extended character lattice by the unitriangular minor.
For $N\ge3$ this lattice complement includes mutable coordinates.

\subsection{The degree map}
Write $P$ for the weight lattice of $G$. The map
$D_N^{\mathrm{src}}:\Z^{d_N}\to P^3\oplus\Z$ sends the standard basis vector
for each mutable variable or frozen section to its multidegree. Besides $\deg z=(0,0,0;1)$, the columns are
\begin{align*}
 \deg U_i&=(0,\omega_{i+1},\omega_{N-i-1};1),&
 \deg V_i&=(\omega_i,0,\omega_{N-i};1),\\
 \deg E_{a,b;t}&=(\omega_a,\omega_b,\omega_{N-a-b+t}+\omega_{N-t};
                \delta(e_{a,b;t})) &&(b=a,\ a+1).
\end{align*}

For a weight $\lambda=\sum_i\lambda_i\omega_i$, the scalar matrix $\xi I\in\SL_N$ acts on the corresponding highest-weight module by $\xi^{\sum_i i\lambda_i}$. Define
\[ \Gamma_N=\{(\lambda,\mu,\nu;\ell)\in P^3\oplus\Z:\textstyle\sum_{i=1}^{N-1}i(\lambda_i+\mu_i+\nu_i)\equiv0\pmod N\}. \]

\begin{theorem}\label{thm:degree-lattice}
The image of the degree map is $\Gamma_N$, of
index $N$ in $P^3\oplus\Z$. The sequence
$0\to L_N\to\Z^{d_N}\xrightarrow{D_N^{\mathrm{src}}}\Gamma_N\to0$
is exact.
\end{theorem}
\begin{proof}
All columns satisfy the central congruence. The degrees of $z$, the
$U_i$, and the $V_i$ eliminate the level and the first two weights.
After subtracting their contributions, the other elements of
\eqref{eq:character-complement} give in the third weight lattice the relations
\[ \omega_j-\omega_{\lfloor j/2\rfloor}-\omega_{\lceil j/2\rceil}, \qquad 2\le j\le N,\quad \omega_N=0 . \]
Induction expresses every $\omega_j$ with $j<N$ as $j\omega_1$
in the quotient, and the last relation gives $N\omega_1=0$.
The central character sends $\omega_1$ to $1\bmod N$, proving the
index assertion. Homogeneity gives $L_N\subseteq\ker D_N^{\mathrm{src}}$.
Both lattices have rank $d_N-(3N-2)=q_N$, and $L_N$ is saturated
by Proposition~\ref{prop:saturated}.
\end{proof}

After inversion of the frozen variables, the degree lattice also describes the diagonal symmetries
of the algebra. By \cite[Corollary~1.4]{Foundations}, the translations of the initial torus preserving
$\OO(\sourceopen)$ form $\operatorname{Hom}(\Z^{d_N}/L_N,\C^\times)$, which the degree map
identifies with $\operatorname{Hom}(\Gamma_N,\C^\times)$.

\subsection{Splitting off coefficient tori}\label{sec:essential-coefficient}
Write $d_a=f_{2a}$ and $s_a=f_{2a+1}$ for $a\in\Z/N\Z$. Let
$\delta_N:\Z^{2N}\to\Gamma_N$ be the restriction of the degree map
to their exponent lattice.

\begin{lemma}\label{lem:frozen-degree-primitive}
The image $\Gamma_{N,\mathrm{fr}}$ of $\delta_N$ is saturated in $\Gamma_N$.
The kernel of $\delta_N$ is zero for even $N$. For odd $N$ it is generated by $\sum_a(e_{s_a}-e_{d_a})$, where $e_u$
denotes the exponent vector of a frozen coordinate $u$.
\end{lemma}
\begin{proof}
Consider $\sum_a(\alpha_a\deg d_a+\beta_a\deg s_a)$ in weight and level coordinates,
with coefficients in $\mathbb Q$ or $\mathbb Q/\Z$. Suppose all its coordinates vanish. The first two weights give
$\alpha_i+\beta_i=\alpha_i+\beta_{i-1}=0$ for $i\ne0$. Thus $\beta_a=t$
and $\alpha_a=-t$ for every $a$, using the level for $\alpha_0$.
For odd $N$ the third weights cancel because doubling permutes the residues
modulo $N$. For $N=2m$ the third weight is
\[ 2t\Bigl(\sum_{\substack{1\le j<N\\j\ \mathrm{odd}}}\omega_j-\sum_{\substack{1\le j<N\\j\ \mathrm{even}}}\omega_j\Bigr). \]
Over $\mathbb Q$ this proves the kernel assertion. For saturation, reduce the
coefficients of a rational combination of integral degree in $\Gamma_N$ modulo
$\Z$. Subtracting integral multiples of the frozen degrees leaves constant
coefficients $-t,t$ for a rational lift of $t$. For odd $N$ the remaining degree
is zero. For $N=2m$, integrality of the third weight gives $2t\in\Z$ and its
central charge is $m(2t)\bmod 2m$. This charge vanishes in $\Gamma_N$, so
$t\in\Z$ and the original degree is an integral combination of frozen degrees.
\end{proof}

Write $A_N$ for the mutable columns of $\mathsf B_N$. Exactness of
the degree sequence gives
$\Z^{r_N}/\operatorname{row}_{\Z}(A_N)\simeq
\Gamma_N/\Gamma_{N,\mathrm{fr}}$ by quotienting out the frozen
coordinates. In particular every nonzero Smith invariant factor of
$A_N$ is one. Its rank is $q_N$ for even $N$ and $q_N-1$ for odd $N$.

\begin{theorem}\label{thm:conformal-coefficient-reduction}
For even $N$, set $S_0=\C$ and $h=2N$. For odd $N$, set
$S_0=\C[\kappa_N^{\pm1}]$, $h=2N-1$, where $\kappa_N=(\prod_a s_a)/(\prod_a d_a)$.
There is an LP seed $\Sigma_N^{\mathrm{red}}$ over $S_0$ for which
$\sourceopen\simeq X_N^{\mathrm{red}}\times(\Gm)^h$, with
$X_N^{\mathrm{red}}=\Spec\mathcal U_{\mathrm{LP},S_0}(\Sigma_N^{\mathrm{red}})$.
This isomorphism splits the logarithmic volume form up to sign and
commutes with mutation up to coefficient units. The reduced variety
is smooth, affine and factorial, of dimension $d_N-h$.
\end{theorem}
\begin{proof}
Choose $t_1,\ldots,t_h$ to be all frozen coordinates for even $N$,
and $f_0,\ldots,f_{2N-2}$ for odd $N$. In the latter case the exponent
of $f_{2N-1}$ in $\kappa_N$ is one, so $\kappa_N,t_1,\ldots,t_h$
are a basis of the frozen character lattice. By Lemma~\ref{lem:frozen-degree-primitive}
the degrees of the $t_j$ form a basis of a direct summand of $\Gamma_N$.
Choose a retraction $\pi:\Gamma_N\to\Z^h$ in this basis. Give
$\OO(\sourceopen)$ the grading $\pi\circ\deg$, and write $A_0$ for its
degree-zero subring. With $t^v=\prod_j t_j^{v_j}$, every homogeneous element
$g$ of degree $v$ is uniquely $t^v(t^{-v}g)$ with $t^{-v}g\in A_0$.
Thus $\OO(\sourceopen)=A_0[t_1^{\pm1},\ldots,t_h^{\pm1}]$.

To identify $A_0$, replace each mutable variable $x$ by
$x\,t^{-\pi(\deg x)}$. Homogeneity makes each rescaled exchange a polynomial
over $S_0$ times a Laurent monomial in the $t_j$. Adjoining independent
Laurent variables preserves irreducibility and reflects divisibility between
polynomials over $S_0$. Thus both normalization and mutation descend to $S_0$
up to coefficient units. In each seed the degree-zero Laurent ring is exactly
the Laurent ring of the rescaled variables over $S_0$. Inverting the frozen
product commutes with the finite intersection in the starfish theorem.
Taking degree zero for the projected grading $\pi\circ\deg$ now gives
$A_0=\mathcal U_{\mathrm{LP},S_0}(\Sigma_N^{\mathrm{red}})$.
The variety $X_N^{\mathrm{red}}=\Spec A_0$ is smooth by smooth descent and factorial
because a Laurent polynomial ring over a domain can be factorial only
if the domain is factorial. Finally the integral monomial change of
coordinates splits the wedge in \eqref{eq:source-volume} into the
reduced form and $\bigwedge_j d\log t_j$, up to orientation.
\end{proof}

For the original multigrading, the degree-zero frozen characters form the
trivial group for even $N$ and the infinite cyclic group generated by
$\kappa_N$ for odd $N$.
In the odd case monomial rescalings of the mutable variables cannot
eliminate $\kappa_N$, since the mutable columns have rank $q_N-1$
and the full matrix has rank $q_N$. More generally, every homogeneous
binomial seed in this mutation class has exponent matrix of rank at
most $q_N$. Degree mutation replaces a single degree by its negative
plus a combination of the others, preserving the degree image.
Consequently the exponent differences lie in a kernel of rank $q_N$,
which is strictly less than $r_N$ when $N\ge3$.

\section{The half-spin cone}\label{sec:half-spin-cone}

\subsection{The interval seed}\label{sec:spinor}

For the rest of the mirror construction assume $N\ge3$. Let
$\widehat{\mathbb S}_{N+1}$ denote the affine cone over one component of the
Grassmannian of maximal isotropic subspaces of a $(2N+2)$-dimensional
quadratic space, in its half-spin embedding. Its homogeneous coordinates
$p_I$ are indexed by even subsets $I$ of $[N+1]=\{1,\ldots,N+1\}$. On the
chart $p_\varnothing\ne0$ they are $p_I=p_\varnothing\Pf(B_I)$, where
$B_I$ is the principal submatrix of an alternating matrix $B$ and
$\Pf(B_\varnothing)=1$.

For $S\subseteq[N]$, let $S^+=S$ if $|S|$ is even and
$S^+=S\cup\{N+1\}$ otherwise. We use the signed spinor coordinate
$q_S=\epsilon(|S|)p_{S^+}$, where $\epsilon(j)=-1$ for
$j\equiv0\pmod4$ and $\epsilon(j)=1$ otherwise. Write $Sa=S\cup\{a\}$,
and similarly for several indices. For $a<b<c$ outside $S$, the Wick
relation in these signs is the multidimensional cube recurrence
\cite{HS,Minuscule}
\[ q_{Sac}q_{Sb}=q_Sq_{Sabc}+q_{Sab}q_{Sc}+q_{Sbc}q_{Sa}. \]

Write $h=q_\varnothing$, $Z_{ij}=q_{[i,j]}$ for $1\le i\le j\le N$,
and $Z_{i,i-1}=h$. The \emph{interval seed} has one mutable variable
$Z_{ij}$ for each $(i,j)\in I_N=\{(i,j):2\le i\le j\le N-1\}$.
Its $2N$ frozen variables are $h$, the prefixes $Z_{1j}$ ($1\le j\le N$)
and the suffixes $Z_{iN}$ ($2\le i\le N$). Their product is $\Delta_N$.
Let $K_N$ be the Laurent polynomial ring in these variables and $N-2$
additional characters $\zeta_1,\ldots,\zeta_{N-2}$. At $i=j$ the exchange
polynomial is
\begin{equation}\label{eq:mirror-diag} F_{ii}^{\vee}=Z_{i-1,i-1}Z_{i,i+1} +hZ_{i-1,i+1}+Z_{i+1,i+1}Z_{i-1,i}.\end{equation}
For $i<j$ it is
\begin{align}\label{eq:mirror-offdiag}
 F_{ij}^{\vee}={}&Z_{i-1,j-1}Z_{i+1,j}Z_{i,j+1}
 +Z_{i+1,j-1}Z_{i-1,j}Z_{i,j+1}\\
 &+Z_{i-1,j+1}Z_{i,j-1}Z_{i+1,j}
 +Z_{i+1,j+1}Z_{i,j-1}Z_{i-1,j}.\nonumber
\end{align}
In both cases the exchange Laurent polynomial is $F^\vee_{ij}$ itself.
We write $\Sigma_N^\vee$ for the seed with the frozen coordinates inverted and the
$\zeta_i^{\pm1}$ adjoined. The corresponding result for the unlocalized half-spin
cone and its wiring seeds is \cite[Theorem~3.1 and \S3.4]{Minuscule}.
We give the local calculation for the open set used here.

Write $H=p_\varnothing=-h$ and $B=(b_{ij})$. On the big cell the coordinates
are $H^{\pm1}$ and the entries $b_{ij}$ with $i<j$. We have
$Z_{ii}=H b_{i,N+1}$. For $i<j$, expanding the Pfaffian for $Z_{ij}$
along its first row gives $\pm Z_{i+1,j-1}b_{ij}$ plus terms involving
only the $b_{k,N+1}$ and entries $b_{kl}$ with $l-k<j-i$. Thus all entries of
$B$, and hence all $q_S$, are integral Laurent polynomials in $h,Z_{ij}$.
This triangular change of coordinates has Jacobian
$J=\pm h^{2N-1}\prod_{a\in I_N} Z_a$ with respect to $H,b_{ij}$:
the diagonal factors are $\pm1$ for $h$, $H$ for the $N$ singletons,
and $\pm Z_{i+1,j-1}$ for $i<j$. Dividing by $h\prod_{i\le j} Z_{ij}$
gives a unit after inverting $\Delta_N$. Thus the logarithmic volume form
of the interval torus extends to the localized cone without zeros or poles.

The first mutations are regular on the cone. On the diagonal the cube
recurrence gives $Z'_{ii}=q_{\{i-1,i+1\}}$. For $i<j$, apply it to the triples
$(i-1,i,j)$ and $(i-1,i,j+1)$ over $[i+1,j-1]$ and $[i+1,j]$, respectively.
Eliminating $q_{\{i-1\}\cup[i+1,j]}$ gives
\[ Z'_{ij}=Z_{i,j-1}q_{\{i-1\}\cup[i+1,j+1]}-Z_{i,j+1}q_{\{i-1\}\cup[i+1,j-1]}. \]

Let $A=\C[H^{\pm1},b_{ij}:i<j][\Delta_N^{-1}]$. This ring is smooth and
factorial. Its mutable coordinates are pairwise nonassociate primes:
before localization they are distinct generic principal Pfaffians times
units, and none divides a frozen coordinate. By triangularity the initial
Laurent ring is $\mathcal L=A[(\prod_{a\in I_N}Z_a)^{-1}]$.
For each $a$ let $\mathcal L_a$ be the adjacent Laurent ring.
Choose a coordinate $Z_c$ occurring with exponent one in a single term of
$F^\vee_a$; for $a=(i,j)$ one can take $Z_{i-1,j+1}$.
The determinant obtained from $J$ by replacing $dZ_c$ by $dF^\vee_a$
is $\pm J\,\partial F^\vee_a/\partial Z_c$. The derivative is a monomial
in coordinates other than $Z_a$, so this determinant has order one along
$Z_a=0$. If $Z_a^2$ divided $F^\vee_a$, wedging $dF^\vee_a$ with
$dZ_a$ would give order at least two. Therefore $Z'_a=F^\vee_a/Z_a$
is a unit at the generic point of $Z_a=0$.

The adjacent Jacobian $-JZ'_a/Z_a$ is a unit there. As in the proof of
Theorem~\ref{thm:source-upper}, the resulting birational \'etale map identifies
$A_{(Z_a)}$ with $(\mathcal L_a)_{(F^\vee_a)}$: the exchange polynomial
is prime in the Laurent ring of the unchanged coordinates. Away from
$F^\vee_a=0$ the initial and adjacent Laurent rings agree. Thus every
element of $A$ is regular at all height-one primes of $\mathcal L_a$.
Conversely, the height-one localizations of $A$ away from the $(Z_a)$
are also localizations of $\mathcal L$. At each $(Z_a)$ the corresponding
localization of $\mathcal L_a$ equals $A_{(Z_a)}$. Normality gives
$A=\mathcal L\cap\bigcap_a\mathcal L_a$. Moreover, localizing $A$ at
$Z'_a$ and the unchanged mutable coordinates gives exactly $\mathcal L_a$,
so each adjacent chart is an open torus. By the starfish theorem, adjoining
the $\zeta_i^{\pm1}$ gives
\[ \OO(\mirroropen)=\C[\widehat{\mathbb S}_{N+1}][\Delta_N^{-1}][\zeta_1^{\pm1},\ldots,\zeta_{N-2}^{\pm1}]=\mathcal U_{\mathrm{LP},K_N}(\Sigma_N^\vee). \]

In each exchange polynomial, every term contains
a variable of exponent one that occurs in no other term. In order, these
variables are $Z_{i-1,i-1},h,Z_{i+1,i+1}$ on the diagonal and
$Z_{i-1,j-1},Z_{i+1,j-1},Z_{i-1,j+1},Z_{i+1,j+1}$ off it. Projecting
the differences from the first exponent onto the other distinguished
coordinates gives the standard basis. The \emph{Newton polytope}, the convex hull of the Laurent exponents, is therefore
a \emph{unimodular simplex} in the full character lattice and its only
lattice points are its vertices.

For $N=3$, a change of coefficient characters and a rescaling give
$YY'=1+\kappa_x+\kappa_y$ over a Laurent polynomial ring in seven variables.
With the other five coefficient characters omitted, this is the rank-one example
of \cite[\S9.3, following Theorem~9.7]{Foundations}. To see its mirror equation in
\eqref{eq:SL3}, invert the six frozen sections and set $W=w/(abc)$ and $\kappa=def/(abc)$.
Then $xyW=1+\kappa$.

\subsection{The representation model}
\label{sec:representation-model}

Gelfand and Zelevinsky realized a $\mathrm{GL}_N$ \emph{representation model}, containing each irreducible representation once, on an open
orbit in a component of the maximal isotropic Grassmannian for $\operatorname{SO}_{2N+2}$
\cite{GZModels}\cite[Theorem~5]{GZHigher}. We use the two scalar coordinates
of the affine half-spin cone to describe multiplication in a normalized $\SL_N$ model.
This description is independent of the mirror comparison in Section~\ref{sec:intrinsic-inputs}.

Give $V=\C^N$ its ordered standard basis and volume form. In the Pfaffian chart write
\[
H=p_\varnothing=-h,\qquad
 B=\begin{pmatrix}\Omega&v\\-v^{\mathsf T}&0\end{pmatrix},
 \qquad \Pi=p_{[N]^+}=\epsilon(N)Z_{1N}.
\]
For $\Omega\in\bigwedge^2V$ and $v\in V$ let
\[ \phi_{2a}=\Omega^{\wedge a}/a!,\qquad \phi_{2a+1}=v\wedge\Omega^{\wedge a}/a!. \]
The principal Pfaffian $p_{S^+}/H$ is the coefficient of $\bigwedge_{i\in S}e_i$ in $\phi_{|S|}$, with the factors in increasing order,
by expansion along the last column when $|S|$ is odd. The volume form identifies $\bigwedge^N V$ with $\C$, giving $\phi_N=\Pi/H$. Thus for $\mathscr R_N=\C[\widehat{\mathbb S}_{N+1}]$,
\[ \mathscr R_N/(H-1,\Pi-1)\simeq \mathscr A_N^{\mathrm{mod}}:=\C[V\oplus\textstyle\bigwedge^2V]/(\phi_N-1). \]

Let $P_+$ be the set of dominant integral weights and $V_\lambda$ the irreducible $\SL_N$-module of
highest weight $\lambda$. For a weight $\lambda=\sum_{j=1}^{N-1}a_j\omega_j$ in the full weight lattice,
set $L(\lambda)=\sum_j a_j$ and $w(\lambda)=\sum_j j a_j$. The cone grading gives each Pfaffian
coordinate degree one. The dilation $(v,\Omega)\mapsto(sv,s^2\Omega)$
fixes $H$ and gives $p_{S^+}$ weight $|S|$.

\begin{theorem}[Multiplication on the half-spin cone]\label{thm:model-endpoint-multiplication}
For $N\ge3$, the normalized algebra is $\bigoplus_{\lambda\in P_+}V_\lambda^*$
as an $\SL_N$-module. Each summand has a lift $\widetilde V_\lambda$
of bidegree $(L(\lambda),w(\lambda))$, and
\begin{equation}\label{eq:model-free-decomposition} \mathscr R_N=\bigoplus_{\lambda\in P_+} \C[H,\Pi]\otimes\widetilde V_\lambda .\end{equation}
For each nonzero component $m_{\lambda\mu}^{\nu}$ of multiplication in
$\mathscr A_N^{\mathrm{mod}}$, write
$\lambda+\mu-\nu=\sum_i m_i\alpha_i$ in the simple roots, with $m_i\in\NN$ by highest-weight theory. We write $\widetilde f$ for the lift of a vector $f$ in the corresponding summand. Then
\begin{equation}\label{eq:model-endpoint-product} \widetilde f_\lambda\widetilde g_\mu= \sum_\nu H^{m_1}\Pi^{m_{N-1}}\, \widetilde{m_{\lambda\mu}^{\nu}(f_\lambda,g_\mu)} .\end{equation}
\end{theorem}

\begin{proof}
Schur's summation identity
$\prod_i(1-x_i)^{-1}\prod_{i<j}(1-x_ix_j)^{-1}
 =\sum_{\ell(\xi)\le N}s_\xi(x)$
gives one copy of the dual of each irreducible polynomial $\mathrm{GL}_N$-module in
$\C[V\oplus\bigwedge^2V]$, where $s_\xi$ is the Schur polynomial indexed by a partition $\xi$ of length
$\ell(\xi)$ \cite[Introduction]{HKKO}.
Let $\psi_j$ be the $[1,j]$-coordinate of $\phi_j$, choosing the Borel
for which these are highest vectors. The nonzero products
$\phi_N^k\prod_j\psi_j^{a_j}$ account for all determinant shifts $k\ge0$
of the type labelled by $\lambda$. Multiplication by $\phi_N$ carries
one copy to the next, so $\phi_N=1$ leaves one copy of each $V_\lambda^*$.

On $H\ne0$ the corresponding highest vector in cone degree $d$ is $H^{d-k-L(\lambda)}\Pi^k\prod_{j=1}^{N-1}p_{[1,j]^+}^{a_j}$.
The distinct frozen Pfaffians $H,\Pi,p_{[1,j]^+}$ are pairwise nonassociate primes
\cite[Lemma~2.4]{Minuscule}. Hence the highest vector is regular precisely when
$d\ge k+L(\lambda)$. Distinct $k$ have distinct dilation weights.
Taking $k=0$ and $d=L(\lambda)$ defines the lift. Complete reducibility
in each degree gives~\eqref{eq:model-free-decomposition}.

Since $(H,\Pi)$ have bidegrees $(1,0),(1,N)$, a component with coefficient
$H^a\Pi^b$ satisfies
\[ a+b=L(\lambda+\mu-\nu)=m_1+m_{N-1},\qquad Nb=w(\lambda+\mu-\nu)=Nm_{N-1}. \]
Thus $a=m_1$ and $b=m_{N-1}$. Setting $H=\Pi=1$ recovers the component
map in~\eqref{eq:model-endpoint-product}.
\end{proof}

Let $\phi_j^\pm$ denote the prefix and suffix coordinates of $\phi_j$.
The target boundary factors of $\Delta_N$ are, with the signs fixed in
Section~\ref{sec:spinor},
\[ h=-H,\quad Z_{1N}=\epsilon(N)\Pi,\qquad Z_{1j}=\epsilon(j)H\phi_j^+,\quad Z_{N-j+1,N}=\epsilon(j)H\phi_j^- \quad(1\le j<N). \]

Inverting these $2N$ factors in the homogeneous algebra $\mathscr R_N$
and adjoining the $\zeta_i^{\pm1}$ gives $\OO(\mirroropen)$.
On the normalized model, consider the filtration
$F_d\mathscr A_N^{\mathrm{mod}}=\bigoplus_{L(\lambda)\le d}V_\lambda^*$.
Its Rees algebra is obtained by identifying the two scalar coordinates.
Indeed the substitution $H=\Pi=s$, $\widetilde f_\lambda=s^{L(\lambda)}f_\lambda$
induces an isomorphism
\[ \mathscr R_N/(H-\Pi)\simeq\bigoplus_{d\ge0}F_d\mathscr A_N^{\mathrm{mod}}\,s^d. \]
The product formula proves multiplicativity and~\eqref{eq:model-free-decomposition}
gives bijectivity. Terms with $m_1=m_{N-1}=0$ survive at $s=0$.

\section{Newton characters and the mutation sequence}\label{sec:newton-characters}
We first work on the interval torus of dimension $d_N^0=1+N(N+1)/2$, omitting the $N-2$ additional
factors. The following characters give integral coordinates adapted to the binomial Newton seed
\cite[(6.1)--(6.3)]{Minuscule}.
\begin{align}
 \chi_{B_i}&=\frac{Z_{i+2,i+2}Z_{i,i+1}}{Z_{ii}Z_{i+1,i+2}}
       &&(1\le i\le N-3),\label{eq:chi-B}\\
 \chi_{E_i}&=\frac{Z_{i,N-2}Z_{i-1,N}}{Z_{i-1,N-2}Z_{iN}}
       &&(2\le i\le N-2),\notag\\
 \chi_{R_{ij}}&=\frac{Z_{ij}Z_{i-1,j+1}Z_{i+1,j+2}}
                  {Z_{i+1,j+1}Z_{i-1,j}Z_{i,j+2}}
       &&(2\le i\le j\le N-2),\notag\\
 \chi_P&=\frac{hZ_{N-2,N}}{Z_{N-2,N-2}Z_{N-1,N}},&
 \chi_Q&=\frac{Z_{N-2,N-1}Z_{NN}}{Z_{N-2,N-2}Z_{N-1,N}}.\label{eq:chi-PQ}
\end{align}
Complete these $r_N$ characters by
\begin{equation}\label{eq:C-gauges}
 \begin{aligned}
 g_0&=\begin{cases}Z_{1,N-2},&N\text{ even},\\Z_{2,N-1},&N\text{ odd},\end{cases}\\
 (g_1,\ldots,g_{N+1})&=(Z_{1,N-1},Z_{1N},Z_{2N},\ldots,Z_{NN}).
 \end{aligned}
\end{equation}
Let the rows of $C_0$ be the exponent vectors of these characters, ordered
by $B,E,R,P,Q$ and then by $g_0,\ldots,g_{N+1}$. Its columns correspond,
in order, to the interval coordinates
\[ (h,Z_{11},Z_{12},\ldots,Z_{1N},Z_{22},\ldots,Z_{NN}). \]

In this order $C_0$ is unimodular. Its first $r_N$ rows span the saturated
lattice generated by differences of exponents in the Laurent expansions
of the $q_S$. Indeed, Proposition~6.1 of \cite{Minuscule} identifies these
rows with the kernel of the $\Z^{N+2}$-grading that assigns
$(1,\mathbf1_{1\in S},\ldots,\mathbf1_{N\in S},\mathbf1_{|S|\text{ odd}})$ to $q_S$.
The last entry records whether the Pfaffian index $N+1$ occurs.
Each row occurs as a difference in a complementary-interval expansion
\cite[Lemmas~B.1--B.2]{Minuscule}.

Let $\mathbf y=(B_i,E_i,R_{ij},P,Q;\kappa_0,\ldots,\kappa_{N+1})$ be the coordinates
on the dual torus, in the order of the rows of $C_0$. Write $e_a$ for the standard coordinate vector at the interval $a$ and $[b]_+$ for the
coordinatewise positive part of an integer vector. For $a\in I_N$ let $c_a=C_0e_a$ and $\mathcal
E_a=\mathbf y^{[c_a]_+}+\mathbf y^{[-c_a]_+}$.
The binomial Newton seed $\Xi_N$ of \cite[Proposition~6.2]{Minuscule} assigns
\begin{equation}\label{eq:Xi-assignment}
 \begin{aligned}
 B_i&\mapsto(i+1,i+1),& R_{ij}&\mapsto(i,j+1),\\
 E_i&\mapsto(i,N-1),& P,Q&\mapsto(N-1,N-1).
 \end{aligned}
\end{equation}
Write $a(v)$ for the interval assigned to a position $v$ and $\mathcal I_a$ for the
fibre over $a$. For $v\in\mathcal I_a$,
\begin{equation}\label{eq:Xi-normalizers} F_v=\mathcal E_a,\qquad \widehat F_v=\frac{\mathcal E_a}{\prod_{w\in\mathcal I_a\setminus\{v\}}y_w}, \qquad y_v'=\frac{\mathcal E_a}{\prod_{w\in\mathcal I_a}y_w}.\end{equation}
The fibres with more than one position are
$\{E_i,R_{i,N-2}\}$ and $\{P,Q\}$. For even $N$ none of the binomials involves a $\kappa_j$. For odd $N$ only the binomial at $(2,N-1)$ involves $\kappa_0$.

\subsection{The mutation sequence}\label{sec:staircase}

Let $m=N-2$. We read mutation sequences from left to right. A letter denotes mutation of the variable currently at that position. For $m\ge2$ define
\begin{align}
 \mathsf L_m&=(E_2,\ldots,E_{m-1})\Delta_2\cdots\Delta_{m-2},\nonumber\\
 \Delta_\ell&=(R_{\ell,m-1},R_{\ell-1,m-2},\ldots,R_{2,m+1-\ell}),\nonumber\\
 \varphi_m(E_i)&=R_{i,m},\qquad
 \varphi_m(R_{ij})=
 \begin{cases}R_{i,j+1},&j<m-1,\\E_i,&j=m-1,\end{cases}\nonumber\\
 \mathsf C_2&=\varnothing,\qquad
 \mathsf C_m=\mathsf L_m\varphi_m(\mathsf C_{m-1}),\nonumber\\
 \mathbf w_N&=(B_1,\ldots,B_{m-1})\mathsf C_m(Q).\label{eq:staircase-word}
\end{align}
For $N=3$ use the empty word instead. For $N\ge4$, since $|\mathsf L_m|=\binom{m-1}{2}$,
\[ |\mathsf C_m|=\binom m3,\qquad |\mathbf w_N|=\binom{N-2}{3}+N-2. \]

The final relabelling $\pi_N$ is
\begin{align}
 P&\mapsto V_m,&Q&\mapsto U_m,\nonumber\\
 (E_i,R_{i,m})&\mapsto
 \begin{cases}(U_{i-1},V_{i-1}),&N+i\text{ even},\\
 (V_{i-1},U_{i-1}),&N+i\text{ odd},\end{cases}\label{eq:pi-pairs}\\
 B_i&\mapsto
 \begin{cases}X_{(N+i-1)/2,i},&N+i\text{ odd},\\
 Y_{(N+i-2)/2,i},&N+i\text{ even},\end{cases}\nonumber\\
 R_{ij}&\mapsto
 \begin{cases}X_{(N+2i-j-3)/2,i-1},&N-j\text{ odd},\\
 Y_{(N+2i-j-4)/2,i-1},&N-j\text{ even},\end{cases}
 \qquad(j<m).\label{eq:pi-interior}
\end{align}
Here $1\le i\le m-1$ for $B_i$, $2\le i\le m$ for the pairs, and $2\le i\le j<m$ for the remaining $R_{ij}$. In these ranges the images list every mutable source variable once.

\subsubsection{Induction on the width of the strip}\label{sec:strip-induction}
Let $\mathsf T_m$ be the exchange pattern after the mutations at the $B_i$. We first set the frozen
variables to one. With $B_0=R_{1j}=1$ and $R_{i,i-1}=B_{i-2}$, the exchange polynomials for $m\ge3$ are
\begin{align*}
 F_{B_i}&=B_{i+1}R_{i+1,i+1}+B_{i-1}R_{i+2,i+2},\\
 F_{B_{m-2}}&=B_{m-1}R_{m-1,m-1}+B_{m-3}E_mR_{mm},\\
 F_{B_{m-1}}&=E_mR_{mm}+B_{m-2}PQ,\\
 F_P=F_Q&=E_m+B_{m-1},\\
 F_{E_i}=F_{R_{i,m}}&=R_{i-1,m}R_{i,m-1}+R_{i-1,m-1}R_{i+1,m},\\
 F_{E_m}=F_{R_{mm}}&=B_{m-1}R_{m-1,m-1}+B_{m-2}PR_{m-1,m},\\
 F_{R_{ij}}&=R_{i-1,j}R_{i,j-1}R_{i+1,j+1}
                +R_{i-1,j-1}R_{i,j+1}R_{i+1,j},\\
 F_{R_{i,m-1}}&=E_{i+1}R_{i-1,m-1}R_{i,m-2}R_{i+1,m}
                +E_iR_{i-1,m-2}R_{i,m}R_{i+1,m-1}.
\end{align*}
The first formula holds for $1\le i\le m-3$ and the fifth for $2\le i<m$.
The last two have $2\le i\le j\le m-2$ and $2\le i\le m-1$, respectively.
For $m=2$ the exchanges are
\[ F_{B_1}=E_2R_{22}+PQ,\quad F_{E_2}=F_{R_{22}}=B_1+P, \quad F_P=F_Q=B_1+E_2. \]
Let $\sigma_m$ agree with $\varphi_m$ on its domain and extend it by
\[ \sigma_m(B_i)=R_{i+1,i+1},\qquad \sigma_m(P)=R_{mm},\qquad\sigma_m(Q)=E_m. \]

\begin{lemma}\label{lem:strip}
After $\mathsf L_m$, each $E$ or $R$ exchange in the smaller strip is the $\sigma_m$-image of the
corresponding exchange polynomial in $\mathsf T_{m-1}$. The remaining exchange polynomials are independent of every
variable mutated in $\varphi_m(\mathsf C_{m-1})$ and hence stay fixed. The same pairs have equal
exchange polynomials.
\end{lemma}
\begin{proof}
The elementary LP calculation is
\begin{equation}\label{eq:elementary-update}
 \begin{gathered}
 F_x=A+B,\qquad\widehat F_x=(A+B)/M,\qquad F_y=Cx+D\\
 \Longrightarrow\qquad F_y'=\prim(CB+DMx'),
 \end{gathered}
\end{equation}
when $y$ occurs in $A$ alone. Here $A,B,C,D,M$ are monomials and
$\prim$ removes their common monomial factor from the new binomial.
Every occurrence of $x$ in a neighboring exchange during this part of
the sequence has exponent one. At $y=0$ only $B$ survives, so all
cancellations are monomial.

Just before the letter $R_{ij}$ of $\Delta_\ell$,
set $j=m-1-\ell+i$ and $2\le i\le\ell\le m-2$. Its exchange polynomial is
\begin{equation}\label{eq:strip-pivot}
 \widetilde E_{i,j}R_{i,j-1}R_{i,j+1}+\widetilde E_{i+1,j}R_{i-1,j-1}R_{i+1,j+1},
 \qquad \widetilde E_{k,j}=\begin{cases}E_k,&j=m-1,\\1,&j<m-1.\end{cases}
\end{equation}
For $j=m-1$ this follows from~\eqref{eq:elementary-update} at the $E_i$ and the boundary exchange for $R_{i,m-1}$ in $\mathsf T_m$.
For the step from $x=R_{ij}$ to $y=R_{i-1,j-1}$, $i>2$, write
$B=\widetilde E_{i,j}R_{i,j-1}R_{i,j+1}$ for the term of $F_x$ independent of $y$.
The two terms of $F_y$ just before this step are
$xR_{i-1,j-2}R_{i-1,j}$ and $B R_{i-2,j-2}$.
Since $M=1$, \eqref{eq:elementary-update} cancels the common factor $B$ and
leaves $R_{i-1,j-2}R_{i-1,j}+R_{i-2,j-2}x'$. This is the next
instance of~\eqref{eq:strip-pivot}.
After mutation at both neighbors the exchange polynomial has the six surrounding indices in $\mathsf T_{m-1}$ under the relabelling $\varphi_m$.
The diagonal boundary exchanges are
\begin{align*}
 F_{R_{ii}}&=B_{i-1}R_{i-1,i-1}R_{i+1,i+2}
              +B_{i-2}R_{i,i+1}R_{i+1,i+1},\\
 F_{R_{m-2,m-2}}&=B_{m-3}E_{m-1}R_{m-3,m-3}R_{m-1,m}\\
 &\hspace{1em}{}+B_{m-4}R_{m-2,m-1}R_{m-1,m-1},\\
 F_{R_{m-1,m-1}}&=B_{m-2}R_{m-2,m-2}+B_{m-3}E_{m-1}E_m.
\end{align*}
The first formula has range $2\le i\le m-3$.
The last two formulas apply for $m\ge4$ and $m\ge3$, respectively,
using $R_{1j}=B_0=1$. The seed for $m=2$ was given above. None of these boundary polynomials depends on
a variable mutated in the remaining sequence. Both members of a pair undergo the same substitutions, and
all other supports remain distinct. The normalizing monomials therefore persist. These calculations
prove the lemma by induction on the strip width.
\end{proof}
Substituting the indices gives $\pi_N\sigma_m=\pi_{N-1}$. Thus Lemma~\ref{lem:strip}
reduces the comparison to the final mutation at $Q$, which we compute below with the frozen variables.

\subsection{Matching the frozen sections}\label{sec:marking}

\subsubsection{The Coxeter orbit of $\{1,3\}$}
Define the permutation $\tau$ on subsets of $[N]$ by
\[
\tau(S)=\{i+1:i\in S,\ i<N\}\cup \begin{cases}\{1\},&N\notin S,\\\varnothing,&N\in S.\end{cases}
\]
It satisfies $\tau^N(S)=[N]\setminus S$ and $\tau^{2N}(S)=S$. For $S=\{1,3\}$ the orbit has length $2N$
when $N\ge4$ and length two when $N=3$. These lengths also follow from the explicit translates below.

Let $S_t=\tau^t\{1,3\}$. Empty intervals are omitted in
\[
S_t=\begin{cases} [1,t+1]\cup\{t+3\},&0\le t\le N-3,\\ [2,N-1],&t=N-2,\\ \{1\}\cup[3,N],&t=N-1,\\ \{s+2\}\cup[s+4,N],&t=N+s,\ 0\le s\le N-3,\\ \{1,N\},&t=2N-2,\\ \{2\},&t=2N-1. \end{cases}
\]
For $S=\{s_1<\cdots<s_q\}$ define
\begin{equation}\label{eq:leading-formula} L(S)=h\prod_{a=1}^q \frac{Z_{s_a-a+1,s_a}}{Z_{s_a-a+1,s_a-1}},\qquad \ell(S)=\exp L(S).\end{equation}
Here $\exp M$ denotes the exponent vector of a Laurent monomial $M$.
Proposition~\ref{prop:all-pointed} identifies $L(S)$ as the least monomial of $q_S$
when all Newton characters have positive weight. Let $H_N$ be the $q_N\times2N$ matrix
with columns $\ell(S_t)|_{I_N}$. Substituting $S_t$ into~\eqref{eq:leading-formula}
and writing $e_{ij}=0$ outside $I_N$ gives
\begin{equation}\label{eq:boundary-H}
(H_N)_{\bullet t}=\begin{cases}
e_{2,t+3}-e_{2,t+2},&0\le t\le N-3,\\
e_{2,N-1},&t=N-2,\\
-e_{22},&t=N-1,\\
e_{s+2,s+2}-e_{s+3,s+3},&t=N+s,\ 0\le s\le N-3,\\
-e_{N-1,N-1},&t=2N-2,\\
e_{22},&t=2N-1.
\end{cases}
\end{equation}
Nonzero entries can occur only at intervals $(2,j)$ and $(i,i)$.

\subsubsection{Frozen coefficients in the mutation sequence}
Let $A_0$ be the transpose of the submatrix of $C_0$ on its first $r_N$ rows and the columns indexed by $I_N$.
For each $a\in I_N$ define the signed exponent vector
\begin{equation}\label{eq:framed-row} \widehat b_a=((A_0)_{a\bullet},(H_N)_{a\bullet}) \in\Z^{r_N+2N}.\end{equation}
At each position assigned to $a$ in~\eqref{eq:Xi-assignment} use the binomial whose two exponent vectors
are the positive and negative parts of $\widehat b_a$, over the coefficient ring
$\C[f_0^{\pm1},\ldots,f_{2N-1}^{\pm1}]$. The normalizing monomials are those
of~\eqref{eq:Xi-normalizers}.

\begin{theorem}[Mutation sequence with frozen variables]\label{thm:named-staircase}
The word~\eqref{eq:staircase-word} takes the seed defined by the signed vectors
in~\eqref{eq:framed-row} to the original source seed
under~\eqref{eq:pi-pairs}--\eqref{eq:pi-interior}, with every frozen variable identified with the
corresponding $f_t$. The exchange polynomials and their associated exchange Laurent polynomials agree.
\end{theorem}
\begin{proof}
For $N\ge7$, apply~\eqref{eq:elementary-update} with the frozen variables included.
After the mutations at the $B_i$, the two monomials of each exchange in $\mathsf T_m$
acquire the following coefficients, in the order of their terms in Section~\ref{sec:strip-induction}.
\[
\begin{array}{l|cc}
\text{position}&\text{first coefficient}&\text{second coefficient}\\ \hline
B_1                         & f_N             & f_0f_{N-1}f_{N+1}\\
B_i\ (2\le i\le m-3)        & f_{N+i-1}       & f_{N+i}\\
B_{m-2}                     & f_{2N-5}        & f_{2N-4}\\
B_{m-1}                     & f_{2N-4}f_{2N-1}& 1\\
R_{22}                      & f_1f_{N-1}      & 1\\
R_{2j}\ (3\le j\le m-2)    & f_{j-1}         & f_{j-2}\\
R_{2,m-1}                   & f_{N-4}         & f_{N-5}\\
E_2,\ R_{2m}                & f_{N-3}         & f_{N-4}f_{N-2}\\
P,\ Q                       & f_{2N-3}f_{2N-1}& f_{2N-2}
\end{array}
\]
Both coefficients are $1$ at every other position.

Along $\Delta_\ell$ the only nontrivial frozen coefficient in
\eqref{eq:strip-pivot} is $f_{j-2}f_{N-2}$ on the second term when $i=2$. Under the column shift the top pair $(f_{j-1},f_{j-2})$ becomes
$(f_{j-2},f_{j-3})$, and the right boundary pair
$(f_{N-3},f_{N-4}f_{N-2})$ becomes
$(f_{N-4},f_{N-5}f_{N-3})$. These reproduce the exchanges in the
smaller strip with $f_1,\ldots,f_{N-2}$ fixed. The exchange at $R_{22}$,
which is unchanged by the remaining mutations, is
\[ F_{R_{22}}=R_{23}R_{33}f_{N-1}+B_1R_{34}f_{N-2}\qquad(N\ge7). \]
The other diagonal exchanges that stay fixed have both coefficients equal
to one. This completes the induction of Lemma~\ref{lem:strip} with frozen coefficients.

In updating $F_{B_{m-1}}$ at the final mutation at $Q$, the common factor
$E_mf_{2N-1}$ cancels and leaves $B_{m-2}f_{2N-3}+R_{mm}Qf_{2N-4}$. After the full sequence, order
the two monomials at each position by the corresponding source exchange
under $\pi_N$, as written in~\eqref{eq:source-pair}--\eqref{eq:source-Y}.
The resulting pairs of frozen coefficients are
\[
\begin{array}{l|c}
 B_1 &(f_0f_{N-1}f_{N+1},f_N)\\
 B_i\ (2\le i<m)&(f_{N+i},f_{N+i-1})\\
 E_2,\ R_{2m}&(f_2,f_1f_3)\\
 R_{2j}\ (2\le j<m)&(f_{N-j},f_{N-j+1})\\
 \text{other } E_i,\ R_{ij}&(1,1)\\
 P,\ Q&(f_{2N-2},f_{2N-3}f_{2N-1}).
\end{array}
\]
Substitution from~\eqref{eq:source-frozen} gives the frozen factors of the source exchanges.

For the normalizing monomials, the $q_N$ signed exponent differences in
\eqref{eq:framed-row} are linearly independent by~\eqref{eq:CJ}, whose proof
uses only the initial matrices. In~\eqref{eq:elementary-update} make
the unimodular substitution on exponents
$e_{x'}\mapsto\exp(A)-\exp(M)-e_x$, fixing the other coordinates.
It fixes $\exp(A)-\exp(B)$ and takes each updated difference to its
old difference plus an integral multiple of this fixed vector, up to sign.
The representatives of distinct exchanges consequently stay independent. In particular the corresponding exchange polynomials remain nonassociate. The LP divisibility
test gives the other variable as normalizing monomial when two variables
share an exchange polynomial, and $1$ otherwise, as in~\eqref{eq:source-hats}.

For $N=3$ the word is empty and the common exchange is
$f_0f_2f_4+f_1f_3f_5$. For $N=4$ the word $(B_1,Q)$ gives
\begin{align*}
 F_{B_1}&=f_0f_3f_5+R_{22}Qf_4,\\
 F_{E_2}=F_{R_{22}}&=Pf_1f_3+B_1f_2,\qquad
 F_P=F_Q=E_2f_5f_7+B_1f_6 .
\end{align*}
For $N=5,6$, the exchanges at $R_{22}$ after $\mathsf L_m$ are
\[
\begin{array}{c|l|l}
 N&\mathsf C_m& F_{R_{22}}\ \text{after }\mathsf L_m\\ \hline
 5&E_2&B_1f_3+E_2E_3f_4\\
 6&E_2,E_3,R_{23},R_{24}&B_1E_3R_{34}f_4+R_{23}R_{33}f_5 .
\end{array}
\]
For $N=5,6$ we apply~\eqref{eq:elementary-update} to~\eqref{eq:framed-row}
along the full word~\eqref{eq:staircase-word}, with $M$ equal to the partner variable
in an equal pair and $M=1$ elsewhere.
After relabelling by $\pi_N$, the two terms of every exchange agree up to order
with~\eqref{eq:source-pair}--\eqref{eq:source-Y}. There are nine positions and three equal pairs
for $N=5$, and fourteen positions and four equal pairs for $N=6$.
\end{proof}

\subsubsection{The exponents of the coefficient monomials}
Write $\operatorname{Id}_s$ for the $s\times s$ identity matrix. Adjoining the $N-2$ torus directions gives
\[ \overline C=\diag(C_0,\operatorname{Id}_{N-2}),\qquad T_N=(C_0^{-\mathsf T})_{\{1,\ldots,r_N\},I_N}H_N. \]
For even $N$ let $Q_N^{\mathrm{fr}}=\operatorname{Id}_{2N}$. For odd $N$ let $Q_N^{\mathrm{fr}}$ be the identity matrix with first row $(-1,+1,-1,+1,\ldots,-1,+1)$. Define
\begin{equation}\label{eq:J}
 J_N=\begin{pmatrix}\operatorname{Id}_{r_N}&T_N\\0&Q_N^{\mathrm{fr}}\end{pmatrix}.
\end{equation}
The rows of $J_N$ express the Newton coordinates in the source coordinates $(x,f)$. Here $x_i$ denotes
the mutable variable before the sequence, and $f^v=\prod_t f_t^{v_t}$. Thus $y_i=x_if^{(T_N)_i}$ and the
Newton coefficient characters are $f^{(Q_N^{\mathrm{fr}})_j}$.

\begin{lemma}\label{lem:J}
Both $J_N$ and $\overline C$ are unimodular, and
\begin{equation}\label{eq:CJ} (\overline C_{\bullet,I_N})^{\mathsf T}J_N=[A_0\mid H_N].\end{equation}
\end{lemma}
\begin{proof}
The identity $C_0^{\mathsf T}C_0^{-\mathsf T}=I$ gives~\eqref{eq:CJ}
directly when $N$ is even, since the last $N+2$ rows of $C_0$ vanish on $I_N$.
For odd $N$, let $u$ be the indicator of intervals in $I_N$ with
both indices even, extended by zero on the other coordinates.
Substitution in~\eqref{eq:chi-B}--\eqref{eq:C-gauges} gives
$C_0u=e_{\kappa_0}$. Thus the row indexed by $g_0$ of $C_0^{-\mathsf T}$
is $u^{\mathsf T}$. Its product $u|_{I_N}^{\mathsf T}H_N$ is the
alternating first row of $Q_N^{\mathrm{fr}}$ by~\eqref{eq:boundary-H}. This accounts for the contribution of $g_0$ at $(2,N-1)$. Finally $\det Q_N^{\mathrm{fr}}=\pm1$,
and $\overline C$ is unimodular by \cite[Proposition~6.1]{Minuscule}.
\end{proof}

Extend $\ell(S_t)$ by zeros on the additional torus factors. Write $\ttt^u$ for the character of the full interval torus with exponent $u$. The boundary functions are
\begin{equation}\label{eq:beta} \beta_t=\overline C^{\mathsf T}J_Ne_{f_t}-\ell(S_t), \qquad W_t=\ttt^{\beta_t}q_{S_t}.\end{equation}
By~\eqref{eq:CJ}, $\beta_t|_{I_N}=0$. Thus $\ttt^{\beta_t}$ is a unit in $K_N$. The choice of $J_N$ fixes its exponents and the signed Pfaffian fixes its scalar.

For the vacuum divisor the coefficient character is
\begin{equation}\label{eq:vacuum-character}
 \ttt^{\beta_0}=
 \begin{cases}
  (Z_{11}Z_{2N})^{-1},&N=3,\\
  Z_{1,N-2}Z_{4N}/(Z_{11}Z_{3N}),&N\ge4\ \text{even},\\
  Z_{1N}Z_{4N}/(Z_{11}Z_{1,N-1}Z_{2N}Z_{3N}),&N\ge5\ \text{odd}.
 \end{cases}
\end{equation}
For $N\ge4$ the first column of $H_N$ is the restriction of the exponent
vector of $D=Z_{23}/Z_{22}$ to $I_N$, and $L(\{1,3\})=Z_{11}D$. Factor $D$ in the character
basis of~\eqref{eq:chi-B}--\eqref{eq:C-gauges}, and denote its factor in
the $g_j$ by $G$. The grading above gives $D$ cone degree zero, weight
$e_3$ in the first $N$ indices, and last coordinate $-1$. Since the $\chi$
span the kernel of the grading, $G$ is the unique monomial in the $g_j$ of
this degree. It is $Z_{3N}/Z_{4N}$ for even $N$ and
$Z_{1,N-1}Z_{2N}Z_{3N}/(g_0Z_{1N}Z_{4N})$ for odd $N$. By~\eqref{eq:J} the first column
of $T_N$ gives the $\chi$-exponents of $D$, and the first column of
$Q_N^{\mathrm{fr}}$ contributes $g_0^{(-1)^N}$. Thus~\eqref{eq:beta} gives
$\ttt^{\beta_0}=g_0^{(-1)^N}/(Z_{11}G)$. For $N=3$ the sole mutable coordinate
is $Z_{22}=g_0$, the first column of $T_3$ is zero, and
$L(\{1,3\})=Z_{11}Z_{2N}/Z_{22}$. This gives the first case.

\section{The two intrinsic mirror algebras}\label{sec:intrinsic-inputs}

We first identify the mirror of the half-spin open. This fixes the torus
coordinates in which we will recognize the mirror of the conformal-block
open. In both constructions we specialize all curve-class monomials to
one, leaving the frozen characters as variables. For a nonzero Laurent
polynomial $f=\sum_a c_a x^a$, we use the minimum convention
$f^{\trop}(n)=\min_{c_a\ne0}\langle a,n\rangle$. This is the value of
$f$ under the \emph{Gauss valuation} of weight $n$.

The two opens are smooth affine log Calabi--Yau varieties with trivial
Picard group. The source has these properties by
Sections~\ref{sec:source-geometry} and~\ref{sec:canonical}.
For $N\ge3$ the target is the product of a torus and a principal open in
the big cell of the half-spin cone. Its coordinate ring is a localization
of a polynomial ring, so it is smooth and factorial. The Jacobian
calculation in Section~\ref{sec:spinor}, together with the differentials
$d\log\zeta_i$, gives the logarithmic volume form on this open. For $N=2$
both opens are tori.
Thus Keel and Yu's construction applies, and the specialized intrinsic mirror
algebras are normal domains \cite[Corollary~10.4]{Foundations}.

We will use restriction to a \emph{principal open} $X_f=\{f\ne0\}$.
When $X_f$ is a torus with its standard logarithmic volume form up to
scalar, the associated graded mirror algebra for the filtration by
$f^{\trop}$ has the characters of the dual torus as its theta basis
\cite[Proposition~8.1 and Theorem~8.3]{Foundations}.

\begin{proposition}
There is an isomorphism $\Psi_N:\Mir(\mirroropen)\to\OO(\sourceopen)$.\label{prop:based-reverse-comparison}
For $N\ge3$, let $\vartheta_m$ be the intrinsic theta function indexed by $m$
in the cocharacter lattice of the interval torus, including the additional
torus directions. Set $\eta=\overline C m$. The image of $\vartheta_m$ is the
finite Laurent polynomial
\begin{equation}\label{eq:reverse-pointed} T_\eta(\mathbf y)=\mathbf y^\eta\left(1+ \sum_{0\ne b\in\NN^{q_N}}c_{\eta,b} \mathbf y^{\overline C_{\bullet,I_N}b}\right), \qquad c_{\eta,b}\in\NN .\end{equation}
When the mutable entries of $\eta$ are nonnegative,
$T_\eta=\mathbf y^\eta$. In particular
$\Psi_N(\vartheta_{\pm\overline C^{-1}J_N^{-\mathsf T}e_{f_t}})=f_t^{\pm1}$.
With the additional torus directions omitted, let $C=C_0$, $I=I_N$
and $c_a=Ce_a$. For $a\in I$ the common mutation partner in the
positions $\mathcal I_a$ is
\begin{equation}\label{eq:mu} T_{\mu_a}=\mathbf y^{\mu_a}(1+\mathbf y^{c_a}),\qquad \mu_a=-\sum_{v\in\mathcal I_a}e_v+[-c_a]_+ .\end{equation}
\end{proposition}
\begin{proof}
First omit the extra torus factors and write $C=C_0$. The half-spin
variety has type $D_{N+1}$, so the rank $n$ of \cite[\S6]{Minuscule}
is $N+1$ and its interval set is indexed by $[n-1]=[N]$.
For $N\ge3$, Theorem~7.1 of that paper identifies the specialized
intrinsic mirror with the Newton upper LP algebra by its local Laurent
expansions. In the coordinates of Section~\ref{sec:newton-characters}, the
theta function indexed by the interval cocharacter $m$ thus has initial
exponent $\eta=Cm$.

Choose a generic evaluation point in the chamber where all $\chi_v$ have
positive valuation. For $a=(i,j)\in I_N$ write the complementary Pfaffian as
$\psi_a=q_{[N]\setminus[j-i+2,j]}=L_a P_a(\chi)$.
Here $L_a=Z_{1,j-i+1}Z_{iN}/Z_{ij}$ and $P_a$ is a polynomial in the
$\chi_v$ with constant term one \cite[Lemma~B.1 and the paragraph
following Lemma~B.2]{Minuscule}. The mutable interval exponent of $L_a$
is $-e_a$. Hence $\prod_{a\in I_N}L_a$ is the unique minimizing monomial
of $\prod_{a\in I_N}\psi_a$ there, with exponent $-1$ in every mutable
interval coordinate. For the cocharacter $m$, define the nonnegative integer
$\delta_a=\langle\exp L_a,m\rangle-\psi_a^{\trop}(m)$, where
$\exp L_a$ is taken in interval coordinates. By
\cite[Appendix~B.3, (B.6)--(B.7)]{Minuscule}, the exponent of a
contributing disk in the interval lattice is $m+\sum_{a\in I_N}b_ae_a$,
with $0\le b_a\le\delta_a$. Since $C$ is unimodular, its columns $Ce_a$
for $a\in I_N$ generate a free, pointed and saturated monoid.
Appendix~B.3 of \cite{Minuscule} verifies the contact-monoid hypothesis
of its Lemma~5.1 for this monoid. For this $m$ and a generic
evaluation point, the lemma gives finitely many contributing curve
classes for the contact vectors in this finite box. After
specializing the curve parameters to one, each coefficient is therefore
a finite sum of nonnegative integral disk counts, and the zero-contact
coefficient is one \cite[Propositions~A.2--A.3 and~A.5]{Foundations}.
Applying $C$ to the exponents gives~\eqref{eq:reverse-pointed} on the
half-spin factor. If every mutable $\eta_v=\langle\chi_v,m\rangle$
is nonnegative, the constant term of each $P_a$ attains its minimum
weight. Thus every $\delta_a$ vanishes. We call this closed cone the
\emph{straight cone}.

For each $a\in I_N$, \cite[Proposition~7.2 and (6.6)--(6.7)]{Minuscule}
identifies the theta function indexed by the interval cocharacter $C^{-1}\mu_a$ with
the common mutation partner $\mathcal E_a/\prod_{v\in\mathcal I_a}y_v$. Factoring out
$\mathbf y^{\mu_a}$ gives~\eqref{eq:mu}, including the positions that
share an exchange polynomial. In the smallest case $N=3$, the only
column is $c_{22}=e_{\kappa_0}$. For the Newton exponent $(p,q;k)$ in the
$(P,Q;\kappa)$ coordinates, \cite[Proposition~7.8]{Minuscule} gives
$P^pQ^q\kappa^k(1+\kappa_0)^{\max(0,-p,-q)}$.
In particular $p=q=-1$, $k=0$ gives the common partner
$(1+\kappa_0)/(PQ)$.

Adjoining the $N-2$ torus factors multiplies each theta function by the
dual-torus character indexed by the cocharacter on the extra factors
\cite[Lemma~3.7]{Foundations}. This replaces
$C$ by $\overline C=\diag(C,\operatorname{Id}_{N-2})$ in
\eqref{eq:reverse-pointed}. Under~\eqref{eq:J}, the monomial
$\mathbf y^\eta$ has exponent $J_N^{\mathsf T}\eta$ in $(x,f)$.
Equation~\eqref{eq:CJ} identifies the exponent differences of the Newton
exchanges and the exchanges with frozen coefficients. The binomials and their normalizing monomials
in~\eqref{eq:Xi-normalizers} consequently agree up to frozen units.
Theorem~\ref{thm:named-staircase} identifies the resulting upper LP algebra
with $\OO(\sourceopen)$. The block form of $J_N$ shows that
$\pm J_N^{-\mathsf T}e_{f_t}$ have zero mutable entries. Their straight
monomials are $f_t^{\pm1}$, as asserted.
\end{proof}
For $N=2$ both opens are four-dimensional tori and the four level-one
coordinates give the dual characters. Below we use $C=C_0$ and omit the
additional torus directions. The change of coordinates is the identity
on these directions.

\subsection{The least monomial of a spinor coordinate}\label{sec:pointed}

\begin{proposition}\label{prop:all-pointed}
For every $S\subseteq[N]$,
\[ q_S=L(S)P_S(\chi),\qquad P_S\in\C[\chi_{B_i},\chi_{E_i},\chi_{R_{ij}},\chi_P,\chi_Q], \qquad P_S(0)=1, \]
where $L(S)$ is given by~\eqref{eq:leading-formula}. Thus $L(S)$ is the
unique term of least weight whenever every $\chi$ has positive weight.
We call this the \emph{pointed expansion} of $q_S$.
\end{proposition}
\begin{proof}
For the empty set and for intervals the product defining $L(S)$ telescopes.
Otherwise let $a=\min S$, $c=\max S$, and take $b$ to be the largest missing
integer between $a$ and $c$. With $T=S\setminus\{a,c\}$ the cube gives
\[ q_Sq_{Tb}=q_Tq_{S\cup\{b\}}+q_{Tab}q_{Tc}+q_{Tbc}q_{Ta}. \]
We compute the ratios of the three proposed leading monomials on the right to
$L(S)L(Tb)$.

For indices in the ranges of~\eqref{eq:chi-B}--\eqref{eq:chi-PQ}, write
\[
\rho_{u,v}=\chi_{R_{uv}}\ (v\ge u),\qquad \rho_{u,u-1}=\begin{cases}\chi_{B_{u-1}},&u<N-1,\\\chi_Q,&u=N-1,\end{cases}
\]
\[
\xi_u=\begin{cases}\chi_{E_u},&u<N-1,\\\chi_P,&u=N-1.\end{cases}
\]
For $2\le i\le j\le N-1$, define
\[ V_{i,N-1}=\xi_i,\qquad V_{ij}=\rho_{i,j-1}\rho_{ij}V_{i+1,j+1}\quad(j<N-1). \]
Let $d=c-|S|+1$ and $M=\prod_{v=b-1}^{c-3}\rho_{d,v}$, with an empty product
equal to one. Since every integer from $b+1$ through $c$ lies in $S$,
the three ratios, in order, are
\[ M V_{d,c-1},\qquad M\rho_{d,c-2},\qquad 1. \]
To see this, observe that appending a consecutive interval $[p,r]$ to a set
$A$ of smaller entries multiplies $L(A)$ by
$Z_{p-|A|,r}/Z_{p-|A|,p-1}$ in~\eqref{eq:leading-formula}.
Apply this to the tails starting at $b$ and $b+1$. The factors from entries
below $b$ cancel in the ratios, and the factors along the tails telescope using
\[ D_{ij}=\frac{Z_{ij}Z_{i-1,j+1}}{Z_{i-1,j}Z_{i,j+1}},\qquad \rho_{ij}=\frac{D_{ij}}{D_{i+1,j+1}},\qquad V_{ij}=D_{i,j-1}D_{ij}. \]
The last identity follows from the recursion and $\xi_i=D_{i,N-2}D_{i,N-1}$.
Thus the first two ratios are nonconstant monomials in the Newton characters.

Induct lexicographically on the length of $[\min S,\max S]$ and
the number of missing integers in that interval. Every set in the recurrence
other than $S$ has shorter span, except $S\cup\{b\}$, which has one fewer
missing integer. After dividing each factor by its proposed least monomial,
the factor $q_{Tb}/L(Tb)$ has constant term one and is invertible as a
power series in $\chi$.
The recurrence therefore gives $q_S/L(S)\in\C[[\chi]]$ with constant term one.
The Laurent expansion from Section~\ref{sec:spinor} and the unimodularity of $C_0$ give $q_S/L(S)\in
\C[\chi^{\pm1},g^{\pm1}]$. Uniqueness of monomial coefficients gives
$q_S/L(S)\in\C[\chi]$.
\end{proof}

Propositions~\ref{prop:based-reverse-comparison} and~\ref{prop:all-pointed}
give the comparison needed for the boundary orders in
Section~\ref{sec:boundary-valuations}. To identify the boundary functions
themselves as theta functions, we now construct the second mirror.

\subsection{The Laurent chart of the second mirror}\label{sec:forward-torus}

Proposition~\ref{prop:based-reverse-comparison} identifies
$\Mir(\mirroropen)$ with $\OO(\sourceopen)$. The interval torus and its
immediate neighbors cover the codimension-one points by the calculation
in Section~\ref{sec:spinor}. Inverting all mutable coordinates except $Z_a$
gives the chart $Z_aZ_a'=F^\vee_a$ over the Laurent ring in the remaining
coordinates \cite[Proposition~1.1]{Foundations}.
Write $C=C_0$ and $I=I_N$ on the half-spin factor. The straight cone in the interval
cocharacter lattice is $\sigma=\{n:(Cn)_v\ge0\text{ for each mutable Newton coordinate }v\}$.
For $a=(i,j)\in I_N$, use the complementary Pfaffian
$\psi_a=q_{[N]\setminus[j-i+2,j]}$ and the monomial $L_a=Z_{1,j-i+1}Z_{iN}/Z_{ij}$
from the proof of Proposition~\ref{prop:based-reverse-comparison}.
For weights in the interior of $\sigma$, the regular function
$\prod_{a\in I_N}\psi_a$ has unique least monomial $\prod_a L_a$. Its quotient by that monomial is a polynomial
in the $\chi_v$ in which each $\chi_v$ occurs as a monomial
\cite[Lemma~B.2]{Minuscule}. Thus the exponent differences at this
vertex generate the cone spanned by the mutable characters. Its dual
is $\sigma$, the normal cone required by \cite[Proposition~4.6]{Foundations}.

Since $\sourceopen$ is smooth, the theorem on the Laurent chart of the
second mirror gives an embedding
$\Phi:\Mir(\sourceopen)\hookrightarrow\C[\ttt^{\pm1}]$ using the interval
torus coordinates \cite[Theorem~9.4]{Foundations}. The theta functions in
$\Mir(\sourceopen)$ are indexed by cocharacters of the Newton torus. In particular
$\Phi(\vartheta_{C^{-\mathsf T}u})$ has coefficient one at $\ttt^u$ and
equals $\ttt^u$ when $u|_I\ge0$. If $f$ is regular on $\mirroropen$ and
$\ttt^u$ is its unique least monomial in the interior of $\sigma$, then
\begin{equation}\label{eq:reciprocal-support-bound} \Newt\Phi(\vartheta_{C^{-\mathsf T}u})\subseteq\Newt(f).\end{equation}
Indeed the \emph{reciprocal Newton polytope} at $u$ is the unique polytope whose minimum support function at $n$ equals $T_{Cn}^{\trop}(C^{-\mathsf T}u)$. It is contained in $\Newt(f)$
by \cite[Theorem~5.4]{Foundations}, and contains the support of the second
mirror function by \cite[Theorem~9.4]{Foundations}. If $f$ is invertible
on a compatible torus, \cite[Theorem~8.3]{Foundations} gives, for every
interval cocharacter $n$,
\begin{equation}\label{eq:reciprocal-value} T_{Cn}^{\trop}(C^{-\mathsf T}u)=f^{\trop}(n).\end{equation}
This applies to every $q_S$ and every first mutation partner of the
interval seed, since each is a coordinate on a reachable torus.

\subsection{Coefficients of the first mutation partners}\label{sec:calibration}

Let $s=T_{Cn_s}$ and suppose $(\sourceopen)_s$ is a torus.
For $f$ as in~\eqref{eq:reciprocal-value}, suppose that
$\langle n_s,-\rangle$ attains its minimum on $\Newt(f)$ only at $v$.
Then the coefficient of $\ttt^v$ in $\Phi(\vartheta_{C^{-\mathsf T}u})$ is one.
Indeed, applying~\eqref{eq:reciprocal-value} to the interval characters $t_j$
gives $s^{\trop}(C^{-\mathsf T}e_j)=(n_s)_j$, where $e_j$ is the exponent
vector of $t_j$. The Gauss valuation with these coordinate values takes
value $f^{\trop}(n_s)$ on $\Phi(\vartheta_{C^{-\mathsf T}u})$.
By~\eqref{eq:reciprocal-support-bound}, only the exponent $v$ can give this
value. The coefficient at a unique minimizing exponent is one
\cite[Theorem~8.3 and Corollary~8.3a]{Foundations}.

We construct such functions $s$ using the permutation $\tau$ of
Section~\ref{sec:marking}. Cycling $1,\ldots,N$ and then changing the
signs of coordinates $1$ and $N+1$ gives an element of $W(D_{N+1})$.
On the even subset $S^+$ it induces $\tau S$. A lift to
$\operatorname{Spin}_{2N+2}$ acts on the one-dimensional weight spaces
of the half-spin representation, hence gives an automorphism $g$ with
$g^*q_S=c_Sq_{\tau S}$ for $c_S\in\C^\times$, taking the inverse lift
if necessary \cite[\S3.1]{Minuscule}. The $2N$ factors of $\Delta_N$
form its orbit through the empty set. Thus $g$ acts on $\mirroropen$,
as the identity on the additional torus. The logarithmic volume form
$\Omega$ is standard up to scalar on the image of the interval torus
in the coordinates transported by $g$
\cite[Corollary~A.14]{Foundations}. Pulling back gives $g^*\Omega=c\Omega$
for some $c\in\C^\times$.

View $m$ as a valuation and set $(g_*m)(f)=m(g^*f)$. Transport a compactification
along $g$. Composition with this isomorphism identifies the curves defining
the Frobenius forms, carrying contact valuations $m$ to $g_*m$, curve classes
$\beta$ to $g_*\beta$, and evaluation points to their images under $g$.
The corresponding evaluation maps have the same generic degrees. The Frobenius structure theorem gives an isomorphism of the two based
algebras. After all curve-class monomials are set to one, the algebra
is independent of the compactification, so $\vartheta_m\mapsto\vartheta_{g_*m}$
is an automorphism \cite[Theorem~1.2 and Remark~1.3]{KY}.
Conjugating by $\Psi_N$ gives an automorphism $g^\vee$ of $\OO(\sourceopen)$.

Let $b_0=\sum_v e_v$, summed over mutable Newton positions, and let
$s_\varnothing=\mathbf y^{b_0}$. For $v\in\mathcal I_a$, let $s_v$ be
the product of the mutables after mutation at $v$. By~\eqref{eq:mu},
\begin{equation}\label{eq:neighbor-product-two-terms} s_v=\mathbf y^{b_v}(1+\mathbf y^{c_a}),\qquad b_v=b_0-e_v+\mu_a .\end{equation}
As a regular monomial in the adjacent seed, $s_v$ spans a theta line
by \cite[Theorem~9.2]{Minuscule}. Order the Newton exponents $\gamma$ lexicographically by $C^{-1}\gamma$. Since $C^{-1}c_a=e_a$,
the least term of~\eqref{eq:neighbor-product-two-terms} is $\mathbf y^{b_v}$ with coefficient one.
Comparison with~\eqref{eq:reverse-pointed} gives $s_v=T_{b_v}$. The straight-cone formula
gives $s_\varnothing=T_{b_0}$.

Inverting the product $s_v$ of the mutable variables gives the Laurent ring
of the corresponding seed, so its nonvanishing locus is the seed torus.
For $p\in\Z$, the function $s_{v,p}=(g^\vee)^p(s_v)$ is a theta function and
its nonvanishing locus is a translate of this torus. Its logarithmic volume form is standard up to scalar by
\cite[Corollary~A.14]{Foundations}. Write $b_\varnothing=b_0$, $m_v=C^{-1}b_v$
and $u_S=C^{-\mathsf T}\ell(S)$. Twice applying~\eqref{eq:reciprocal-value}
to $q_S$, and using $g^*q_S=c_Sq_{\tau S}$, gives
\begin{equation}\label{eq:coxeter-reciprocal-evaluation} s_{v,p}^{\trop}(u_S)=q_S^{\trop}(g_*^pm_v) =q_{\tau^p S}^{\trop}(m_v)=s_v^{\trop}(u_{\tau^p S}).\end{equation}

The following table gives $v,p$ for each monomial of
\eqref{eq:mirror-diag} and~\eqref{eq:mirror-offdiag}, in their order
there. A character $\rho_{a,b}$ or $\xi_i$ in the $v$-column stands for the
mutable index $v$ with that character $\chi_v$, as in the proof of
Proposition~\ref{prop:all-pointed}.
Let $L=2(N-1-j)+1$ and $d=j-i$. In the last column we subtract the
value on the indicated monomial from every value.
\[
\begin{array}{c|c|c|c|l} \text{case}&\text{term}&v&p&\text{relative values}\\ \hline i=j&1&\varnothing&0&(0,L,1)\\ i=j&2&\xi_i&N-1-i&(1,0,1)\\ i=j&3&\rho_{i,i-1}&0&(1,L,0)\\ \hline i<j&1&\varnothing&0&(0,L+1,L,1)\\ i<j&2&\rho_{i+1,i+N-1-j}&N+1-j& \begin{cases}(1,0,1,1),&d=1,\\(2d,0,1,2d-1),&d\ge2,\end{cases}\\ i<j&3&\xi_i&N-1-j&(1,2,0,1)\\ i<j&4&R_{i,j-1}&0& \begin{cases}(1,1,1,0),&j=N-1,\\(1,L+1,L,0),&j<N-1.\end{cases} \end{array}
\]
In each case all the other values are strictly larger.

Define the Gauss weight $\omega_{v,p}$ by
$\omega_{v,p}(t_S)=s_{v,p}^{\trop}(u_S)$ for each interval coordinate $t_S=q_S$.
For the empty set and intervals, $\ell(S)$ is the exponent vector of $t_S$, so
\eqref{eq:coxeter-reciprocal-evaluation} and~\eqref{eq:neighbor-product-two-terms}
give
\begin{equation}\label{eq:witness-evaluation} \omega_{v,p}(t_S)= \ell(\tau^pS)\cdot C^{-1}b_v +\min\{0,\ell(\tau^pS)_{a(v)}\},\end{equation}
while $v=\varnothing$ uses $b_0$ and omits the minimum. The minimum comes from the binomial factor in~\eqref{eq:neighbor-product-two-terms}.

With $V_{ij}$ as in the proof of Proposition~\ref{prop:all-pointed}, the normalized term ratios at $p=0$ are
\[ (1,V_{ii},\rho_{i,i-1}),\qquad (1,\rho_{i,j-1}V_{i+1,j},V_{ij},\rho_{i,j-1}). \]
Their total degrees in these characters give the values for $v=\varnothing$. For a mutation at $v$, the
change from $b_0$ to $b_v$ and the minimum in~\eqref{eq:witness-evaluation} give the other values at
$p=0$. For the rotation with $\chi_v=\xi_i$, the minimum occurs at the second term when $i=j$
and at the third when $i<j$. Dividing by the minimizing monomial gives
\[ (\xi_i^{-1},\ \xi_{i+1}\rho_{i,N-2}/\xi_i,\ 1,\ \rho_{i,N-2}/\xi_i). \]
The minima in~\eqref{eq:witness-evaluation} have the same value on all terms and cancel. For $i=j$ omit the second entry.

For the choice minimizing the second off-diagonal term, let $t=N-1-d$. For $d\ge2$, the rotated ratios
are $(A,1,\chi_v^{-1},B)$, where
\begin{align*}
 A&=\xi_i\prod_{u=t}^{N-3}\rho_{i,u}
                \prod_{u=t+1}^{N-2}\rho_{i+1,u},\\
 B&=\xi_{i+1}\prod_{u=t+1}^{N-3}\rho_{i+1,u}
                \prod_{u=t+1}^{N-2}\rho_{i+2,u}.
\end{align*}
Their exponents in the mutable Newton characters sum to $2d-1$ and $2d-2$,
respectively, and both have exponent zero at $\chi_v$. The exponent vectors
of $A$ and $B$ each pair to one with $\mu_{a(v)}$. This gives $(2d,0,1,2d-1)$. For $d=1$, the ratios are
$(\xi_i,1,\chi_v^{-1},\xi_{i+1}/\chi_v)$, giving $(1,0,1,1)$. At the boundary use $\xi_{N-1}=\chi_P$ and
$\rho_{N-1,N-2}=\chi_Q$.

For each $a=(i,j)$ let $A_a$ be the first monomial of $F^\vee_a$ as
ordered in~\eqref{eq:mirror-diag}--\eqref{eq:mirror-offdiag}. The ratios
in the calculation at $p=0$ show that $A_a/Z_a$ is the least monomial
of $F^\vee_a/Z_a$ in the interior of $\sigma$. The monomial at each vertex has coefficient
one by the strict inequalities in the table and Corollary~8.3a of \cite{Foundations}. Since the exchange simplex
has no other lattice points, the first mutation partner satisfies
\[ \Phi(\vartheta_{C^{-\mathsf T}(\exp A_a-e_a)})=F^\vee_a/Z_a. \]

\subsection{Return to the half-spin algebra}\label{sec:half-spin-return}
Apply the first-partner criterion \cite[Theorem~9.7]{Foundations} to
$\mirroropen$ with its interval seed. Its coordinate ring is the upper
LP algebra of that seed, and its intrinsic mirror has smooth spectrum
$\sourceopen$. The negative vertex gives the Laurent embedding $\Phi$. The interval seed and its immediate
neighbors are reachable seeds, so \cite[Corollary~8.4 and Theorem~8.6]{Foundations}
apply on each of their cones. The preceding calculation identifies each Laurent polynomial $F_a^\vee/Z_a$
with the theta function indexed by $C^{-\mathsf T}(\exp A_a-e_a)$. The criterion therefore
gives $\Phi(\Mir(\sourceopen))=\OO(\mirroropen)$ in the Laurent
field of the interval torus.

We can now apply \cite[Proposition~11.11]{Foundations} to any reachable seed monomial with
nonnegative mutable exponents. Dividing by its leading coefficient gives the corresponding
theta function. Every $q_S$ is a variable of a wiring seed. For weights in the interior
of $\sigma$ its unique least term has exponent $\ell(S)$ and coefficient one by Proposition~\ref{prop:all-pointed}. Hence
$\Phi(\vartheta_{C^{-\mathsf T}\ell(S)})=q_S$. Multiplication by an interval coefficient
character shifts that exponent and preserves the coefficient, so the same result identifies every
such multiple. Restoring the additional torus factors gives $\Phi_N$
with the coordinates specified in Theorem~\ref{thm:main-summary}.

\section{Fusion polytopes and threshold levels}\label{sec:polyhedra}

\subsection{Orders along the frozen divisors}\label{sec:boundary-valuations}

Let $\Lambda_N=\Z^{d_N}$ be the cocharacter lattice of the initial
mirror torus, and let $\Lambda_N^\vee$ be its character lattice. We
write $\Theta_m=\Psi_N(\vartheta_m)$ for the theta function on $\sourceopen$
with label $m\in\Lambda_N$. For $0\le t<2N$, let $D_t$ be the
prime divisor defined by $f_t=0$, and write $h_t=W_t^{\trop}$.

\begin{theorem}\label{thm:boundary-adapted}
For every $t$ and every nonzero finite linear combination,
\[ \ord_{D_t}\!\left(\sum_m a_m\Theta_m\right) =\min_{a_m\ne0}h_t(m). \]
The theta basis on $\sourceopen$ is therefore \emph{adapted to the
boundary}, in the sense that it splits the order filtration at each $D_t$.
\end{theorem}
\begin{proof}
When $N=2$, this is the order of a Laurent polynomial in one of its
four coordinate variables. Suppose $N\ge3$, and use the Newton
coordinates $\mathbf y$ of Proposition~\ref{prop:based-reverse-comparison}.
By \eqref{eq:reverse-pointed}, the basis element with label
$\overline C^{-1}\eta$ is $\mathbf y^\eta$ whenever the mutable
entries of $\eta$ are nonnegative. On this full-dimensional cone $h_t(\overline C^{-1}\eta)=\langle\eta,J_Ne_{f_t}\rangle$.
Indeed, the first exponent of $W_t$ is
$\overline C^{\mathsf T}J_Ne_{f_t}$ by \eqref{eq:beta} and
Proposition~\ref{prop:all-pointed}. Each other exponent differs from
it by $\overline C^{\mathsf T}(b,0)$ with $b\in\NN^{r_N}$.
On the adjacent interval torus at $(2,2)$ the character replacing $Z_{22}$
is $q_{\{1,3\}}$. Mutation preserves the logarithmic volume up to sign.
Since $(g^t)^*q_{\{1,3\}}$ is a nonzero scalar multiple of $q_{S_t}$,
the inverse image of this torus under $g^t$ is a volume-compatible torus on
which both factors of $W_t$ are invertible.
The mirror open is smooth with trivial Picard group.
The Gauss valuation theorem \cite[Theorem~8.3]{Foundations}
therefore identifies the minimum in the statement with the Gauss
valuation of weight $J_Ne_{f_t}$ in $\mathbf y$.

The monomial change \eqref{eq:J} gives this valuation weight
$e_{f_t}$ in the source coordinates before the mutation sequence. Each
exchange has relatively prime monomials, so at least one has
$f_t$-order zero. The normalizing monomial involves only mutable
variables, all of order zero. Under mutation the valuation is again
a Gauss valuation with the same weights \cite[Lemma~1.6]{Foundations}.
In the determinant seed, inverting the mutable sections gives the Laurent ring over
$S_N$ of Theorem~\ref{thm:source-upper}. The prime $f_t$ survives this localization.
Its order there is the Gauss valuation of weight $e_{f_t}$, so this valuation is
$\ord_{D_t}$.
\end{proof}

For $N\ge3$, $\ord_{D_t}$ has Gauss weight $J_Ne_{f_t}$ in the Newton coordinates.
To identify its theta function under $\Phi_N$, observe that the leading exponent of
$\ttt^{\beta_t}q_{S_t}$ is $\overline C^{\mathsf T}J_Ne_{f_t}$.
The comparison for coefficient multiples of spinor coordinates
in Section~\ref{sec:half-spin-return} thus gives
$\Phi_N(\vartheta_{D_t})=W_t$, where $\vartheta_{D_t}$ is indexed by
$\ord_{D_t}$. For $N=2$, its image is the dual torus character corresponding
to that valuation.

The prime divisors $D_t$ form the complement of $\sourceopen$ in the normal variety $\Spec R_N$.
Applying the boundary-extension criterion \cite[Proposition~7.4]{Foundations} to the orders in
Theorem~\ref{thm:boundary-adapted} gives
\begin{equation}\label{eq:regular-theta-cone}
 R_N=\bigoplus_{\substack{m\in\Lambda_N\\h_t(m)\ge0\ (0\le t<2N)}}\C\Theta_m .
\end{equation}

\subsection{The grading}
Let $D_N^{\mathrm{Newt}}$ be the matrix of multidegrees of the mutable
variables and frozen sections before the mutation sequence. To obtain it from the degrees of
the determinant sections, follow the mutations in reverse. If
$x_i x_i'=F_i/M_i$, then $\deg x_i=\deg F_i-\deg M_i-\deg x_i'$.
For $N\ge3$ write $\mathsf E_N=J_N^{\mathsf T}\overline C$.
For $N=2$ order the torus coordinates by $f_0,\ldots,f_3$ and
use $\mathsf E_2=I_4$. Define
\[ \mathscr D_N=D_N^{\mathrm{Newt}}\mathsf E_N . \]

\begin{proposition}\label{prop:coefficient-fiber}
Each $\Theta_m$ is homogeneous of degree $\mathscr D_Nm$.
The columns of $\mathscr D_N$ indexed by mutable interval coordinates are zero.
Its remaining
$c_N=3N-2$ columns form a square matrix
$\mathscr D_{N,\mathrm{coef}}$ of determinant $\pm N$ with
integral image $\Gamma_N$.
\end{proposition}
\begin{proof}
The first exponent of $\Theta_m$ in the source chart is
$\mathsf E_Nm$. By \eqref{eq:reverse-pointed} all other exponents
differ from it by integral combinations of the mutable columns of
$\mathsf E_N$. These columns are exponent differences of homogeneous
exchanges by \eqref{eq:CJ}, so $D_N^{\mathrm{Newt}}$ kills them. This proves the
first two assertions, which also hold directly in the torus case.
A homogeneous mutation replaces one multidegree by its negative plus an
integral combination of the unchanged multidegrees, preserving the image
of the degree matrix. Since $\mathsf E_N$ is unimodular,
Theorem~\ref{thm:degree-lattice} gives image $\Gamma_N$ of index $N$. The $c_N$ coefficient
columns already generate this image, proving the determinant claim.
\end{proof}

\subsection{Lattice points and theta functions}
Let $E_t=\Supp(W_t)\subset\Lambda_N^\vee$ be the set of exponent vectors
in the Laurent expansion of $W_t$, including the exponents of the coefficient
characters. Thus $h_t(m)=\min_{a\in E_t}\langle a,m\rangle$.
In $\Lambda_{N,\R}=\Lambda_N\otimes_\Z\R$ define the
\emph{cone of regular theta labels} and its degree slices by
\[ \mathcal K_N=\{m:\langle a,m\rangle\ge0\ \ (0\le t<2N,\ a\in E_t)\}, \qquad \mathcal P_N(\gamma)=\{m\in\mathcal K_N:\mathscr D_Nm=\gamma\}. \]
For a real degree $\gamma$ the coefficient vector is fixed at
$c=\mathscr D_{N,\mathrm{coef}}^{-1}\gamma$. Projection to the $q_N$ mutable
coordinates identifies $\mathcal P_N(\gamma)$ with the \emph{fusion polytope}
\[ P_N(\gamma)=\{x\in\R^{q_N}:\langle a_I,x\rangle+\langle a_{\mathrm{coef}},c\rangle\ge0 \quad(0\le t<2N,\ a\in E_t)\}. \]
Here $a_I$ and $a_{\mathrm{coef}}$ are the mutable and coefficient parts of $a$.
If $\gamma\in\Gamma_N$, then $c$ is integral and the projection identifies the
lattice points on both sides. For an integral degree outside $\Gamma_N$, the
full slice has no lattice points, even when its projection contains an integral point.

\begin{theorem}\label{thm:polytope-count}
The functions $\Theta_m$, $m\in\mathcal P_N(\gamma)\cap\Lambda_N$,
form a basis of $(R_N)_\gamma$. In particular, for
$(\lambda,\mu,\eta^*;\ell)\in\Gamma_N$,
\[ N_{\lambda\mu}^{\eta}(\ell) =\#\bigl(P_N(\lambda,\mu,\eta^*;\ell)\cap\Z^{q_N}\bigr). \]
For integral degrees outside $\Gamma_N$ the multiplicity is zero.
For $m,n\in\mathcal K_N\cap\Lambda_N$, write
$\Theta_m\Theta_n=\sum_p c_{mn}^p\Theta_p$. This is a finite sum
with $c_{mn}^p\in\NN$. Each term has degree
$\mathscr D_N(m+n)$, and for each $t$
$\min_{c_{mn}^p\ne0}h_t(p)=h_t(m)+h_t(n)$.
\end{theorem}
\begin{proof}
Taking the homogeneous component of \eqref{eq:regular-theta-cone}
gives the basis. Dualizing the third insertion gives the fusion
coefficient by our incoming-weight convention. The isomorphism $\Psi_N$ carries the positive integral structure constants of the intrinsic basis to the functions $\Theta_m$. Applying $\ord_{D_t}$ to a product gives its asserted
minimum by Theorem~\ref{thm:boundary-adapted}.
\end{proof}

\begin{lemma}\label{lem:polytope-bounded}
Every nonempty degree slice $\mathcal P_N(\gamma)$ is bounded.
\end{lemma}
\begin{proof}
All nonempty slices have recession cone
$\mathcal K_N\cap\ker\mathscr D_N=\mathcal P_N(0)$. If this
rational cone were nonzero, it would contain infinitely many integral
points. Theorem~\ref{thm:polytope-count} would then contradict
$(R_N)_0=\C$.
\end{proof}

\subsection{Multiplication by frozen sections}\label{sec:uniform-vacuum-translation}
Let $\mathbf v_t=\mathsf E_N^{-1}e_{f_t}$, the integral label of
$f_t$ in the initial mirror torus.

\begin{proposition}\label{prop:boundary-unit-translations}
For $a\in E_s$, $\langle a,\mathbf v_t\rangle=\delta_{st}$.
For every $m\in\Lambda_{N,\R}$ and $n\in\Lambda_N$,
\begin{equation}\label{eq:boundary-unit-translations} h_s(m+\mathbf v_t)=h_s(m)+\delta_{st},\qquad f_t\Theta_n=\Theta_{n+\mathbf v_t}.\end{equation}
\end{proposition}
\begin{proof}
The leading exponent $\mathsf E_N^{\mathsf T}e_{f_s}$ of $W_s$
pairs with $\mathbf v_t$ to give $\delta_{st}$. Each other
exponent differs from it by $\overline C^{\mathsf T}(b,0)$.
This difference pairs to zero since
$\overline C\mathbf v_t=J_N^{-\mathsf T}e_{f_t}$ has zero mutable
part by \eqref{eq:J}. Taking the minimum gives the first identity.
Both $f_t$ and $f_t^{-1}$ are theta functions by
Proposition~\ref{prop:based-reverse-comparison}. Positivity makes
multiplication by $f_t$ a permutation of the theta basis, and
multiplication of leading monomials gives its label shift
\cite[Lemma~7.5]{Foundations}. For $N=2$ both identities are
ordinary multiplication of characters.
\end{proof}

The vacuum translation has the following interval coordinates. For $N\ge3$, $(\mathbf v_0)_h=1$. If $N$ is odd,
$(\mathbf v_0)_{ij}=(-1)^{i+j+1}$ and
$(\mathbf v_0)_{\zeta_a}=(-1)^{a+1}$. If $N$ is even, all
entries in the $\zeta_a$ directions vanish, and $(\mathbf v_0)_{ij}=1$ exactly
when $j<N$ and at least one of $i,j$ is even. The other entries
are zero. Indeed, evaluating the Newton characters on these vectors
gives zero on each mutable character. On the coefficient characters
in their specified order the values are $(1,0,\ldots,0)$ for even
$N$ and $(-1,1,\ldots,-1,1)$ for odd $N$. By \eqref{eq:J} these
are the coefficient entries of $J_N^{-\mathsf T}e_{f_0}$.

\begin{corollary}\label{cor:conformal-free-coefficients}
For $\mathcal B_N=\{m\in\Lambda_N:h_t(m)=0\text{ for all }t\}$,
\[ R_N=\bigoplus_{m\in\mathcal B_N}S_N\Theta_m . \]
The morphism $\Spec R_N\to\mathbb A^{2N}$ defined by the $f_t$
is faithfully flat, and the basis survives every base change from $S_N$.
More generally, for $J\subseteq\{0,\ldots,2N-1\}$ the regular $\Theta_b$
with $h_j(b)=0$ for all $j\in J$ form a basis over $\C[f_j:j\in J]$.
Their images form a $\C$-basis of $R_N/(f_j:j\in J)$.
\end{corollary}
\begin{proof}
Theorem~\ref{thm:boundary-adapted} identifies $h_t(m)$ with $\ord_{D_t}(\Theta_m)$,
and Proposition~\ref{prop:boundary-unit-translations} gives the theta translations.
Thus \cite[Proposition~7.6 and Corollary~7.6a]{Foundations} give the $S_N$-basis,
its base change and the quotient bases. Over $\C[f_j:j\in J]$, multiply the
$S_N$-basis by all monomials in the remaining $f_t$. By~\eqref{eq:boundary-unit-translations}
this gives exactly the stated labels. The $S_N$-basis contains $1$, so the map is faithfully flat.
\end{proof}

\subsection{Threshold levels}\label{sec:uniform-threshold-levels}
Write $\ell_N$ for the level component of $\mathscr D_N$ and
$\mathscr D_N^{\mathrm{wt}}$ for its weight components. Since
$f_0=z$ has weights zero and level one,
$\Lambda_N=\Lambda_N^0\oplus\Z\mathbf v_0$, where
$\Lambda_N^0=\ker\ell_N$. For a triple of dominant integral weights
$\boldsymbol\lambda=(\lambda,\mu,\nu)$ define the \emph{tensor polytope}
\begin{equation}\label{eq:tensor-polytope} \mathcal T_N(\boldsymbol\lambda)= \{n\in\Lambda_{N,\R}^0:\mathscr D_N^{\mathrm{wt}}n=\boldsymbol\lambda,\ h_t(n)\ge0\ (1\le t<2N)\}.\end{equation}
\begin{theorem}\label{thm:uniform-threshold}
Every nonempty $\mathcal T_N(\boldsymbol\lambda)$ is bounded. Its
integral points index a basis $b_n=\Theta_n|_{z=1}$ of
$(\mathfrak T_N)_{\boldsymbol\lambda}$. The least level at which
$b_n$ occurs, its \emph{threshold level}, is
$\operatorname{th}_N(n)=-h_0(n)$. With this function defined by
the same formula on the real tensor polytope, for every nonnegative level $\ell$
\[ \mathcal P_N(\boldsymbol\lambda;\ell)=\ell\mathbf v_0+ \{n\in\mathcal T_N(\boldsymbol\lambda):\operatorname{th}_N(n)\le\ell\}. \]
Translation by $\ell\mathbf v_0$ is integral for integral $\ell$.
\end{theorem}
\begin{proof}
Apply the Rees filtration formula of \cite[\S7.2, following Proposition~7.4]{Foundations}
to $R_N$, whose localization is $R_N[z^{-1}]=\mathfrak T_N[z^{\pm1}]$. By Theorem~\ref{thm:boundary-adapted},
the level-zero labels with $h_t(n)\ge0$ for $t>0$ give the tensor basis at $z=1$,
and the least regular level of $b_n$ is $-\ord_{D_0}(\Theta_n)=-h_0(n)$.
By Proposition~\ref{prop:boundary-unit-translations}, translation by
$\ell\mathbf v_0$ increases $h_0$ by $\ell$ and leaves every $h_t$ with $t>0$
fixed. This gives the slice formula.

The recession cone in \eqref{eq:tensor-polytope} is the slice at
weight zero. Its lattice points index a basis of
$(\mathfrak T_N)_0=\C$. As in Lemma~\ref{lem:polytope-bounded},
this forces the recession cone to be zero.
\end{proof}

For $N\ge3$ the vacuum function is
\[ W_0=\ttt^{\beta_0}\frac{Z_{11}Z_{23}+hZ_{13}+Z_{12}Z_{33}}{Z_{22}}, \]
with $\ttt^{\beta_0}$ given by~\eqref{eq:vacuum-character}.
Write $n_{ij}=n(Z_{ij})$ and $n_h=n(h)$ for the values of a label on the interval
characters. At fixed weights and level zero the coefficient coordinates are fixed at
$\mathscr D_{N,\mathrm{coef}}^{-1}(\boldsymbol\lambda;0)$. Since $\ttt^{\beta_0}$ is a
coefficient character, the vacuum formula gives
\begin{equation}\label{eq:three-threshold-forms}
 \operatorname{th}_N(n)=n_{22}-\langle\beta_0,n\rangle-
 \min\{n_{11}+n_{23},\,n_h+n_{13},\,n_{12}+n_{33}\}.
\end{equation}
For $N\ge4$ only $n_{22},n_{23},n_{33}$ in this expression can vary at fixed weights.
Set $c=n_h+n_{13}$ and translate those three coordinates by writing
\[ x=n_{22}-\langle\beta_0,n\rangle-c,\qquad y=n_{23}+n_{11}-c,\qquad u=n_{33}+n_{12}-c. \]
The translations are integral for weights satisfying the central congruence. The threshold
becomes $x-\min\{0,y,u\}$. At level $\ell$ this imposes the three bounds $x\le\ell$,
$x-y\le\ell$ and $x-u\le\ell$ on the tensor polytope.

For $N=2$ the three nonvacuum generators are pairwise determinants. At weights
$a\omega_1,b\omega_1,c\omega_1$ the exponent of the determinant of the first
two flags is $(a+b-c)/2$, and the other exponents follow by cyclic permutation.
An integral tensor label exists precisely when $a,b,c$ satisfy the triangle
inequalities and $a+b+c$ is even. Its threshold is the sum of the three
exponents, $(a+b+c)/2$. For instance, at $a=b=c=1$ the real tensor polytope
is a point, but all three exponents are half-integral.

\begin{corollary}\label{cor:threshold-sharp}
For $N=3$ the thresholds in every nonzero fixed-weight tensor space are consecutive
integers, each occurring once. For every $N\ge4$ all three threshold inequalities
are necessary at the single degree $(4\rho,4\rho,4\rho;4N-3)$. Omitting any one
of them admits an additional lattice point. At these weights the threshold can
also change when just one of $n_{22},n_{23},n_{33}$ varies, for each of the three
coordinates. Four is the smallest positive integer $k$ with the following
property in every $N\ge4$. Each of the three affine forms is the unique maximum
at some integral tensor label of weights $(k\rho,k\rho,k\rho)$.
\end{corollary}
\begin{proof}
For $N=3$, B\'egin, Mathieu and Walton \cite[(6)]{BMW} give consecutive thresholds
of multiplicity one. By Theorem~\ref{thm:uniform-threshold}, each jump in the fusion
multiplicity counts the basis tensors of that threshold.

For $N\ge4$ let $e,f,g$ be the unit vectors in coordinates $n_{22},n_{23},n_{33}$,
respectively. They have degree zero by Proposition~\ref{prop:coefficient-fiber}.
At multidegree zero the three affine functions whose maximum gives the
threshold are $n_{22}-n_{23},n_{22},n_{22}-n_{33}$, in that order. At
$-e-f$, $f+g$, and $-e-g$ their values are $(0,-1,-1)$, $(-1,0,-1)$, and $(-1,-1,0)$.

Translate these three vectors, together with $-e$ and $0$, by
$2\sum_{t=1}^{2N-1}(\mathbf v_t-\mathbf v_0)$. Before translation, each nonvacuum
order is at least $-2$, since the five vectors have at most two nonzero entries of
absolute value one and every mutable Laurent exponent of $W_t$ is $0$ or $\pm1$
by Proposition~\ref{prop:marked-path-support}. The translation raises all nonvacuum
orders by two, gives weights $(4\rho,4\rho,4\rho)$, and adds $4N-2$ to each threshold form
by~\eqref{eq:frozen-degree} and Proposition~\ref{prop:boundary-unit-translations}.
At level $4N-3$ the first three translated points therefore violate just the first,
second, and third inequalities, respectively. The translate of $-e$ lies in the
slice, with all three forms equal to $4N-3$. Starting there and changing just one
coordinate gives the translates of $0,-e-f,-e-g$, all of threshold $4N-2$.

To see optimality, take $N=4$. The
central congruence rules out $(k\rho,k\rho,k\rho)$ for odd $k$. At weights
$(2\rho,2\rho,2\rho)$ subtract $\sum_{t=1}^7(\mathbf v_t-\mathbf v_0)$ from a tensor
label. The resulting vector $m$ has multidegree zero and $h_1(m)\ge-1$. The expansion of
$W_1=\ttt^{\beta_1}\mathsf A_2$ in~\eqref{eq:all-marks-circuit} contains a term of
value $-m_{23}-m_{33}$, so $m_{23}+m_{33}\le1$. The middle threshold form can be
uniquely largest only if both entries are positive, which is impossible for integers.
\end{proof}

\begin{corollary}\label{cor:threshold-series}
If $b=\sum_n c_n b_n$ is a nonzero tensor of fixed weights, its threshold is
$\delta(b)=\max_{c_n\ne0}\operatorname{th}_N(n)$. The level generating series is
\begin{equation}\label{eq:threshold-series} \sum_{\ell\ge0}\dim\CB(\lambda,\mu,\nu;\ell)\,t^\ell =\frac{\displaystyle\sum_{n\in\mathcal T_N(\boldsymbol\lambda)\cap\Lambda_N^0} t^{\operatorname{th}_N(n)}}{1-t}.\end{equation}
If the tensor space is nonzero, its largest threshold is the least
level at which the fusion multiplicity stabilizes.
\end{corollary}
\begin{proof}
Theorem~\ref{thm:uniform-threshold} places $b$ in level $\ell$ exactly when
every $b_n$ with $c_n\ne0$ occurs there. Each label of threshold $d$ therefore
contributes $t^d/(1-t)$ to the series.
\end{proof}

To see the effect of flag order, take all three weights equal to the highest root
$\theta=\omega_1+\omega_{N-1}$, where $N\ge3$. Choose a matrix for each decorated flag.
Let $v_i$ be its first column and $\alpha_i$ the covector obtained by taking the
determinant of its first $N-1$ columns followed by a variable last column. Write
$p_{ij}=\alpha_i(v_j)$, so $p_{ii}=0$. The two cyclic contractions are
\[ P=p_{13}p_{32}p_{21},\qquad Q=p_{12}p_{23}p_{31}. \]
They span the two-dimensional space of triple adjoint invariants. Each has threshold
three, and their sum spans the level-two line \cite[\S3.1]{RWElementary}. To check the sign in our flag
coordinates, set $A_i=v_i\alpha_i$. The two contractions are the two cyclic traces.
Under the highest-root $\mathfrak{sl}_2$, the adjoint representation has a unique
summand of highest weight two, namely this $\mathfrak{sl}_2$ itself. All other summands
have highest weight at most one. The only triple of summands with total highest weight
greater than four that admits an invariant has weights $(2,2,2)$. Thus the level-two
condition is vanishing on this triple \cite[Proposition~4.3]{Manon}. The sum of the
two traces vanishes there since $BC+CB=\operatorname{tr}(BC)I_2$ for traceless
$2\times2$ matrices $B,C$.

In flag order $(1,2,3)$ the level-one lifts of $p_{13}$ and $p_{32}$ are, up to scalars,
$f_{2N-1}$ and $f_1$ by~\eqref{eq:source-frozen}. The lift of $p_{21}$ spans its
one-dimensional space of sections and hence is a scalar multiple of a theta function.
Proposition~\ref{prop:boundary-unit-translations} now shows that $\C P$ is a theta
line. The other line must be $\C(P+Q)$ because the basis is adapted to the level
filtration. Relabelling the flags transports the determinant seed as well.
A cyclic permutation fixes both theta lines. A transposition interchanges
$P$ and $Q$ and fixes $P+Q$, giving the lines $\C Q$ and $\C(P+Q)$.
The numerator of~\eqref{eq:threshold-series} is $t^2+t^3$ in either order.

For $\SL_3$ all six pairings $p_{ij}$ with $i\ne j$ are frozen in the usual triple-flag
cluster seed \cite{FeiTripleFlags}. Thus both cycle products belong to its theta basis \cite{Magee}.
The identity $P+Q=\det(p_{ij})$ gives the level-two tensor as the product of two
level-one determinants, one formed by the three vectors and one by the three covectors
\cite[Theorem~10]{Manon3}.

For $\SL_4$, consider the label $n$ with $n(h)=-2$ and
\[ (n_{12},n_{13},n_{22},n_{23},n_{24},n_{33},n_{34})=(-4,1,-3,-1,1,2,1), \]
with all other coordinates zero. Write $(y_B,y_E,y_R,y_P,y_Q)$ for the
Newton variables at $(B_1,E_2,R_{22},P,Q)$. In this order $\overline C n$
has the same mutable part $(-1,0,0,1,1)$ as $\mu_{22}$ in~\eqref{eq:mu},
and its coefficient part is $(-4,1,0,1,1,0,0,0)$.
The mutation at $B_1$ gives $X_{2,1}$ by Theorem~\ref{thm:named-staircase}.
With the coefficient change~\eqref{eq:J}, the exchange reads
\[ \Theta_n=\frac{f_1f_3f_4}{z^4}\,\frac{y_Ey_R+y_Py_Q}{y_B}=z^{-4}f_2f_4 X_{2,1}. \]
The three factors $f_2,f_4,X_{2,1}$ have levels $1,1,2$, respectively, so $n$ has level zero.
Write $a_i,b_i,c_i$ for the columns of the three flag matrices and $[v_1v_2v_3v_4]$
for the determinant of four columns in the indicated order. By~\eqref{eq:coproduct-determinant},
specialization at $z=1$ gives
\[ b_n=[a_1b_1c_1c_2]\,[a_1a_2b_1b_2] \bigl([a_1c_1c_2c_3][a_2b_1b_2c_1]-[a_2c_1c_2c_3][a_1b_1b_2c_1]\bigr). \]
Its weights are $(\omega_1+2\omega_2,\omega_1+2\omega_2,\rho)$, where
$\rho=\omega_1+\omega_2+\omega_3$.
The Littlewood--Richardson coefficient $c^{(4,3,2,1)}_{(3,2),(3,2)}$ is two,
with reading words $11212$ and $12112$. All three weights are allowed at level
three. The vacuum coefficient
$Z_{12}Z_{44}/(Z_{11}Z_{34})$ has value $-5$ by~\eqref{eq:vacuum-character}.
The three terms of $(Z_{11}Z_{23}+hZ_{13}+Z_{12}Z_{33})/Z_{22}$ have values
$2,2,1$, so~\eqref{eq:three-threshold-forms} gives $h_0(n)=-4$.

For the second label $m$, lower $n_{23}$ by one. Its Newton coefficient part is the
same and its mutable part is $(0,0,0,1,0)$, giving the monomial
$\Theta_m=z^{-4}f_1f_3f_4V_2$ by Proposition~\ref{prop:based-reverse-comparison}
and~\eqref{eq:J}. The two expressions for $\Theta_n$ and $\Theta_m$ lie in
$R_4[z^{-1}]$, so both labels satisfy the nonvacuum inequalities.
They have the same weights and level by Proposition~\ref{prop:coefficient-fiber},
since they differ only in a mutable interval coordinate. For $m$ the vacuum
terms have values $1,2,1$ with the same coefficient contribution $-5$.
Both basis tensors first occur at level four, so the numerator
in~\eqref{eq:threshold-series} is $2t^4$.

\subsection{Multiplication at the threshold level and toric degeneration}\label{sec:threshold-multiplication}
For an integral tensor label $n$ write $d(n)=\operatorname{th}_N(n)$
and $\widehat b_n=z^{d(n)}b_n$. Its image modulo $z$ will be
denoted by $\overline{\widehat b}_n$.

\begin{proposition}\label{prop:threshold-multiplication}
If $b_nb_m=\sum_p c_{nm}^p b_p$, then $c_{nm}^p\in\NN$ and
\[ \widehat b_n\widehat b_m =\sum_{c_{nm}^p\ne0}c_{nm}^p z^{d(n)+d(m)-d(p)}\widehat b_p . \]
All powers of $z$ in this sum are nonnegative, and at least one
is zero. The classes $\overline{\widehat b}_n$ form a basis of
$R_N/(z)$. Their multiplication uses precisely the terms with
$d(p)=d(n)+d(m)$.
\end{proposition}
\begin{proof}
Set $L=d(n)+d(m)$. By Theorem~\ref{thm:uniform-threshold} and
\eqref{eq:boundary-unit-translations}, a regular theta function at level $L$
has label $p+L\mathbf v_0$ for a unique integral tensor label $p$ with $d(p)\le L$.
It equals $z^{L-d(p)}\widehat b_p$. In the product expansion at level $L$,
evaluation at $z=1$ identifies its coefficient with $c_{nm}^p$.
Theorem~\ref{thm:polytope-count} gives nonnegative integral coefficients and
shows that the minimum vacuum order among the corresponding terms is zero, since both minimal lifts have
order zero. Corollary~\ref{cor:conformal-free-coefficients} with $J=\{0\}$ gives
the quotient basis, and reduction modulo $z$ keeps the terms with $d(p)=L$.
\end{proof}

Let $\mathsf M_N=\mathcal K_N\cap\Lambda_N$ be the semigroup of regular theta labels, and write
$\chi^m$ for the monomial indexed by $m$ in its semigroup algebra.

\begin{proposition}\label{prop:theta-toric-degeneration}
There is a flat degeneration of $R_N$ over $\mathbb A^1$ to the normal Gorenstein semigroup algebra
$\C[\mathsf M_N]$. It preserves the three weights and the level, and each frozen section $f_t$
specializes to $\chi^{\mathbf v_t}$. For $\gamma\in\Gamma_N$ of positive level with $P_N(\gamma)$
nonempty, the section algebra $\bigoplus_{k\ge0}(R_N)_{k\gamma}$ degenerates to the
\emph{Ehrhart algebra} of $P_N(\gamma)$, whose degree-$k$ monomials are indexed by the lattice
points of $kP_N(\gamma)$.
\end{proposition}
\begin{proof}
For $N\ge3$, use $\overline C^{-1}$ to index the Newton Laurent monomials
by vectors in $\Lambda_N$. By~\eqref{eq:reverse-pointed}, the monomial indexed
by $m$ has coefficient one in $\Theta_m$. Every other monomial has index
$m+b$ for a nonzero nonnegative vector $b$ supported on $I_N$.
The Laurent coefficients and structure constants are nonnegative. Hence
every theta summand of $\Theta_m\Theta_n$ has index $m+n+b$ for some
nonnegative $b$ supported on $I_N$. The coefficient of the monomial
indexed by $m+n$ is one, so $\Theta_{m+n}$ occurs with coefficient one.

The level $\ell_N$ is positive on $\mathcal K_N\setminus\{0\}$, since the cone is rational,
regular labels have nonnegative level, and the level-zero space of $R_N$ is $\C$.
Choose an integer $M$ large enough that
$w(m)=M\ell_N(m)-\sum_{(i,j)\in I_N}m(Z_{ij})$ is positive there.
The mutable columns of $\mathscr D_N$ vanish by Proposition~\ref{prop:coefficient-fiber},
so $w(m+n+b)<w(m+n)$. Thus the spans $F_j$ of the regular $\Theta_m$ with $w(m)\le j$
give a filtration with associated graded algebra $\C[\mathsf M_N]$. For $N=2$ the same
conclusion holds with $w=\ell_2$, since the theta functions are the monomials of a polynomial ring.

With parameter $s$, the Rees algebra $\bigoplus_{j\ge0}s^jF_j$ is free over $\C[s]$ on the
lifts $s^{w(m)}\Theta_m$. Gordan's lemma gives a finite generating set for $\mathsf M_N$.
As in the proof of \cite[Theorem~3.4]{Foundations}, induction on $w$ shows that the corresponding
lifts generate the Rees algebra over $\C[s]$.
This gives the flat family, with the full grading since the theta functions are homogeneous.
The lift of $f_t=\Theta_{\mathbf v_t}$ restricts to $\chi^{\mathbf v_t}$ at $s=0$.
Restricting the Rees basis to the degrees $k\gamma$, $k\in\NN$, gives a flat family
for the section algebra. Its special fibre has semigroup
$\{(k,m)\in\NN\times\mathsf M_N:\mathscr D_Nm=k\gamma\}$, the Ehrhart semigroup
because $P_N(k\gamma)=kP_N(\gamma)$.

The semigroup algebra is normal because $\mathsf M_N$ is saturated. Every defining form of $\mathcal K_N$ takes value one
at $\mathbf u=\sum_t\mathbf v_t$ by Proposition~\ref{prop:boundary-unit-translations}. Hence the
interior lattice points are exactly $\mathbf u+\mathsf M_N$. By the Danilov--Stanley formula the
canonical module is the principal ideal generated by $\chi^{\mathbf u}$, of degree
$\boldsymbol\kappa_N$ \cite[Theorem~6.3.5]{BH}.
\end{proof}

For $a\in E_t$ let $F_a=\mathcal K_N\cap a^\perp$ and let $\mathfrak p_a$ be the ideal of
$\C[\mathsf M_N]$ spanned by the monomials with exponents outside $F_a$. This is a prime ideal,
since the quotient is the semigroup algebra $\C[F_a\cap\Lambda_N]$.

Let $\xi\in\Lambda_{N,\R}$ and let $J\subseteq\{0,\ldots,2N-1\}$ be nonempty.
Suppose $a\mapsto\langle a,\xi\rangle$ has a unique minimizer $b_j$ on each
$E_j$ for $j\in J$.
Set $\epsilon_t=0$ for $t\in J$ and $\epsilon_t=1$ otherwise. By
Proposition~\ref{prop:boundary-unit-translations}, the point
\begin{equation}\label{eq:frozen-face-point} x=\xi+\sum_t(\epsilon_t-h_t(\xi))\mathbf v_t \end{equation}
changes the pairing with every element of $E_t$ by the constant
$\epsilon_t-h_t(\xi)$. Thus $h_t(x)=\epsilon_t$ and the minimizers on $E_t$
are the same for both pairings.
Thus exactly the inequalities with normals $b_j$, $j\in J$, are equalities at $x$.
These normals are independent because $\langle b_j,\mathbf v_i\rangle=\delta_{ji}$.
The other inequalities are strict near $x$, so $\bigcap_{j\in J}F_{b_j}$
has codimension $|J|$ and contains $x$ in its relative interior.

\begin{corollary}\label{cor:frozen-divisor-degeneration}
Let $J\subseteq\{0,\ldots,2N-1\}$ and $\mathbf a=(a_j)_{j\in J}\in\C^J$. There is a flat
degeneration
\[ R_N/(f_j-a_j:j\in J)\ \rightsquigarrow\ \C[\mathsf M_N]/(\chi^{\mathbf v_j}:j\in J). \]
When all $a_j=0$, it preserves the weights and the level. The special fibre and every ring $R_N/(f_j-a_j:j\in J)$ are geometrically reduced. For nonempty $J$ the irreducible components of the special fibre are normal
toric varieties of codimension $|J|$ in $\Spec\C[\mathsf M_N]$. They are indexed by
the vertices of the Minkowski sum $\sum_{j\in J}\Delta_j$, where
$\Delta_j=\Newt(W_j)=\conv(E_j)$ is the Newton polytope of $W_j$. In particular
\[ (\chi^{\mathbf v_t})=\bigcap_{b\in E_t}\mathfrak p_b, \]
and the limit of $f_t=0$ has exactly $|E_t|$ irreducible components. The same assertions
hold over any field extension of $\C$ with the $a_j$ chosen in that field.
\end{corollary}
\begin{proof}
Write $e_m=s^{w(m)}\Theta_m$ for the basis elements of the Rees algebra in
Proposition~\ref{prop:theta-toric-degeneration}. By~\eqref{eq:boundary-unit-translations},
$e_{\mathbf v_j}e_m=e_{m+\mathbf v_j}$. The basis of
Corollary~\ref{cor:conformal-free-coefficients} therefore gives a free basis over
$\C[s,e_{\mathbf v_j}:j\in J]$ indexed by $m\in\mathsf M_N$ with $h_j(m)=0$
for $j\in J$. Setting $e_{\mathbf v_j}=a_js^{w(\mathbf v_j)}$ leaves a free
$\C[s]$-module on this basis. Over $s\ne0$ the equations are $f_j=a_j$.
At $s=0$ they give the monomial quotient, since each $w(\mathbf v_j)>0$.

For $m\in\mathsf M_N$, Proposition~\ref{prop:boundary-unit-translations} gives
$m-\mathbf v_j\in\mathsf M_N$ exactly when $h_j(m)\ge1$. The surviving exponents
therefore satisfy $h_j(m)=0$ for all $j\in J$. They are the lattice points on the
union of the faces $\bigcap_{j\in J}F_{b_j}$ for $b_j\in E_j$. Restriction to
these face algebras embeds the quotient in a product of domains over every field
extension. Over any such field, a nonzero nilpotent in the localization at $s$
could be multiplied by a power of $s$ so that its coefficients in the free
basis are polynomials, with some coefficient nonzero at $s=0$. Since
multiplication by $s$ is injective, this would give a nonzero nilpotent in
the special fibre. Thus the general fibre is geometrically reduced. For $\mathbf a=0$ one can also apply the leading-term criterion
of \cite[Corollary~7.6a]{Foundations}.

Suppose $J\ne\varnothing$. A vertex of the Minkowski sum is uniquely a sum
$\sum_{j\in J}b_j$ for which one linear functional has $b_j$ as its unique
minimizer on $E_j$ for each $j$. Indeed, the minimizing face of the sum is
the sum of the minimizing faces. By~\eqref{eq:frozen-face-point}, distinct vertices
therefore give distinct faces $\bigcap_{j\in J}F_{b_j}$ of codimension $|J|$.
These faces cover the surviving exponents. A small generic perturbation of any such
exponent selects one of its minimizers on each $E_j$ and thereby exposes a vertex
of the sum. The original exponent lies in the corresponding face. Hence these face
algebras, all normal, give the irreducible components. For $J=\{t\}$ every exponent
in $E_t$ is a vertex of $\Delta_t$ by Theorem~\ref{thm:marked-newton-normality},
which gives the stated prime decomposition.
\end{proof}

For the vacuum $f_0=z$ and $N\ge3$, the three terms in~\eqref{eq:three-threshold-forms}
give the three components. The minimal lift of $b_n$ specializes to
$\chi^{n+d(n)\mathbf v_0}$. Its exponent lies on $F_a$ precisely when
$a$ attains the minimum in $h_0(n)$. The special-fibre monomials of two
minimal lifts are both nonzero on a common component precisely when
some $a\in E_0$ attains both minima. Equivalently, $d(n+m)=d(n)+d(m)$, since the minimum
of the sums of the three monomial values equals the sum of their minima precisely in
this case. For $N\ge4$, choose two labels of weights $(4\rho,4\rho,4\rho)$ with
different unique minimizers as in Corollary~\ref{cor:threshold-sharp}. Then $b_nb_m$
has at least two theta terms. Its leading term $b_{n+m}$ has lower threshold, while
some term has threshold $d(n)+d(m)$ by Proposition~\ref{prop:threshold-multiplication}.

\subsection{Factorization on a trivalent graph}\label{sec:graph-factorization}
Let $\Gamma$ be a connected graph with $n$ labelled leaves, first Betti number $g$, and all
nonleaf vertices trivalent. Write $V$ for the set of nonleaf vertices and assume $2g-2+n>0$.
Choose an order on the three incident half-edges at each $v\in V$. For
$(m_v)_{v\in V}\in(\Lambda_{N,\R})^V$, assign the three weights in
$\mathscr D_Nm_v$ to those half-edges in that order.
Let $H_\Gamma\subseteq(\Lambda_{N,\R})^V$ be the subspace on which all levels agree and the
weights at the two ends of each internal edge are dual. We extend the dual-weight involution
$\lambda\mapsto\lambda^*$ linearly to real weights. The \emph{glued cone} and its lattice are
\[ \mathcal K_{N,\Gamma}=\mathcal K_N^V\cap H_\Gamma,\qquad \Lambda_{N,\Gamma}=\Lambda_N^V\cap H_\Gamma. \]
The same matching conditions on homogeneous degrees define a subalgebra $B_\Gamma$ of
$\bigotimes_{v\in V}R_N$. It is Manon's \emph{factorization algebra}, graded by the weights
at the leaves and the common level \cite[\S3]{Manon}. Write $\deg_\Gamma m$ for
the tuple of leaf weights and the common level of $m\in H_\Gamma$.

\begin{corollary}\label{cor:graph-factorization}
There is a flat degeneration over $\mathbb A^1$ from $B_\Gamma$ to
$\C[\mathcal K_{N,\Gamma}\cap\Lambda_{N,\Gamma}]$ that preserves the leaf weights and the level. This semigroup algebra is normal and Gorenstein.
For a stable $n$-pointed curve $(C,\mathbf p)$ of genus $g$, the $\SL_N$
conformal-block algebra admits successive flat degenerations to $B_\Gamma$ and
then to this toric algebra. For dominant integral weights
$\boldsymbol\lambda=(\lambda_1,\ldots,\lambda_n)$ and an integer $\ell\ge0$,
the space $\CB_{C,\mathbf p}(\boldsymbol\lambda;\ell)$ of conformal blocks has dimension
\[ \dim\CB_{C,\mathbf p}(\boldsymbol\lambda;\ell)=\#\{m\in\mathcal K_{N,\Gamma}\cap\Lambda_{N,\Gamma}:\deg_\Gamma m=(\boldsymbol\lambda;\ell)\}. \]
\end{corollary}
\begin{proof}
Tensor the vertex Rees algebras of Proposition~\ref{prop:theta-toric-degeneration}
over $\C[s]$. The pure tensors of basis elements with matching degrees form a
free $\C[s]$-basis of the invariant ring for the edge torus \cite[\S3]{Manon}.
Finite generation follows from finite generation of the vertex Rees algebras
and reductivity of the edge torus. At $s=1$ the fibre is $B_\Gamma$. At $s=0$
multiplication adds the matching exponent tuples, giving the asserted semigroup algebra.

The semigroup is saturated in $\Lambda_{N,\Gamma}$. The tuple with
$\mathbf u=\sum_t\mathbf v_t$ at every vertex satisfies the matching conditions, since
$\mathbf u$ has level $2N$ and weight $2\rho$ at each half-edge by~\eqref{eq:frozen-degree},
and $2\rho$ is self-dual. Each defining form takes value one on this tuple,
so the glued cone has nonempty interior in $H_\Gamma$. On an interior lattice
point each form takes an integer value of at least one. Subtracting the
tuple therefore identifies the interior lattice points with the semigroup
of the glued cone. By the Danilov--Stanley formula the canonical module is principal.
Its generator has level $2N$ and weight $2\rho$ at every leaf.
Manon's factorization theorem supplies the degeneration from the marked curve to $B_\Gamma$
\cite[Theorem~1.1]{Manon}. Both degenerations preserve the leaf weights and the level. Each slice at a fixed level is
bounded, since $\ell_N$ is strictly positive on every nonzero ray of $\mathcal K_N$.
Its lattice points at the prescribed leaf weights index a basis of the toric fibre in that degree.
\end{proof}

The count is independent of the graph and the local flag orders, since it equals
the dimension of the corresponding space of conformal blocks. At level one, with leaf weights $\omega_{a_i}$,
$0\le a_i<N$ and $\omega_0=0$, this rank is $N^g$ if
$\sum_i a_i\equiv0\pmod N$, and zero otherwise \cite[Theorem~3.5]{KubjasManon}.

\section{Computing the fusion inequalities}\label{sec:computation}

\subsection{Laurent expansions of the boundary functions}
The cube recurrence gives Laurent expansions for the $2N$ functions
$W_t=\ttt^{\beta_t}q_{S_t}$ in the initial interval coordinates.
By Theorem~\ref{thm:boundary-adapted}, the minimum pairing of their Laurent
exponents with $m$ gives the order of $\Theta_m$ along the corresponding frozen divisor. Assume $N\ge3$, and recall
that $Z_{i,i-1}=h$. For $1\le k\le N-2$ and $1\le i\le N-1$
define
\begin{align*}
 \mathsf A_k&=Z_{1,k+1}\left(\frac{Z_{k+2,k+2}}{Z_{k+1,k+1}}
   +\sum_{r=1}^{k}\frac{Z_{r+1,k}Z_{r,k+2}+Z_{r+1,k+2}Z_{rk}}
                        {Z_{r,k+1}Z_{r+1,k+1}}\right),\\
 \mathsf B_i&=Z_{i+1,N}\left(\frac{Z_{ii}}{Z_{i+1,i+1}}
   +\sum_{s=i+2}^{N}\frac{Z_{i+2,s-1}Z_{is}+Z_{i,s-1}Z_{i+2,s}}
                        {Z_{i+1,s-1}Z_{i+1,s}}\right).
\end{align*}
Let $\mathcal Q_{i,N-1}=Z_{iN}$ for $1\le i\le N-1$, and let
$\mathcal Q_{j+1,j}=Z_{NN}$ for $1\le j\le N-2$. Moving backward
from these values, define
\begin{equation}\label{eq:marked-triangular-circuit} \mathcal Q_{ij} =\frac{Z_{i+1,j}\mathcal Q_{i,j+1} +Z_{i,j+1}\mathcal Q_{i+1,j} +Z_{ij}\mathcal Q_{i+1,j+1}}{Z_{i+1,j+1}} \qquad(1\le i\le j\le N-2).\end{equation}

\begin{proposition}\label{prop:marked-potential-circuit}
We have $\mathsf A_k=q_{[1,k]\cup\{k+2\}}$,
$\mathsf B_i=q_{\{i\}\cup[i+2,N]}$, and
$\mathcal Q_{ij}=q_{[i,j]\cup\{N\}}$. Hence
\begin{equation}\label{eq:all-marks-circuit}
 \ttt^{-\beta_t}W_t=
 \begin{cases}
   \mathsf A_{t+1},       &0\le t\le N-3,\\
   Z_{2,N-1},     &t=N-2,\\
   \mathsf B_1,          &t=N-1,\\
   \mathsf B_{s+2},      &t=N+s,\quad 0\le s\le N-3,\\
   \mathcal Q_{11},&t=2N-2,\\
   Z_{22},        &t=2N-1 .
 \end{cases}
\end{equation}
Over the Laurent coefficient ring these functions can be computed
using $O(N^2)$ additions, multiplications, and divisions by monomials.
\end{proposition}
\begin{proof}
In the signed cube relation take $a=i,\ b=j+1,\ c=N$ and
$T=[i+1,j]$. The resulting identity is
\eqref{eq:marked-triangular-circuit} with
$\mathcal Q_{ij}=q_{[i,j]\cup\{N\}}$, including the specified
terminal values. To get the first sum, apply the same relation with
$N$ replaced by $k+2$ and divide by $Z_{i,k+1}$. The difference
\[ \frac{q_{[i,k]\cup\{k+2\}}}{Z_{i,k+1}} -\frac{q_{[i+1,k]\cup\{k+2\}}}{Z_{i+1,k+1}} =\frac{Z_{i+1,k}Z_{i,k+2}+Z_{i+1,k+2}Z_{ik}} {Z_{i,k+1}Z_{i+1,k+1}} \]
telescopes for $1\le i\le k$. Reversing interval indices in
this identity gives the formula for $\mathsf B_i$. The list of subsets
$S_t$ in Section~\ref{sec:marking} now gives \eqref{eq:all-marks-circuit}.
The triangular recurrence has $q_N$ nonterminal states. The two
families of sums have $O(N^2)$ summands in total, and the final
multiplication by the prescribed coefficient units takes $2N$
operations over the coefficient ring.
\end{proof}

\subsection{Paths and Laurent coefficients}
Carroll and Speyer obtained coefficient-one expansions for the cube
recurrence using groves \cite[Theorems~1 and~3]{CS}. The recurrence
\eqref{eq:marked-triangular-circuit} admits a path description that
also determines the support of each $W_t$.
Let $M=N-2$, and set $G_{ij}=\mathcal Q_{ij}/Z_{ij}$, including at the terminal indices. We use the characters
\begin{equation}\label{eq:normalized-flow-characters} d_{ij}=\frac{Z_{i+1,j}Z_{i,j+1}}{Z_{ij}Z_{i+1,j+1}} \quad(1\le i\le j\le M),\qquad b_i=\frac{Z_{iN}}{Z_{i,N-1}}\quad(1\le i<N),\qquad b_\varnothing=\frac{Z_{NN}}h .\end{equation}
Together with $h,Z_{1,N-1},\ldots,Z_{N-1,N-1}$ they form a basis
of the interval character lattice. Indeed, the $b_i,b_\varnothing$
recover all the $Z_{iN}$, and solving the formula for $d_{ij}$
in decreasing order of $i+j$ expresses each remaining $Z_{ij}$
as an integral Laurent monomial. Adjoining the characters $\zeta_a$
gives a basis of $\Lambda_N^\vee$.

From $(i,j)$ draw directed edges to $(i,j+1)$, $(i+1,j)$,
and $(i+1,j+1)$. We call these steps right, down, and diagonal.
Division in \eqref{eq:marked-triangular-circuit} gives
\[ G_{ij}=d_{ij}(G_{i,j+1}+G_{i+1,j})+G_{i+1,j+1}, \qquad G_{i,N-1}=b_i,\qquad G_{j+1,j}=b_\varnothing . \]
Thus a path contributes $d_{ij}$ whenever it takes a right or down
step from $(i,j)$, together with the character of its terminal
state. A diagonal step contributes $1$.

\begin{proposition}\label{prop:marked-path-support}
Distinct paths from the same starting state to the boundary give distinct monomials.
Every monomial of $W_t$ has coefficient one, and its exponent in each mutable
interval variable belongs to $\{-1,0,1\}$. If $s_0=1$ and
$s_a=s_{a-1}+\sum_{b=0}^{a-1}s_b s_{a-1-b}$ for $a\ge1$, then
\begin{equation}\label{eq:exceptional-mark-support-size} |E_{2N-2}|=\sum_{a=0}^{N-2}s_a =\sum_{b=0}^{N-2}\frac1{b+1}\binom{2b}{b}\binom{N-1+b}{2b+1} \ \ge\ 2^{N-2}.\end{equation}
\end{proposition}
\begin{proof}
A path monomial records the states at which the step was right or down.
The order of these states is recovered by sorting them by $i+j$, which strictly
increases along the path. A right step increases
the height $j-i$ by one, a down step decreases it by one, and
diagonal steps preserve it. Thus the height of the next recorded
state determines which step occurred. For the last such step use
the terminal height, which is $N-1-i$ for $b_i$ and $-1$ for
$b_\varnothing$. The intervening diagonal steps are then forced
by the recorded positions. After the last right or down step the
path follows diagonals to the boundary. This recovers the path from
its monomial, including paths with no recorded step. The lattice
basis \eqref{eq:normalized-flow-characters} therefore gives distinct
Laurent monomials in the original interval coordinates as well.
Applying the same argument on a shorter interval and reversing its
indices treats $\mathsf A_k$ and $\mathsf B_i$. Their explicit sums give the asserted
bounds on the mutable exponents. For $\mathcal Q_{11}$ use the unnormalized recurrence
\eqref{eq:marked-triangular-circuit}. A denominator $Z_{ab}$ can occur only at
$(a-1,b-1)$. In a numerator it occurs on a right step from $(a-1,b)$, a down step
from $(a,b-1)$, or a diagonal step from $(a,b)$. A monotone path can take at most
one of these three steps. The terminal factors and the coefficient monomials involve
only frozen variables. The two remaining functions are single interval coordinates times
coefficient monomials, so they satisfy the same bound.

To count the paths from $(1,1)$, draw a right step as an up step,
a down step as a down step, and a diagonal step as a horizontal
step of length two. Let $a=N-2$. A path ending at $j=N-1$
extends uniquely by down steps to a nonnegative excursion of
semilength $a$. A path ending at height $-1$ gives such an
excursion of semilength $<a$ on deleting its last step. These
operations are reversible. The resulting paths are the large
Schr\"oder paths. Decomposing an excursion at its first return to
height zero gives the recurrence for $s_a$. With $b$ up steps,
an excursion of semilength $j$ consists of a Dyck path of
semilength $b$ with $j-b$ horizontal steps in its $2b+1$
gaps. There are
$\frac1{b+1}\binom{2b}{b}\binom{j+b}{2b}$ choices. Summing first
over $b\le j\le a$ gives the second expression in
\eqref{eq:exceptional-mark-support-size}. Finally, an excursion
of semilength $a$ can be made in at least $2^a$ ways by choosing
at each stage a horizontal step or an up--down pair.
\end{proof}

\subsection{An extended formulation}
For $m\in\Lambda_{N,\R}$ write $z_{ij}=m(Z_{ij})$ for the value on the
interval character $Z_{ij}$, with $Z_{i,i-1}=h$.
Introduce real variables $u_{ij}$ for $1\le i\le j\le N-2$, with
terminal values $u_{i,N-1}=z_{iN}$ and $u_{j+1,j}=z_{NN}$.
The following inequalities give an \emph{extended formulation} of
$h_{2N-2}(m)\ge0$. The first three apply at each index of an auxiliary variable.
\begin{equation}\label{eq:circuit-hypograph}
 \begin{aligned}
 u_{ij}+z_{i+1,j+1}
 &\le z_{i+1,j}+u_{i,j+1},\\
 u_{ij}+z_{i+1,j+1}
 &\le z_{i,j+1}+u_{i+1,j},\\
 u_{ij}+z_{i+1,j+1}
 &\le z_{ij}+u_{i+1,j+1},\\
 u_{11}+\langle\beta_{2N-2},m\rangle&\ge0.
 \end{aligned}
\end{equation}
For each remaining $W_t$, require that the pairing of each Laurent exponent
with $m$ be nonnegative. To obtain these exponents from the formula
for $\ttt^{-\beta_t}W_t$ in~\eqref{eq:all-marks-circuit}, add $\beta_t$.

\begin{corollary}\label{cor:quadratic-fusion-inequalities}
Projection to $m$ gives $\mathcal K_N$. This description uses
$q_N$ auxiliary variables, $3q_N+1$ inequalities in
\eqref{eq:circuit-hypograph}, and $2(N-1)^2+1$ inequalities
from the other functions. Every integral $m\in\mathcal K_N$
has an integral lift. Imposing $\mathscr D_Nm=\gamma$ gives a
bounded polytope whenever the slice is nonempty.
\end{corollary}
\begin{proof}
Backward induction in \eqref{eq:circuit-hypograph} gives
$u_{ij}\le\mathcal Q_{ij}^{\trop}(m)$. These upper bounds are
attained simultaneously by tropicalizing the recurrence. Hence a
lift exists precisely when $h_{2N-2}(m)\ge0$ and all the remaining
inequalities hold. The componentwise greatest lift is integral
for integral $m$. The count for the remaining functions is
$\sum_{k=1}^{N-2}(2k+1)+\sum_{i=1}^{N-1}(2N-2i-1)+2=2(N-1)^2+1$.

Every state is reachable from $(1,1)$ by diagonal and right steps.
The inequalities along such a path bound $u_{ij}$ below by the
lower bound on $u_{11}$ minus a linear form in $m$. Since the
degree slice in $m$ is bounded by Lemma~\ref{lem:polytope-bounded},
these lower bounds and the tropical upper bounds are uniform on the
slice. This proves boundedness of the extended polytope.
\end{proof}
For $N=2$ the four coordinate inequalities already describe the cone.

\begin{corollary}\label{cor:fusion-real-feasibility}
Let $\boldsymbol\lambda=(\lambda,\mu,\nu)$ be dominant integral weights satisfying the
central congruence of Theorem~\ref{thm:degree-lattice}. For every integer $\ell\ge0$,
$\CB(\lambda,\mu,\nu;\ell)$ is nonzero exactly when the real slice
$\mathcal P_N(\boldsymbol\lambda;\ell)$ is nonempty. Thus the real linear inequalities of
Corollary~\ref{cor:quadratic-fusion-inequalities}, together with the degree equations, decide
nonvanishing. If the tensor space is nonzero, let
$a=\min_{n\in\mathcal T_N(\boldsymbol\lambda)}\operatorname{th}_N(n)$. For every integer
$k\ge1$, the first nonzero level for $k\boldsymbol\lambda$ is $\lceil ka\rceil$.
The denominator of $a$ in lowest terms is at most $\lfloor N/2\rfloor$.
\end{corollary}
\begin{proof}
At a rational level $\ell\ge0$, the real slice is nonempty exactly when some positive
integral multiple contains a lattice point. By Theorem~\ref{thm:polytope-count}
this is equivalent to nonvanishing after a common dilation of the weights and level.
At positive integral $\ell$ the weights are then integrable, and type~$A$ fusion
saturation on the central lattice gives nonvanishing at $\ell$ itself
\cite[Theorem~1.8]{BelkaleQuantumHorn}. At level zero the cone contains only the origin.

The rational piecewise-linear threshold function attains its minimum $a$
at a rational point of the tensor polytope. Clearing denominators gives
a lattice point in a dilated tensor polytope, where the threshold is
nonnegative. By homogeneity, $a\ge0$. The minimum at $k\boldsymbol\lambda$ is $ka$ by homogeneity.
The real slice formula in Theorem~\ref{thm:uniform-threshold} now gives the first
integral level $\lceil ka\rceil$.

Write $w_{ji}$ for the decreasing trace-zero coordinates of the weight at flag $j$.
By the multiplicative Horn theorem, nonvanishing after dilation at a positive
rational level is equivalent to the alcove bounds and the inequalities
$\sum_{j=1}^3\sum_{i\in I_j}w_{ji}\le d\ell$ indexed by nonzero degree-$d$ three-point
Gromov--Witten invariants of the Grassmannian $\operatorname{Gr}(r,N)$, where each
$I_j$ has size $r$ \cite[Theorem~3.1 and \S8]{AW}. Each left side is integral. Indeed, changing an $r$-subset changes its sum by
an integer, and the central congruence makes the sum of the first $r$ coordinates
over the three flags integral. The degree-zero inequalities already hold because the tensor
space is nonzero. The alcove gives integral lower bounds on $\ell$. Every other
lower bound has denominator dividing $d>0$. The three Schubert codimensions
sum to $r(N-r)+Nd$ and are each at most $r(N-r)$. Hence $d\le N/2$, proving
the bound for the least feasible level.
\end{proof}

\subsection{Thresholds for $\SL_4$}\label{sec:sl4-fusion-pyramid}

\begin{theorem}\label{thm:sl4-threshold-interval}
Suppose the $\SL_4$ tensor space of weights $\boldsymbol\lambda$ is nonzero.
Let $a$ and $b$ be the minimum and maximum of $\operatorname{th}_4$ on the real
tensor polytope $\mathcal T_4(\boldsymbol\lambda)$. For each integer $k\ge1$
the thresholds occurring at $k\boldsymbol\lambda$ are exactly the integers from
$\lceil ka\rceil$ to $\lfloor kb\rfloor$. In particular the fusion multiplicity
first reaches the tensor multiplicity at level $\lfloor kb\rfloor$.
\end{theorem}
\begin{proof}
Write $X=Z_{22}$, $Y=Z_{23}$ and $U=Z_{33}$. Setting the coefficient characters to one
preserves the mutable exponents because all coefficients are positive.
By~\eqref{eq:all-marks-circuit}, $W_2=Y$, $UW_4=1+X+Y$, $W_5=U$, $W_7=X$, and
\[ UW_1=XW_3=1+\frac{(1+X)(1+U)}Y,\qquad XYU W_6=(1+X+Y)(1+Y+U). \]
Thus the mutable exponents lie in $\{-1,0,1\}$, with at most one $+1$ per monomial.
By the central congruence and Proposition~\ref{prop:coefficient-fiber}, the
values on the coefficient characters are fixed integers. The remaining
coordinates $p=(n_{22},n_{23},n_{33})$ identify the lattice in the degree slice
with $\Z^3$.
Each tensor inequality has the form $c+\sum_{j\in J}p_j\le p_i$
or $c+\sum_{j\in J}p_j\le0$, with $c\in\Z$. For a real point of the
polytope, taking floors preserves these inequalities because
$c+\sum_{j\in J}\lfloor p_j\rfloor\le\lfloor c+\sum_{j\in J}p_j\rfloor$.
Thus rounding the mutable coordinates down gives an integral point of the same polytope.

The real polytope is convex, so its continuous threshold function takes every value between $a$ and $b$.
If its value is an integer $t$, the integral translates $x,y,u$
in~\eqref{eq:three-threshold-forms} satisfy $x=t+\min(0,y,u)$. Hence
$\lfloor x\rfloor=t+\min(0,\lfloor y\rfloor,\lfloor u\rfloor)$,
so the resulting lattice point still has threshold $t$.
At weights $k\boldsymbol\lambda$ both the polytope and its threshold values
scale by $k$. The basis in Theorem~\ref{thm:uniform-threshold} gives the assertion.
\end{proof}

For $N=5$ the term $Z_{13}Z_{22}Z_{34}/(Z_{23}Z_{33})$ of $\mathsf A_2$ already has
two positive mutable exponents. Rasmussen and Walton obtained the interval for $\SL_4$
from their proposed threshold rule for Berenstein--Zelevinsky triangles
and conjectured consecutive thresholds for every $\SL_N$
\cite[(35), (40)]{RW}.

The stabilization level has a formula due to B\'egin \cite[(E.48)]{BeginThesis}, also given in \cite[(48)]{RW}.
Write the three weights as $\lambda_i=\sum_j\lambda_{ij}\omega_j$ and their sum as
$\sum_{j=1}^3 S_j\alpha_j$, where $\alpha_j$ are the simple roots.
The central congruence gives $S_j\in\Z$.

\begin{corollary}\label{cor:sl4-last-threshold}
Suppose the $\SL_4$ tensor space of weights $\boldsymbol\lambda$ is nonzero.
The least level at which the fusion multiplicity equals the tensor
multiplicity is
\[ s(\boldsymbol\lambda)=\min\{S_1,\,S_3,\,S_2-\max_{1\le i\le3}\lambda_{i2}\}. \]
In the theta coordinates of Theorem~\ref{thm:uniform-threshold},
the maximum of $\operatorname{th}_4$ on the real polytope
$\mathcal T_4(\boldsymbol\lambda)$ equals $s(\boldsymbol\lambda)$.
\end{corollary}
\begin{proof}
Let $L_i=S_2-\lambda_{i2}$. For each of the eighteen generators $g$ of the tensor-invariant
algebra \cite[\S4, table of generators]{HTW}, evaluate $S_1,S_3,L_1,L_2,L_3$ on its weights.
The forms in the last column equal $\delta(g)+1$, and all others equal $\delta(g)$.
Here $i,j,k$ are distinct.
\[
\begin{array}{c|ccc|c|l}
g&\lambda_i&\lambda_j&\lambda_k&\delta(g)&\text{forms equal to }\delta(g)+1\\ \hline
P_{ij}&\omega_1&\omega_3&0&1&\varnothing\\
T_i&0&\omega_2&\omega_2&1&L_i\\
A_i&\omega_2&\omega_1&\omega_1&1&S_1,L_j,L_k\\
C_i&\omega_2&\omega_3&\omega_3&1&S_3,L_j,L_k\\
B_i&\omega_1+\omega_3&\omega_2&\omega_2&2&L_i
\end{array}
\]
These weight spaces are one-dimensional by the Pieri rule. The $B_i$ are flag
permutations of $e_{2,2;1}$ up to scalar and have threshold two by
Proposition~\ref{prop:exact-level-two}. All other generators are level-one determinants.

By~\eqref{eq:level-Rees}, stabilization occurs when the filtration first
contains the whole weight space. Monomials of the given weights span this
space, and each is nonzero since $\mathfrak T_4$ is a domain. The least
such level is therefore the largest $\delta$ among these monomials.
Additivity of $\delta$ on products and the table show that each of the
five linear forms bounds this maximum. Choose a monomial of maximal
$\delta$. If all five bounds were strict, the table would force factors $A_i$ and $C_j$. For $i\ne j$, replacing
$A_iC_j$ by $B_kP_{ji}$ preserves the weights and raises the threshold by one.
All $A$ and $C$ factors must therefore share an index $i$. Strictness for $L_i$
then requires $T_i$ or $B_i$. With $j,k$ the other indices, replace $A_iC_iT_i$
by $B_jB_k$, or $A_iC_iB_i$ by $B_jT_kP_{ik}P_{ki}$. Each replacement produces a nonzero monomial of the same weights and
raises $\delta$ by one, contradicting maximality. Thus the least bound
is attained, which proves the stabilization formula.

For the real maximum $b$, apply Theorem~\ref{thm:sl4-threshold-interval}
to the dilates $k\boldsymbol\lambda$. Their stabilization levels are
$\lfloor kb\rfloor$, while the formula just proved gives
$k s(\boldsymbol\lambda)$ for every positive integer $k$. Dividing by
$k$ and passing to the limit gives $b=s(\boldsymbol\lambda)$.
\end{proof}

If the minimum threshold on the real tensor polytope is nonintegral,
then $a=S_2/2$. Indeed, the
dimension bound in Corollary~\ref{cor:fusion-real-feasibility} permits
degree two only for three point classes on $\operatorname{Gr}(2,4)$.
On this Pl\"ucker quadric three general points span a plane that cuts out their
unique conic, so their degree-two invariant is one. The corresponding bound is
$2\ell\ge S_2$, the sum of the first two trace-zero coordinates over the three flags.

For example, let $\eta=\omega_1+2\omega_2+\omega_3$. At $(\eta,\eta,\eta)$
we have $(S_1,S_2,S_3)=(6,9,6)$, giving $a\ge9/2$ and $b=6$.
The product of the three cyclic translates of each of $q_{022},q_{112},q_{233}$
has weights $(2\eta,2\eta,2\eta)$ and level nine, so $a=9/2$.
At weights $(k\eta,k\eta,k\eta)$ the thresholds therefore range from
$\lceil9k/2\rceil$ to $6k$ \cite[(47)--(48)]{RW}.

\begin{proposition}\label{prop:sl4-fusion-pyramid}
Let $\rho=\omega_1+\omega_2+\omega_3$,
$\boldsymbol\lambda=(\rho,\rho+\omega_1,\rho+\omega_1)$, and
$\gamma=(\boldsymbol\lambda;5)$. The integral affine coordinates
$(x,y,u)=(m_{22},m_{23}-1,m_{33}-1)$ identify $P_4(\gamma)$
with the square pyramid
\[ P=\{(x,y,u):0\le u,\quad u\le x\le1-u,\quad u\le y\le1-u\}. \]
Its base is the unit square and its apex is $(\tfrac12,\tfrac12,\tfrac12)$.
For every integer $k\ge0$, the distinct thresholds at $k\boldsymbol\lambda$ are
$4k+i$, $0\le i\le k$,
with multiplicities $(i+1)(k+1-i)$. For integers $0\le s\le k$,
\[ \dim\CB(k\boldsymbol\lambda;4k+s)=\frac{(s+1)(s+2)(3k+3-2s)}6 . \]
At level $5k$ the fusion coefficient reaches its stable value
$N_{k\rho,\,k(\rho+\omega_1)}^{\,k(\rho+\omega_3)}(5k)=\binom{k+3}{3}$.
\end{proposition}
\begin{proof}
In coefficient coordinates $(h,Z_{11},Z_{12},Z_{13},Z_{14},\allowbreak
Z_{24},Z_{34},Z_{44},\zeta_1,\zeta_2)$ the slice has vector
$c=(1,1,1,1,1,1,1,0,1,1)$.
Indeed, with mutable entries zero, $\mathsf E_4$ gives the exponents of
$P f_1^3f_3^2f_4f_6^2/(E_2 Qf_2f_5)$. The two mutations at $B_1,Q$ give
$E_2,P,Q$ the degrees of $Q_{02},Q_{20},Q_{32}$, respectively, so this monomial
has degree $\gamma$ by~\eqref{eq:source-frozen}.

On this slice the coefficient shifts for $W_4,W_5,W_6$ are $0,-1,0$,
so $h_5=u$. In~\eqref{eq:all-marks-circuit} the first and last terms of
$\mathcal Q_{22}=(Z_{22}Z_{34}+hZ_{24}+Z_{23}Z_{44})/Z_{33}$ give bounds
$x-u,y-u\ge0$ from $W_4$. In $W_6$ the path from $(1,1)$ through $(1,2)$
to $(2,2)$ multiplies these terms by $hZ_{13}/(Z_{22}Z_{23})$, of value $1-x-y$.
This gives $1-y-u,1-x-u\ge0$, so the image of the fusion polytope
$P_4(\gamma)$ under the stated translation is contained in $P$.
The three monomials of $W_0$ have values $1-x+y,1-x,1-x+u$, so $h_0=1-x$ on $P$.

Consider four products of degree $\gamma$.
\begin{align*}
 M_0&=Q_{10}Q_{02}Q_{03}Q_{21}Q_{31}, & M_1&=Q_{11}Q_{01}Q_{03}Q_{22}Q_{30},\\
 M_2&=Q_{12}Q_{01}Q_{03}Q_{20}Q_{31}, & M_3&=Q_{13}Q_{01}Q_{02}Q_{21}Q_{30}.
\end{align*}
At $z=1$ the determinants $q_{abc}$ with $a+b+c=4$ are, up to sign, coordinates
of the standard cluster chart on triples of decorated flags \cite[\S2.3]{Magee}.
All factors above belong to this chart, and only $M_i$ contains $Q_{1i}$.
Thus the four products are algebraically independent, giving
$\dim(R_4)_{k\gamma}\ge\binom{k+3}{3}$.

In $kP$, fixing $x=i$ leaves $0\le u\le\min(i,k-i)$ and $u\le y\le k-u$.
Summing $k-2u+1$ over integral $u$ gives $(i+1)(k+1-i)$ points. Their total
over $0\le i\le k$ is $\binom{k+3}{3}$. By the dimension bound and
Theorem~\ref{thm:polytope-count}, the image of $P_4(k\gamma)$ under the translation
$(m_{22},m_{23}-k,m_{33}-k)$ contains all these lattice points. Equality at
every dilation gives equality of the rational polytopes.

Here $(S_1,S_2,S_3)=(6,7,5)$ and each $\lambda_{i2}=1$.
Corollary~\ref{cor:sl4-last-threshold} gives stabilization at level $5k$ for
$k\boldsymbol\lambda$, so every tensor basis vector occurs in the level-$5k$
slice. In this slice $h_0=k-x$, so the vectors indexed by points with $x=i$
have threshold $5k-h_0=4k+i$. Summing the multiplicities for $i\le s$ gives the fusion dimension.
\end{proof}

\begin{corollary}\label{cor:sl4-pyramid-toric-section-algebra}
For the degree $\gamma$ of Proposition~\ref{prop:sl4-fusion-pyramid}, the section algebra
$\bigoplus_{k\ge0}(R_4)_{k\gamma}$ is a polynomial ring on four generators of degree one.
Its toric special fibre is
\[ \C[a_{00},a_{10},a_{01},a_{11},b]/(a_{00}a_{11}-a_{10}a_{01}),\qquad \deg a_{ij}=1,\quad \deg b=2. \]
\end{corollary}
\begin{proof}
The dimension count in Proposition~\ref{prop:sl4-fusion-pyramid} shows that the
degree-$k$ monomials in $M_0,M_1,M_2,M_3$ form a basis of $(R_4)_{k\gamma}$.
The special fibre is the Ehrhart algebra of $P$ by
Proposition~\ref{prop:theta-toric-degeneration}. A lattice point $(x,y,u)$ of $kP$
is uniquely the sum of $u$ copies of the doubled apex $(1,1,1)\in2P$ and the base
point $(x-u,y-u,0)$ of $(k-2u)P$. Thus this algebra is the Ehrhart algebra of the
unit square with one polynomial generator $b$ of degree two adjoined. The four vertices of the square generate its semigroup, with the single relation
equating the sums on the two diagonals.
\end{proof}

\subsection{The Newton polytopes of the boundary functions}
Recall that $\Delta_t=\Newt(W_t)=\conv(E_t)$ in $\Lambda_N^\vee\otimes_\Z\R$.
We say that a lattice polytope has the \emph{integer decomposition
property} if each lattice point of its $k$-th dilate is a sum
of $k$ lattice points of the polytope.

\begin{theorem}\label{thm:marked-newton-normality}
Each $\Delta_t$ is integrally affinely equivalent to a $0$--$1$
polytope and has the integer decomposition property. Its lattice
points are exactly its vertices and comprise all of $E_t$. For
every $k\ge1$,
\[ k\Delta_t\cap\Lambda_N^\vee= \underbrace{E_t+\cdots+E_t}_{k\ \mathrm{summands}}=\Supp(W_t^k). \]
In the triangular path description every lattice point of a dilate
has an integral flow above it.
\end{theorem}
\begin{proof}
First consider $G_{ij}$ for a fixed starting state $p=(i,j)$.
In the basis \eqref{eq:normalized-flow-characters}, a path monomial
records each right or down step by its starting state and its terminal
character by a single additional entry. Thus all exponents are
$0$--$1$ vectors. Every integral point of their convex hull
also has $0$--$1$ coordinates. In a convex combination equal
to such a vector, every summand of positive weight must agree in
every coordinate. This proves the assertions about vertices and
lattice points of the undilated polytope.

A point of its $k$-th dilate is a weighted sum of paths from $p$
whose nonnegative weights sum to $k$. They give a real flow with
right, down, and diagonal edge values $r_{ij},v_{ij},a_{ij}$ at
each state. The projection to exponent coordinates remembers
$s_{ij}=r_{ij}+v_{ij}$ and the terminal masses
$\nu_1,\ldots,\nu_{M+1},\nu_\varnothing$, where $M=N-2$.
We show that integral $s,\nu,k$ admitting a real flow also admit
an integral one. All entries indexed outside $1\le i\le j\le M$
in the following recursions are zero.

Conservation at a state and the definitions of the terminal masses
give
\begin{align*}
 s_{ij}+a_{ij}
    &=r_{i,j-1}+v_{i-1,j}+a_{i-1,j-1}+k\mathbf1_{(i,j)=p},\\
 \nu_i&=r_{iM}+a_{i-1,M}\quad(1\le i\le M+1),&
 \nu_\varnothing&=\sum_{i=1}^{M}v_{ii}.
\end{align*}
Set $t_{ij}=r_{ij}+t_{i-1,j-1}$ and define the integral constants
$a^0_{ij}=a^0_{i-1,j-1}+s_{i-1,j}-s_{ij}+k\mathbf1_{(i,j)=p}$.
Substitution in conservation gives
\[ r_{ij}=t_{ij}-t_{i-1,j-1},\qquad v_{ij}=s_{ij}-r_{ij},\qquad a_{ij}=a^0_{ij}+t_{i,j-1}-t_{i-1,j}. \]
Conversely these expressions satisfy conservation for every $t$.
For $1\le i\le M$, the equations specifying the mass at the right boundary now read
$t_{iM}=\nu_i-a^0_{i-1,M}+t_{i-2,M}$, fixing the last column
integrally. The two remaining masses are
$\nu_{M+1}=a^0_{MM}-t_{M-1,M}$ and
$\nu_\varnothing=\sum_i s_{ii}-t_{MM}$, so depend only on that
column. The other restrictions on $t$ are precisely nonnegativity
of the edge values, or
\[ 0\le t_{ij}-t_{i-1,j-1}\le s_{ij},\qquad t_{i-1,j}-t_{i,j-1}\le a^0_{ij}. \]
Each is a difference inequality with integral bound. Taking the
floor of every $t_{ij}$ preserves all of them and fixes the last
column. The resulting integral flow projects to the given exponent vector.
Successively subtracting unit flows along paths decomposes it into
$k$ paths, since the graph is acyclic. This proves the integer
decomposition property.

For $\mathsf A_j$ use the shorter interval $[1,j+2]$ and start at
$(1,j)$. Its interval characters span a coordinate sublattice
of the full character lattice. The same argument applies to $\mathsf B_i$
after reversing $[i,N]$, with $\mathsf B_{N-1}$ a monomial. Multiplying
by $Z_{ij}$ to undo normalization or by $\ttt^{\beta_t}$ shifts
all exponents by an integral character, preserving integer
decomposition. Each remaining boundary function, including each of the four
for $N=2$, is a monomial. Finally positivity of the Laurent coefficients gives
$\Supp(W_t^k)=E_t+\cdots+E_t$. Equivalently, the semigroup
generated by $(1,a)$ for $a\in E_t$ consists of all lattice
points of its cone.
\end{proof}

\subsection{Facets of the cone of regular labels}

\begin{theorem}\label{thm:complete-marked-facets}
The inequalities $\langle a,m\rangle\ge0$, $a\in E_t$,
$0\le t<2N$, give the facets of $\mathcal K_N$ without
repetition. Their normals are primitive in $\Lambda_N^\vee$.
With $s_a$ as in Proposition~\ref{prop:marked-path-support},
the number of facets is $2(N-1)^2+1+\sum_{a=0}^{N-2}s_a$.
\end{theorem}
\begin{proof}
Every $a\in E_t$ is a vertex by Theorem~\ref{thm:marked-newton-normality}.
Choose a functional with unique minimum at $a$ on $E_t$. For $J=\{t\}$,
\eqref{eq:frozen-face-point} gives a point at which only the inequality for $a$
is an equality. Thus each inequality defines a distinct facet, and its normal
is primitive because $\langle a,\mathbf v_t\rangle=1$.

For $N\ge3$, the two boundary functions from single interval coordinates,
the $2k+1$ terms of each
$\mathsf A_k$, and the $2(N-i)-1$ terms of each $\mathsf B_i$ account for
$2(N-1)^2+1$ facets. Equation~\eqref{eq:exceptional-mark-support-size}
counts the remaining ones. For $N=2$ the formula gives the four
facets of the coordinate orthant.
\end{proof}

The same points show that the inequalities indexed by $E_t$ give distinct facets
of $\{m:h_t(m)\ge0\}$ for a single boundary function. In particular
$h_{2N-2}\ge0$ alone has $\sum_{a=0}^{N-2}s_a$ facets for
$N\ge3$, although \eqref{eq:circuit-hypograph} uses only
$3q_N+1$ inequalities. The first full facet counts, for
$N=2,\ldots,8$, are $4,12,28,64,172,588,2420$. Intersecting
with an affine slice of fixed degree can make some inequalities redundant,
as the pyramid for $\SL_4$ illustrates.

\appendix
\section{Global monomials in the determinant seed}\label{app:mutation-certificates}
A \emph{global monomial} on $\sourceopen$ is a seed monomial in a
reachable seed, allowing arbitrary integral powers of the frozen units.
The atlas has \emph{enough global monomials} if for every nonzero integral
vector $v\in\Z^{d_N}$, the Gauss valuation of weight $v$ in the initial coordinates
takes a negative value on some global monomial
\cite[Definition~0.11]{GHKK}.

\begin{theorem}\label{thm:conformal-egm}
For every nonzero $v\in\R^{d_N}$, the Gauss valuation of weight $v$ in
the initial coordinates takes a negative value on a global monomial of the LP atlas. For $N\ge3$, the initial coordinates, the inverses of the frozen
coordinates, and $2N-5$ further global monomials suffice. Each of these
monomials belongs to a seed at distance at most $\lfloor(N-1)/2\rfloor$ from $\Sigma_N$.
\end{theorem}

We work over the Laurent coefficient ring $\C[f_0^{\pm1},\ldots,f_{2N-1}^{\pm1}]$. The proof of
Theorem~\ref{thm:conformal-egm} uses a sequence of mutations along each nonempty row of the $X$ and $Y$
arrays. The two calculations differ only at the last variable.

Fix $a$ and write $m=a-1$. For the $X$ array, take $2\le a\le N-2$ and $l=\max(0,2a-N)$. Use
$x_t=X_{a,t}$ for $l\le t\le m$, $A_t=Y_{a-1,t-1}Y_{a,t}$ for $l<t\le m$, and $A_{m+1}=V_{a-1}U_a$. The
final index is $b=m$. For the $Y$ array, take $2\le a\le N-3$ and $l=\max(0,2a+1-N)$. Use $x_t=Y_{a,t}$
for $l\le t\le m$, append $x_a=U_aV_a$, and take $A_t=X_{a,t-1}X_{a+1,t}$ for $l<t\le a$,
$A_{a+1}=U_{a-1}V_{a+1}$. Here $b=a$ and the final mutation is at $U_a$. In both cases $x_l$ is frozen
and $x_{b+1}=1$ by convention.

After the substitutions in~\eqref{eq:product-endpoints}, the initial exchange
polynomial for the variable to be mutated at step $t$ is
\[ F_t=\alpha_t x_{t+1}A_t+\beta_t x_{t-1}A_{t+1},\qquad l<t\le b, \]
where $\alpha_t,\beta_t$ are the frozen Laurent monomials prescribed by~\eqref{eq:homogenize}. For
$t=b=a$ in the $Y$ array this denotes $F_{U_a}=F_{V_a}$. Define $\lambda_{l+1}=1$ and
$\lambda_{t+1}=\lambda_t\beta_t/\alpha_t$.

\begin{lemma}\label{lem:conformal-row-monomials}
In each array the function
\begin{equation}\label{eq:path-global} G=x_l\sum_{t=l+1}^{b+1}\frac{\lambda_t A_t}{x_{t-1}x_t}\end{equation}
is a global monomial. It is a seed monomial after mutation at the indicated variables in increasing order of $t$.
\end{lemma}
\begin{proof}
For each $l<t\le b$, the two terms involving $x_t^{-1}$ have sum $\frac{x_l\lambda_t}{\alpha_t x_{t-1}x_{t+1}}\,\frac{F_t}{x_t}$.
The quotient $F_t/x_t$ is regular by Section~\ref{sec:first-mutations}, including
the case $x_b=U_aV_a$ by~\eqref{eq:source-hats}. This accounts for every prime
divisor in the denominators of $G$, so normality gives regularity on $\sourceopen$.

To compute the successive variables, invert the mutable coordinates off the path. The factors $A_t$ are
now units. Normalize the new variables up to units in this enlarged coefficient ring. The first mutation
gives $z_{l+1}=F_{l+1}/x_{l+1}$. At subsequent steps the exchange rule gives
\[ x_t z_t=\alpha_t x_{t+1}z_{t-1}+(\beta_{l+1}\cdots\beta_t)x_lA_{t+1}\qquad(l+1<t\le b). \]
Indeed the substitution for $x_{t-1}$ uses the preceding exchange evaluated at $x_t=0$, whose sole
surviving term is $(\beta_{l+1}\cdots\beta_{t-1})x_lA_t$. Cancelling $A_t$ gives the formula. For the
final mutation at $U_a$, the unchanged $V_a$ is a unit, so we can use $x_b=U_aV_a$ as the active
coordinate. If $z_t$ is divided by $(\alpha_{l+1}\cdots\alpha_t)x_{t+1}$, the recurrence adds the term
$x_l\lambda_{t+1}A_{t+1}/(x_tx_{t+1})$ to the preceding sum. At $t=b$ this gives~\eqref{eq:path-global}.

Freezing the coordinates off the path preserves mutation at its active coordinates up to units in the
enlarged coefficient ring \cite[Proposition~3.7]{LP}. The expression for $G$ is therefore a single
Laurent monomial in the reached seed before localization. A negative exponent at a mutable variable
would give a pole on its prime divisor, since the other coordinates in that seed are distinct primes or
units \cite[Proposition~1.1]{Foundations}. Regularity excludes such an exponent.
\end{proof}

\begin{proof}[Proof of Theorem~\ref{thm:conformal-egm}]
If a Gauss valuation is nonzero on a frozen character, then it is negative
on that character or its inverse. If the valuation is negative on an initial
mutable variable, that variable suffices. It remains to consider a Gauss
valuation $\nu$ that vanishes on the frozen characters and is nonnegative on
the initial mutable variables. Suppose also that every $G$
in~\eqref{eq:path-global} and the first mutants of $U_1,U_{N-2}$ have nonnegative value.

Write $s_{a,t}=\nu(X_{a,t})$ and $v_{a,t}=\nu(Y_{a,t})$. All terms of~\eqref{eq:path-global} have
positive coefficients, so each has nonnegative value. The terms at the interior array entries give
\[
\begin{aligned}
 s_{a,t-1}+s_{a,t}&\le v_{a-1,t-1}+v_{a,t},\\
 v_{a,t-1}+v_{a,t}&\le s_{a,t-1}+s_{a+1,t}.
 \end{aligned}
\]
Give $X_{a,t}$ the position $(t,N-2a+t)$ and $Y_{a,t}$ the position $(t,N-2a-1+t)$. Frozen entries lie
on the coordinate axes. At every interior position $(i,j)$ the two inequalities now have the same form,
$0\le w_{ij}\le w_{i-1,j}+w_{i,j-1}-w_{i-1,j-1}$, where $w_{ij}$ is the value at that position.
Induction on $i+j$ gives $w_{ij}=0$ throughout.

For $2\le a\le N-3$, the term $t=a$ in the $Y$ sum then gives $\nu(U_a)+\nu(V_a)\le0$. At $a=1,N-2$, the
first mutant $F_{U_a}/(U_aV_a)$ gives the same inequality since the term $D_aD_{a+1}$
in~\eqref{eq:source-pair} has value zero. This proves $\nu=0$. For $N\ge4$ there are $N-3$ sums from the
$X$ array, $N-4$ from the $Y$ array and two further mutations, giving $2N-5$ functions. The lengths
$a-1-\max(0,2a-N)$ and $a-\max(0,2a+1-N)$ are at most $\lfloor(N-1)/2\rfloor$. For $N=3$ the two further
mutations give the same function, and for $N=2$ the initial torus has only frozen characters.
\end{proof}

\section{Coefficient fibres}\label{app:coefficient-fibres}
Write $X_N=\Spec R_N$ and fix $J\subseteq\{0,\ldots,2N-1\}$.

\subsection{Simultaneous coefficient fibres}\label{sec:simultaneous-coefficient-fibres}
For a field extension $K/\C$ and $\mathbf a\in K^J$, the fibre of
$(f_j)_{j\in J}:X_N\to\mathbb A^J$ over $\mathbf a$ has coordinate ring
$A_{J,\mathbf a}=(R_N\otimes_\C K)/(f_j-a_j:j\in J)$.

\begin{theorem}\label{thm:conformal-all-fibres-reduced}
For each $J$, the coefficient morphism $X_N\to\mathbb A^J$ is faithfully flat and Gorenstein of relative
dimension $d_N-|J|$. Every geometric fibre is reduced and semi-log canonical, with trivial dualizing
sheaf. The filtration by level on each fibre ring satisfies $\gr_{\mathrm{level}} A_{J,\mathbf a}\simeq
A_{J,\mathbf 0}$. For $J=\{0,\ldots,2N-1\}$ the relative dualizing module has a homogeneous generator of
degree zero, and for $N\ge3$ the zero fibre is singular at its vertex.
\end{theorem}
\begin{proof}
Corollary~\ref{cor:conformal-free-coefficients} gives a homogeneous
free basis over $\C[f_j:j\in J]$. Thus the map is faithfully flat and the equations
$f_j-a_j$ form a regular sequence of length $|J|$ after scalar extension.
Each fibre is thus Gorenstein of dimension $d_N-|J|$, and adjunction gives
it a trivial dualizing sheaf. For the full coefficient ring the canonical generators of $S_N$ and $R_N$ have
the same degree $\boldsymbol\kappa_N$, so $\omega_{R_N/S_N}\simeq R_N$ as graded modules. At the homogeneous vertex of
the full zero fibre, regularity would make its positively graded coordinate ring a polynomial ring on
$r_N$ positive-degree generators. Indeed, homogeneous lifts of a cotangent-space basis generate the
ring, and the dimension excludes any relation. For $N\ge3$, the canonical
module would then have a generator of strictly positive level, contrary to
graded adjunction.

The Rees algebra of the level filtration is
\[ B=(R_N\otimes_\C K)[s]/(f_j-a_js:j\in J),\qquad \deg s=1. \]
Indeed, sending each free basis element $b$ of level $e$ to $s^e\bar b$ identifies a $K[s]$-basis of
$B$ with one of the Rees algebra in $A_{J,\mathbf a}[s]$. Setting $s=0$ gives
$\gr_{\mathrm{level}}A_{J,\mathbf a}\simeq A_{J,\mathbf 0}$. The geometric reducedness of all these fibres follows from
Corollary~\ref{cor:frozen-divisor-degeneration}.

Take $K=\C$. For nonempty $J$, the zero fibre is a reduced intersection of log canonical centres of
$(X_N,\sum_t V(f_t))$, hence a union of such centres. It is Du Bois, as is $X_N$ when $J$ is empty
\cite[Theorems~1.4 and~1.7]{KollarKovacsDB}. Deformation of Du Bois singularities along a Cartier
divisor makes the total space Du Bois near that fibre \cite[Theorem~4.1]{KovacsSchwedeDeform}. The
complement of its Du Bois locus is closed and invariant under the multiplicative group acting by level.
The positive level grading on $B$ contracts every orbit to the homogeneous
point of $\Spec B$, which lies on the special fibre. Hence this complement
is empty.
Over $s\ne0$ the family is $\Spec A_{J,\mathbf a}\times\Gm$, so smooth descent gives the Du Bois
property on the given fibre. Du Bois singularities are seminormal, and Corollary~4.3 of
\cite{DohertyProjection} now gives semi-log canonicity. The argument applies to geometric fibres after
extension to an algebraically closed field of characteristic zero. The defining equations, resolutions,
and the coherent complexes computing the Du Bois condition descend to finitely generated subfields and
commute with extension of algebraically closed fields.
\end{proof}

\subsection{One frozen section and the frozen boundary}\label{sec:frozen-Rees}
For one frozen section, the level grading identifies all the nonzero fibres.

\begin{corollary}\label{cor:one-frozen-pencils}
Let $f=f_t$ and $A=R_N/(f-1)$. Every fibre of $f:X_N\to\mathbb A^1$ is
geometrically integral. Over $\Gm$ the morphism is the projection
$\Spec A\times\Gm\to\Gm$, and $\Spec A$ is factorial with canonical singularities.
\end{corollary}
\begin{proof}
The zero fibre is integral because $f$ is prime by Lemma~\ref{lem:determinant-primes}. Since $f$ has level one, sending
the class of a homogeneous element $r$ of level $d$ to $rf^{-d}$ identifies $A$
with the degree-zero part of $R_N[f^{-1}]$. Hence $R_N[f^{-1}]\simeq A[f^{\pm1}]$, which gives the product over $\Gm$.
As a subring of $R_N[f^{-1}]$, the algebra $A$ is a domain. Both $\Spec A$
and $V(f)$ are integral over the algebraically closed field $\C$, so they
are geometrically integral. Factoriality of $R_N[f^{-1}]$ descends
to $A$ by the Laurent polynomial description. The variety $\Spec R_N[f^{-1}]$
has canonical singularities by Corollary~\ref{cor:conformal-canonical}. These descend
as well, since a resolution of $\Spec A$ has the same discrepancies after taking
its product with $\Gm$.
\end{proof}

\begin{corollary}\label{cor:slc-frozen-boundary}
The union of the frozen divisors and each of its irreducible components are
semi-log canonical with trivial dualizing sheaf.
\end{corollary}
\begin{proof}
Let $D=V(\prod_t f_t)$. The pair $(X_N,D)$ is log canonical by
Corollary~\ref{cor:conformal-canonical}. Each $V(f_t)$ is a prime divisor of coefficient one
in $D$, hence a log canonical centre. Each component and their reduced union are therefore
Du Bois by \cite[Theorem~1.4]{KollarKovacsDB}, and in particular seminormal.
Since $X_N$ is Gorenstein with trivial dualizing sheaf, adjunction gives these same properties
for each of the principal Cartier divisors $D$ and $V(f_t)$. Semi-log canonicity follows
from \cite[Corollary~4.3]{DohertyProjection}.
\end{proof}

\subsection{The fibres over the coefficient torus}
Over $(\Gm)^{2N}$ the fibres have dimension $r_N$. By Theorem~\ref{thm:conformal-coefficient-reduction},
when $N$ is even they are all isomorphic to the smooth factorial factor
$X_N^{\mathrm{red}}$. When $N$ is odd, the fibre over a point $\mathbf a$
of the coefficient torus is isomorphic to the fibre of
$\kappa_N:X_N^{\mathrm{red}}\to\Gm$ at the value of the frozen Laurent
monomial $\kappa_N$ at $\mathbf a$.
Only finitely many such values can have singular fibres. Indeed each irreducible component of the
critical locus of $\kappa_N$ maps to a single point because the differential vanishes at its generic
point in characteristic zero.

For $N\ge4$ we can locate possible singularities more precisely. After inverting all initial mutable
variables except $x_i$, the upper LP algebra has the presentation $XX'=F_i$ over the Laurent ring in
the other mutable variables with coefficients in $S_N$ \cite[Proposition~1.1]{Foundations}.
Specializing the frozen sections to nonzero values gives $XX'=A+B$, where $A,B$ are the two
specialized exchange monomials. In~\eqref{eq:source-pair}--\eqref{eq:source-Y} some unchanged mutable variable $v$
occurs with different exponents $p,q$ in $A,B$. For a paired exchange, use the interior entry among
$D_i,D_{i+1}$. For an interior array entry, use the next entry of that array, or a paired variable in
the final product after cancellation. On $A+B=0$ one has $v\,\partial_v(A+B)=(p-q)A\ne0$. Thus a fibre over the
coefficient torus is smooth wherever at most one initial mutable coordinate vanishes.

For $N=3$, the product decomposition gives
$X_3^{\mathrm{red}}=\Spec\C[\kappa^{\pm1},X,Y,W]/(XYW-1-\kappa)$. At $\kappa=-1$ the fibre consists of
the three coordinate planes. At every other value it is a two-dimensional torus.
At an arbitrary coefficient point $\mathbf a\in\mathbb A^6$,
\eqref{eq:SL3} gives $xyw=(abc+def)(\mathbf a)$.

\section*{Declaration of generative AI and AI-assisted technologies}
The author used ChatGPT 6.0 to explore proof arguments and revise the exposition. The author takes full
responsibility for the mathematical content.

\end{document}